\documentclass[11pt,reqno]{amsart}
\usepackage[english]{babel}
\usepackage[utf8]{inputenc}
\usepackage[T1]{fontenc}
\usepackage{lmodern} \normalfont %to load T1lmr.fd 
\DeclareFontShape{T1}{lmr}{bx}{sc} { <-> ssub * cmr/bx/sc }{}
\usepackage{microtype}	% for improved spacing between words and letters

\usepackage{amssymb}
\usepackage{amsmath}
\usepackage{amsthm}
\usepackage{mathtools}
\usepackage{mathrsfs}
\usepackage{accents} % correct spacing for accents in sub- and superscript
\usepackage{etoolbox}
\usepackage{siunitx}
\usepackage{dsfont} % for special 1, \amthds{1}
\usepackage{graphicx}
\usepackage{color}
\usepackage[dvipsnames]{xcolor}
\usepackage{tikz}
\usetikzlibrary{calc,positioning,shapes}
\usetikzlibrary{patterns,decorations.pathmorphing,decorations.markings}
\usepackage{pgfplots}
\pgfplotsset{compat=newest}
\usepackage[margin=10pt,font=small,labelfont=bf,labelsep=endash]{caption}
\usepackage{subcaption}

\usepackage{booktabs}
\usepackage{paralist}
\usepackage{soul}

\numberwithin{equation}{section}

\usepackage{algorithm}
\usepackage{algorithmicx}
\usepackage{algpseudocode}

\usepackage{cite}
\usepackage{multirow} % for multirows in tabular environment
\usepackage{enumitem} % for labelling items in enumerate
\setlist[enumerate]{label=(\roman*)}

\usepackage[colorlinks,citecolor=black,urlcolor=black]{hyperref}
	\hypersetup{allcolors=black}
\usepackage[nameinlink,noabbrev]{cleveref}
\usepackage{aliascnt} %avoiding clevered issue of: \Cref{lem} --> Theorem 2.4

\theoremstyle{plain}
\newtheorem{theorem}{Theorem}[section]

\newaliascnt{proposition}{theorem}
\newtheorem{proposition}[proposition]{Proposition}
\aliascntresetthe{proposition}

\newaliascnt{lemma}{theorem}
\newtheorem{lemma}[lemma]{Lemma}
\aliascntresetthe{lemma}

\newaliascnt{corollary}{theorem}
\newtheorem{corollary}[corollary]{Corollary}
\aliascntresetthe{corollary}

\newaliascnt{remark}{theorem}
\newtheorem{remark}[remark]{Remark}
\aliascntresetthe{remark}

\newaliascnt{definition}{theorem}
\newtheorem{definition}[definition]{Definition}
\aliascntresetthe{definition}

\newaliascnt{assumption}{theorem}
\newtheorem{assumption}[assumption]{Assumption}
\aliascntresetthe{assumption}

\newaliascnt{example}{theorem}

\aliascntresetthe{example}

\crefname{theorem}{theorem}{theorems}
\Crefname{theorem}{Theorem}{Theorems}
\crefname{proposition}{proposition}{propositions}
\Crefname{proposition}{Proposition}{Propositions}
\crefname{lemma}{lemma}{lemmas}
\Crefname{lemma}{Lemma}{Lemmas}
\crefname{corollary}{corollary}{corollaries}
\Crefname{corollary}{Corollary}{Corollaries}
\crefname{remark}{remark}{remarks}
\Crefname{remark}{Remark}{Remarks}
\crefname{definition}{definition}{definitions}
\Crefname{definition}{Definition}{Definitions}
\crefname{assumption}{assumption}{assumptions}
\Crefname{assumption}{Assumption}{Assumptions}
\crefname{example}{example}{examples}
\Crefname{example}{Example}{Examples}

\crefname{section}{section}{sections}
\Crefname{section}{Section}{Sections}
\crefname{subsection}{subsection}{subsections}
\Crefname{subsection}{Subsection}{Subsections}
\crefname{subsubsection}{subsubsection}{subsubsections}
\Crefname{subsubsection}{Subsubsection}{Subsubsections}

\definecolor{mycolor1}{rgb}{0.00000,0.44700,0.74100}% blue
\definecolor{mycolor2}{rgb}{0.85000,0.32500,0.09800}% red
\definecolor{mycolor3}{rgb}{0.92900,0.69400,0.12500}% orange/yellow
\definecolor{mycolor4}{rgb}{0.46600,0.67400,0.18800}% green
\definecolor{mycolor5}{rgb}{0.49400,0.18400,0.55600}% purple

\date{December 2, 2026}

\begin{document}
\title{Local regularity analysis for Hamilton--Jacobi--Isaacs equations arising from zero-sum two-player games}
\author{Karl Kunisch$^{\tt 1,2}$ and Jesper Schr\"oder$^{\tt2}$}
\thanks{
%\vspace{-1em}\newline\noindent
%{\sc MSC2020}: 93C40, 93B52, 49N10, 93B51.
%
%\newline\noindent
%{\sc Keywords}:  model parameter uncertainty, feedback adaptive control, stabilization, continuous data assimilation, adaptive observer design, digital twin.
\newline\noindent
$^{\tt1}$   Institute of Mathematics and Scientific Computing,    Karl-Franzens University of Graz,	     	
Heinrichstrasse~36, 8010 Graz, Austria \newline\noindent
$^{\tt2}$ Johann Radon Institute for Computational and Applied Mathematics,
  \"OAW, %
  Altenbergerstrasse~69, 4040~Linz, Austria.\newline\noindent
\newline\noindent
{\sc Emails}:
{\small\tt karl.kunisch@uni-graz.at,\quad jesper.schroeder@ricam.oeaw.ac.at}
 }
%
%%%%%%%%%%%%%%%%%%%%%%%%%%%%%%%%%%%%%%%%%%%%%%%%%%%%%%%%%%%%%%%%%%%%%%%%%%%%%%%
%%%%%%%%%%%%%%%%%%%%%%%%%%%%%%%%%%%%%%%%%%%%%%%%%%%%%%%%%%%%%%%%%%%%%%%%%%%%%%%
\begin{abstract} 
    Two person zero-sum differential games of fixed duration are investigated with respect to open-loop and perfect-state  information structures. The focus is set on establishing that, locally, the value of the game is a classical solution of the associated differential Hamilton--Jacobi--Isaacs equation. This is achieved by a detailed sensitivity analysis 
    of an underlying inf-sup problem based on specially derived optimality conditions. Once the regularity of the inf-sup value function and its connection to the Hamilton--Jacobi--Isaacs equation are established, 
    open- and closed-loop saddle point results can be obtained in a rigorous manner.
\end{abstract}
%%%%%%%%%%%%%%%%%%%%%%%%%%%%%%%%%%%%%%%%%%%%%%%%%%%%%%%%%%%%%%%%%%%%%%%%%%%%%%%
%%%%%%%%%%%%%%%%%%%%%%%%%%%%%%%%%%%%%%%%%%%%%%%%%%%%%%%%%%%%%%%%%%%%%%%%%%%%%%%
%

\maketitle
%34H05 -- Control problems involving ordinary differential equations
%49K35 -- Optimality conditions for minimax problems
%49K40 -- Sensitivity, stability, well-posedness
%49L12 -- Hamilton-Jacobi equations in optimal control and differential games
%49L20 -- Dynamic programming in optimal control and differential games
%91A05 -- 2-person games

\pagestyle{myheadings} \thispagestyle{plain} \markboth{\sc K. Kunisch and J. Schr\"oder}
{\sc Regularity analysis for Hamilton--Jacobi--Isaacs equations}

% 
%%%%%%%%%%%%%%%%%%%%%%%%%%%%%%%%%%%%%%%%%%%%%%%%%%%%%%%%%%%%%%%%%%%%%%%%%%%%%%%
%%%%%%%%%%%%%%%%%%%%%%%%%%%%%%%%%%%%%%%%%%%%%%%%%%%%%%%%%%%%%%%%%%%%%%%%%%%%%%%
\section{Introduction}
%%%%%%%%%%%%%%%%%%%%%%%%%%%%%%%%%%%%%%%%%%%%%%%%%%%%%%%%%%%%%%%%%%%%%%%%%%%%%%%
%%%%%%%%%%%%%%%%%%%%%%%%%%%%%%%%%%%%%%%%%%%%%%%%%%%%%%%%%%%%%%%%%%%%%%%%%%%%%%%
%
This paper is dedicated to the study of fixed duration two-player zero-sum games governed by the differential equation
\begin{equation}\label{eq:intro_dynamcis}
\begin{aligned}
    \dot{y}(s) &= f(y(s)) + B u(s) + Fw(s)
    \qquad s \in (0,T),\\
    \quad y(0) &= y_0,
\end{aligned}
\end{equation}
with nonlinear dynamics $f \colon \mathbb{R}^n \to \mathbb{R}^n$, terminal time $T>0$, input matrices $B \in \mathbb{R}^{n,m}$ and $F \in \mathbb{R}^{n,r}$, and initial state $y_0 \in \mathbb{R}^n$.
The associated cost functional is given by $J(y,u,w;0) $, where, for $t \in [0,T)$ we define
\begin{equation}\label{eq:intro_cost}
    J(y,u,w;t) 
    =
    \frac{1}{2} 
    \int_t^T \Vert y(s) - y_\mathrm{d}(s) \Vert^2 
    + \Vert u(s) \Vert^2 
    - \beta \Vert w(s) \Vert^2 \, \mathrm{d}s
    + \frac{1}{2} \Vert y(T) - y_\mathrm{d}(T) \Vert^2,
\end{equation}
with coefficient $\beta >0$, and a nominal trajectory $y_\mathrm{d}$ with initial state $y_{\mathrm{d},0}$, i.e.,
\begin{equation*}
    \dot{y}_\mathrm{d}(s) = f(y_\mathrm{d}(s)),
    \qquad s \in (0,T),
    \qquad \qquad
    y_\mathrm{d}(0) = y_{\mathrm{d},0}.
\end{equation*}
The two opposing players choose control inputs $u$ and $w$ aiming to minimize and maximize $J$, respectively.  
Here, two information structures are considered, leading to open-loop and perfect-state feedback games.

Differential games were first studied by Isaacs whose monograph \cite{Isaacs1965} formally introduces many of the fundamental aspects related to the definition and analysis of the concept. 
His work inspired following rigorous treatments of the matter. In particular, the interaction of multiple players calls for the introduction of the information structure of the game. In their foundational works \cite{EllKa72_a,EllKa72_b} Elliot and Kalton, building on \cite{Fle64,Fri70}, introduce the concept of \textit{non-anticipative strategies}, representing the idea that all players have knowledge of the past actions of their opponents, see also \cite{CarRa18} for a more recent survey on this perspective.
In this work, we focus on information structures based on knowledge of the system's state, an approach explored, e.g., in \cite{StaHo69a,StaHo69b} by Starr and Ho for non zero-sum games, and by Ba\c{s}ar in \cite{Bas77} for games with linear dynamics and mixed information structures. In \cite{SriBa91}, a study of nonlinear games with weakly coupled players and a state information structure is studied, see also the monograph \cite[Ch.~5.3]{BasOl99}.  
Further, imposing certain information structures allows an interpretation as a problem of robust control, see \cite[Ch.~4]{BasBe95}, where the goal is the selection of a controller $u$ mitigating the effects of an a-priori unknown (worst-case) perturbance $w$.

Interestingly, many of the seemingly different formulations can be connected formally through the value function $V$. Similar to optimal control, using the dynamic programming principle, it can (formally) be shown that $V$ satisfies a first-order, generally fully nonlinear partial differential, the \textit{Hamilton--Jacobi--Isaacs (HJI) equation}, and -- assuming differentiability of $V$ -- optimal control trajectories can be represented in terms of the gradient $\nabla V$.
This is particularly transparent for games with linear dynamics and quadratic cost, where the HJI equation reduces to a differential matrix Riccati equation, which, for sufficiently large coefficients $\beta$, in fact admits a smooth solution. 
For nonlinear dynamics, however, the treatment is complicated by the fact that $V$ is in general not everywhere differentiable, even if all data of the problem are smooth. These issues already arise in the single-player analogue -- the problem of optimal control -- where $V$ is formally connected to the Hamilton--Jacobi--Bellman equation, but, in general, global differentiability can not be expected. 
Consequently, analytical results for nonlinear systems are sparse. In \cite{vcSc91}, van der Schaft presents an argument utilizing stable manifolds to show that the value function arising from an infinite horizon two-player zero-sum differential game with nonlinear dynamics is a locally smooth solution of the associated HJI equation. These arguments are extended to robust output-feedback control in \cite{IsiAs92} and to a discounted problem in \cite{CheWaZh26}. To the best of the authors' knowledge, no results are available for the case of finite horizon differential games.  

Nonetheless, regularity of the value function is frequently assumed in the algorithmic treatment of differential games. While there are results tailored to the non-smooth setting \cite{VInClJa04}, or to games without a well-defined value function \cite{ZhaWeLi11}, smoothness assumptions are common in the numerical approximation of optimal controls for differential games, we refer to \cite{ZhaJiZh23}, presenting a scheme for finite horizon games based on differential dynamic programming and to \cite{ZhaWa25}, proposing a scheme for infinite horizon games using adaptive dynamic programming.
Additionally, in \cite{KunKu26} the authors present a policy iteration approach to approximating the value function and synthesize optimal controls.   

This work takes a step towards ensuring smoothness of the value function and making its connection to the HJI equation rigorous. It is shown that, locally, the value function is continuously differentiable jointly in time and space, cf.~\Cref{thm:V_C1}. Further, it is shown that, for initial states sufficiently close to the nominal trajectory, the open-loop and the feedback game admit unique saddle points which are represented in terms of $V$, see \Cref{thm:OL_saddlePoint} and \Cref{thm:FB_saddlePoint}. 
To prove these results, the inf-sup problem and its value function $\mathcal{V}$ are studied. 
First, using Pontryagin's maximum principle, the inner optimization is replaced by its optimality condition. A study of the resulting system reveals a necessary optimality condition known from leader-follower games, compare \Cref{lem:OCP_RP} and \cite[Thm.~7.5]{BasOl99}. Here, it reduces to a form known from open-loop games, see \Cref{prop:OCP_P} and \cite[Thm.~6.13]{BasOl99}. 
Since existence of a saddle point is unclear a-priori, the derivation of the optimality condition for the inf-sup problem is essential.
Based on this, a careful sensitivity analysis, inspired by the techniques presented by the authors for optimal observers in \cite{BreS24}, yields local regularity of $\mathcal{V}$, as well as associated optimal controls and states, with respect to the initial state (\Cref{cor:VF_smooth_inSpace}). Subsequently, differentiability of $\mathcal{V}$ with respect to time is shown (\Cref{thm:HJI}), and eventually, it is shown that locally $\mathcal{V}$ is a classical solution of the HJI (\Cref{prop:minimax_V_C1}). For appropriate initial values, it is shown that the inf-sup problem is well-posed with a solution evolving within the domain of regularity (\Cref{prop:minimax_WP}). Finally, in \Cref{sec:proofs}, the results for the inf-sup problem are extended to differential games, proving the main results presented in \Cref{sec:ProbRes}. 

The section is concluded by an introduction of the notation used throughout this work. 
For $d \in \mathbb{N}$, the identity matrix of dimension $d$ is denoted by $\mathrm{Id}_d$. The Lebesgue space of square integrable functions is denoted by $\mathcal{L}_d^t = L^2(t,T;\mathbb{R}^d)$, where $t \in[0,T)$. Further, $\mathcal{C}_t^k = C^k([t,T];\mathbb{R}^d)$ denotes the space of $k$ times continuously differentiable functions mapping $t,T]$ to $\mathbb{R}^d$. If $k=0$ it denotes the space of continuous functions and the index is omitted. The Sobolev space of square integrable functions with square integrable weak derivatives is denoted as $\mathcal{H}_d^t = H^1(t,T;\mathbb{R}^d)$. All previously mentioned function spaces are equipped with their standard norms. 
Further, $V_t=\mathcal{H}_n^t$ denotes the space equipped with the norm $\Vert \cdot \Vert_{V_t}^2 = \Vert \cdot \Vert_{\mathcal{H}_n^t}^2 + \Vert \cdot \Vert_{\mathcal{C}_t}^2$.
For Banach spaces $X$ and $Y$, their Cartesian product is denoted by $X \times Y$ and, if not specified otherwise, it is equipped with the norm $\Vert (x,y) \Vert_{X \times Y} = \Vert x \Vert_X + \Vert y \Vert_Y$. 
For an integer $k$ and Banach spaces $X_i$, $i = 1,\dots,k$, the space of $k$-linear mappings from $X_1 \times \dots \times X_k$ to $Y$ is denoted by $\mathcal{L}(X_1,\dots,X_k;Y)$, where the image space is omitted, if $Y = \mathbb{R}$.
Next, the notation for higher order derivatives of sufficiently smooth functions $f \colon \mathbb{R}^n \to \mathbb{R}^n$ is introduced. 
By definition, for $x \in \mathbb{R}^n$, the $k$-th order Fr\'echet derivative $D^k f (x) \in \mathcal{L} \big(\mathbb{R}^n, \dots , \mathbb{R}^n;\mathbb{R}^n \big)$ is a $k$-linear mapping. For $x_i \in \mathbb{R}^n$, $i=1,\dots,k$, and $p \in \mathbb{R}^n$ we denote 
\begin{equation*}
    D^k f(x)[p,x_1,\dots,x_k] 
    \coloneqq
    p^\top ~ \Big( D^k f(x) \big( x_1,\dots,x_k \big) \Big)
    \in \mathbb{R}. 
\end{equation*}
Then, $D^k f(x)[\cdot,\dots,\cdot]$ is linear in all its arguments. Hence $D^k f(x)[p,x_1, \dots, x_{k-1},\cdot]$ is a linear form and is identified with its representing vector. Analogously, the bilinear form $D^k f(x)[p,x_1, \dots, x_{k-2},\cdot,\cdot]$ is understood as a symmetric matrix.  
% 
%%%%%%%%%%%%%%%%%%%%%%%%%%%%%%%%%%%%%%%%%%%%%%%%%%%%%%%%%%%%%%%%%%%%%%%%%%%%%%%
%%%%%%%%%%%%%%%%%%%%%%%%%%%%%%%%%%%%%%%%%%%%%%%%%%%%%%%%%%%%%%%%%%%%%%%%%%%%%%%
\section{Problem setting and main results}\label{sec:ProbRes}
%%%%%%%%%%%%%%%%%%%%%%%%%%%%%%%%%%%%%%%%%%%%%%%%%%%%%%%%%%%%%%%%%%%%%%%%%%%%%%%
%%%%%%%%%%%%%%%%%%%%%%%%%%%%%%%%%%%%%%%%%%%%%%%%%%%%%%%%%%%%%%%%%%%%%%%%%%%%%%%
%
This section specifies the problem setting, formulates the general assumptions, and presents the main results of this work. 
The focus lies on games associated with two specific information structures, namely open-loop and feedback games. In the former, the players have access only to the initial state $y_0$, while in the latter, at any given time $t$, they additionally have knowledge of the current state $y(t)$.  
% 
%%%%%%%%%%%%%%%%%%%%%%%%%%%%%%%%%%%%%%%%%%%%%%%%%%%%%%%%%%%%%%%%%%%%%%%%%%%%%%%
%%%%%%%%%%%%%%%%%%%%%%%%%%%%%%%%%%%%%%%%%%%%%%%%%%%%%%%%%%%%%%%%%%%%%%%%%%%%%%%
\subsection{General assumptions}
%%%%%%%%%%%%%%%%%%%%%%%%%%%%%%%%%%%%%%%%%%%%%%%%%%%%%%%%%%%%%%%%%%%%%%%%%%%%%%%
%%%%%%%%%%%%%%%%%%%%%%%%%%%%%%%%%%%%%%%%%%%%%%%%%%%%%%%%%%%%%%%%%%%%%%%%%%%%%%%
%
The following assumption on the dynamics $f$ ensures existence of unique state trajectories for controls from appropriate classes. It is assumed to hold throughout this work. 
\begin{assumption}\label{ass:general}
    The function $f$ is three times continuously differentiable and globally Lipschitz continuous with constant $L_f > 0$. 
\end{assumption}
This assumption implies that $y_\mathrm{d} \in C^4([0,T];\mathbb{R}^n)$
and yields the following result on well-posedness of the state equation and an estimate for solution trajectories. The latter can be shown using standard techniques including Gr\"onwall's and Young's inequalities. We omit the technical details.
\begin{lemma}\label{lem:traj_est}
    Let $t \in [0,T)$ be fixed and let $x \in \mathbb{R}^n$, $v \in \mathcal{L}_m^t$, and $w \in \mathcal{L}_r^t$. Then
    \begin{equation}\label{eq:state_t0}
        \dot{y}(s)
        =
        f(y(s)) + Bu(s) + Fw(s),
        \qquad s \in(t,T),
        \qquad y(t) = x,
    \end{equation}
    admits a unique weak solution $y \in \mathcal{H}_t^n$. It satisfies 
    \begin{equation*}
    \begin{aligned}
        \Vert y - y_\mathrm{d} \Vert_{\mathcal{C}_t}^2
        +
        \Vert y - y_\mathrm{d} \Vert_{\mathcal{L}_n^t}^2
        &\leq 
        c_1 \left(
        \Vert x - y_\mathrm{d}(t) \Vert^2 + \Vert u \Vert_{\mathcal{L}_m^t}^2 + \Vert w \Vert_{\mathcal{L}_r^t}^2
        \right),\\
        \Vert y - y_\mathrm{d} \Vert_{V_t}^2
        &\leq 
        c_2 \left(
        \Vert x - y_\mathrm{d}(t) \Vert^2 + \Vert u \Vert_{\mathcal{L}_m^t}^2 + \Vert w \Vert_{\mathcal{L}_r^t}^2
        \right),
    \end{aligned}
    \end{equation*}
    where 
    $c_1 = \max \Big(1, \Vert B \Vert_2^2,\Vert F \Vert_2^2\Big)
    (T+1) e^{T(2L_f + 2)}$ and $c_2 > c_1$. In particular, $c_1$ and $c_2$ depend on the final time $T$, but are independent of the initial time $t$.
\end{lemma}
The following assumption on the coefficient $\beta$ is assumed to hold throughout this work.
\begin{assumption}\label{ass:beta}
    Let $c_1$ be the constant from the previous lemma. Assume $\beta > c_1$.
\end{assumption}
This assumption translates to an upper bound on the effect of $w$ on the cost functional. It is conceptually related to the attenuation level appearing in dissipation inequalities arising from problems of robust control, cf.~\cite{BasBe95, DoyGlKhFr89, vdSc17}.
% 
%%%%%%%%%%%%%%%%%%%%%%%%%%%%%%%%%%%%%%%%%%%%%%%%%%%%%%%%%%%%%%%%%%%%%%%%%%%%%%%
%%%%%%%%%%%%%%%%%%%%%%%%%%%%%%%%%%%%%%%%%%%%%%%%%%%%%%%%%%%%%%%%%%%%%%%%%%%%%%%
\subsection{Open-loop games: Setting and results}
%%%%%%%%%%%%%%%%%%%%%%%%%%%%%%%%%%%%%%%%%%%%%%%%%%%%%%%%%%%%%%%%%%%%%%%%%%%%%%%
%%%%%%%%%%%%%%%%%%%%%%%%%%%%%%%%%%%%%%%%%%%%%%%%%%%%%%%%%%%%%%%%%%%%%%%%%%%%%%%
%
We start with  the definition of open-loop saddle points in the sense of a Nash-equilibrium as presented in \cite[Ch.~6.2]{BasOl99}. 

For any fixed initial time and state $(t,x) \in [0,T) \times \mathbb{R}^n$ and control pair $(u,w) \in \mathcal{L}_m^t \times \mathcal{L}_r^t$, the associated unique solution of \eqref{eq:state_t0} is denoted by $y[u,w]$.
\begin{definition}\label{def:saddle_point}
    Let $(t,x) \in [0,T) \times \mathbb{R}^n$ be a fixed initial time and state. A pair of controls $(\bar{u},\bar{w}) \in \mathcal{L}_m^t \times \mathcal{L}_r^t$ is called a saddle point of the differential game with dynamics \eqref{eq:intro_dynamcis}, cost functional \eqref{eq:intro_cost}, and an open-loop information structure, starting at time $t$ with initial state $x$, if for all $u \in \mathcal{L}_m^t$ and $w \in \mathcal{L}_r^t$ it holds that
    \begin{equation}\label{eq:OLSP}
        J(y[\bar{u},w],\bar{u},w;t)
        \leq
        J(y[\bar{u},\bar{w}], \bar{u},\bar{w};t)
        \leq 
        J(y[u,\bar{w}],u,\bar{w};t).
    \end{equation}
\end{definition}
Throughout, such a saddle point is referred to as an open-loop saddle point and the associated differential game is called open-loop game (starting at $t$ in $x$).
Next, we present a definition of the value of the open-loop game. It is an adaption of the definition presented in \cite{EllKa72_b} to the open-loop information structure.
\begin{definition}\label{def:ValueOL}
    Let $t \in [0,T)$ and $x$ be a fixed initial time and state. For given controls $u \in \mathcal{L}_m^t$ and $w \in \mathcal{L}_r^t$ denote the associated unique state trajectory by $y[u,w,x] \in \mathcal{H}_n^t$. The upper value of the open-loop game starting at $t$ in $x$
    is defined as 
    \begin{equation*}
        V^+(t,x)
        =
        \inf_{u \in \mathcal{L}_m^t} ~ \sup_{w \in \mathcal{L}_r^t}
        J(y[u,w,x],u,w;t).
    \end{equation*}
    Analogously, the lower value is defined as
    \begin{equation*}
        V^-(t,x)
        =
        \sup_{w \in \mathcal{L}_r^t} ~ \inf_{u \in \mathcal{L}_m^t}
        J(y[u,w,x],u,w;t).
    \end{equation*}
    If the upper and lower value are both finite and coincide, the open-loop game starting at $t$ in $x$ is said to have value
    \begin{equation*}
        V(t,x) = V^+(t,x) = V^-(t,x).
    \end{equation*}
\end{definition}
In the following, we refer to $V$ as the open-loop value function.
Note that, for any open-loop game with initial time and state $(t,x) \in [0,T)\times \mathbb{R}^n$ it holds that $V^-(t,x) \leq V^+(t,x)$.
Further, if the game starting at $t$ in $x$ admits an open-loop saddle point $(\bar{u},\bar{w}) \in \mathcal{L}_m^t \times \mathcal{L}_r^t$, then it has value
$V(t,x) = J(y[\bar{u},\bar{w}],\bar{u},\bar{w};t)$.

To formulate the local results on the open-loop value function, a set covering the nominal trajectory is defined. For any positive constant $\delta$, we set
\begin{equation}\label{eq:def_D}
    \mathcal{D}_{\delta}
    =
    \Big\{
        (t,x) \colon t \in [0,T], \Vert x - y_\mathrm{d}(t) \Vert < \delta 
    \Big\}
    \subset [0,T] \times \mathbb{R}^n.
\end{equation}
Within this framework, the main results of this work can be formulated. 
First, locally around $y_\mathrm{d}$, the open-loop value function is the classical solution to the HJI equation. 
\begin{theorem}\label{thm:V_C1}
    There exists a constant $\Tilde{\delta} > 0$ such that for every $(t,x) \in \mathcal{D}_{\Tilde{\delta}}$ the open-loop game starting at $t$ in $x$ has value. Further,
    the open-loop value function $V$ is continuously Fr\'echet differentiable in $\mathcal{D}_{\Tilde{\delta}}$ and, locally in $\mathcal{D}_{\Tilde{\delta}}$, satisfies the Hamilton--Jacobi--Isaacs equation 
    \begin{equation}\label{eq:HJI}
    \begin{aligned}
        \partial_t V(t,x)
        &=
        - \nabla V(t,x) \cdot f(x)
        + 
        \tfrac{1}{2} \Vert B^\top \nabla V(t,x) \Vert^2
        - 
        \tfrac{1}{2 \beta} \Vert F^\top \nabla V(t,x) \Vert^2
        -
        \tfrac{1}{2} \Vert x - y_\mathrm{d}(t) \Vert^2,\\
        V(T,x)
        &= \tfrac{1}{2} \Vert x - y_\mathrm{d}(T) \Vert^2.
    \end{aligned}
    \end{equation}
\end{theorem}
Above, temporal differentiability at $0$ and $T$ is understood as one-sided differentiability and the proof is presented in \Cref{sec:proofs}.
Further, for initial states $y_0$ sufficiently close to $y_{\mathrm{d},0}$, the open-loop game starting at $t=0$ in $y_0$ is well-posed. The unique saddle point can be characterized via the gradient of the open-loop value function. 
\begin{theorem}\label{thm:OL_saddlePoint}
    There exists a constant $\delta_\mathrm{OL}>0$ such that for all $y_0$ with $\Vert y_0 - y_{\mathrm{d,0}} \Vert < \delta_{\mathrm{OL}}$ the following holds:
    \begin{enumerate}
        \item The open-loop game with dynamics \eqref{eq:intro_dynamcis} and cost \eqref{eq:intro_cost} starting at $t=0$ in $y_0$ admits exactly one saddle point $(\bar{u},\bar{w})$ with associated state $\bar{y} = y[\bar{u},\bar{w}]$. 
        \item For every $s \in [0,T]$, we have $(s,\bar{y}(s)) \in \mathcal{D}_{\Tilde{\delta}}$.
        \item The optimal open-loop controls are given in feedback form via
        \begin{equation*}
            \bar{u}(s) = -B^\top \nabla V(s,\bar{y}(s))
            \qquad \text{and} \qquad
            \bar{w}(s) = \tfrac{1}{\beta} F^\top \nabla V(s,\bar{y}(s))
            \qquad s \in [0,T].
        \end{equation*}
    \end{enumerate}
\end{theorem}

While it is known that for nonlinear optimal control problems, a smooth solution of the Hamilton--Jacobi--Bellman equation synthesizes optimal open-loop control trajectories, analogous results for differential games require addition assumptions on the problem structure, cf.~\cite[Ch.~4.2.1]{BasBe95}, \cite{Iva97}.

% 
%%%%%%%%%%%%%%%%%%%%%%%%%%%%%%%%%%%%%%%%%%%%%%%%%%%%%%%%%%%%%%%%%%%%%%%%%%%%%%%
%%%%%%%%%%%%%%%%%%%%%%%%%%%%%%%%%%%%%%%%%%%%%%%%%%%%%%%%%%%%%%%%%%%%%%%%%%%%%%%
\subsection{Feedback games: Setting and results}
%%%%%%%%%%%%%%%%%%%%%%%%%%%%%%%%%%%%%%%%%%%%%%%%%%%%%%%%%%%%%%%%%%%%%%%%%%%%%%%
%%%%%%%%%%%%%%%%%%%%%%%%%%%%%%%%%%%%%%%%%%%%%%%%%%%%%%%%%%%%%%%%%%%%%%%%%%%%%%%
%
We now turn to differential games with a perfect-state information structure and focus on locally defined feedback games.
Before defining the strategy spaces, the assumptions defining admissibility are formulated.

In the following, let  $\mathcal{D}_{\delta}$ be as defined in \eqref{eq:def_D} and denote its closure by $\overline{\mathcal{D}_{\delta}}$. Further,  define $\widehat{\delta} = \tfrac{1}{2} \Tilde{\delta}$, where $\Tilde{\delta}$ is the constant from \Cref{thm:V_C1}.
\begin{assumption}\label{ass:admFB}
    For $\gamma \colon \overline{\mathcal{D}_{\widehat{\delta}}} \subset [0,T] \times \mathbb{R}^n \to \mathbb{R}^d$ with $d \in \mathbb{N}$, and a prescribed constant $c_\Gamma$, the assumptions for admissibility are:
    \begin{enumerate}
        \item The mapping
        \begin{equation*}
            \nu \colon (t,x) \in [0,T] \times \{ x \in \mathbb{R}^n \mid \Vert x \Vert \leq \widehat{\delta} \}
            \mapsto
            \gamma(t, x + y_\mathrm{d}(t))
        \end{equation*}
        is a Carath\'eodory function on its domain.
        \item The mapping $x \mapsto \gamma(t,x)$ is Lipschitz continuous, uniformly in $t\in [0,T]$.  
        \item For all $(t,x) \in \overline{\mathcal{D}_{\widehat{\delta}}}$ it holds that 
        $ \Vert \gamma(t,x) \Vert 
        \leq
        c_\Gamma \Vert x - y_\mathrm{d}(t) \Vert $.
    \end{enumerate}
\end{assumption}
\begin{definition}\label{def:strategySpaces}
    For fixed constants $c_\Gamma^u>0$ and $c_\Gamma^w>0$, the strategy spaces for the two players are defined as
    \begin{equation*}
        \Gamma_u
        =
        \Big\{
        \gamma_u \colon \overline{\mathcal{D}_{\widehat{\delta}}} \to \mathbb{R}^m 
        \mid
        \gamma_u ~\text{satisfies \Cref{ass:admFB} with}~c_\Gamma = c_\Gamma^u
        \Big\}.
    \end{equation*}
    and
    \begin{equation*}
        \Gamma_w
        =
        \Big\{
        \gamma_w \colon \overline{\mathcal{D}_{\widehat{\delta}}} \to \mathbb{R}^r 
        \mid
        \gamma_w ~\text{satisfies \Cref{ass:admFB} with}~c_\Gamma = c_\Gamma^w
        \Big\}.
    \end{equation*}
\end{definition}
We next assert that each pair of admissible control strategies yields a well-defined closed loop system.
\begin{lemma}\label{lem:FB_well-posed}
    For $c_\Gamma^u$, $c_\Gamma^w>0$,
    there exists $\delta(c_\Gamma^u,c_\Gamma^w) > 0$, such that for all $y_0 \in \mathbb{R}^n$ satisfying $\Vert y_0 - y_{\mathrm{d},0} \Vert < \delta(c_\Gamma^u,c_\Gamma^w)$ and each pair $(\gamma_u,\gamma_w) \in \Gamma_u \times \Gamma_w$ the closed-loop system 
    \begin{equation*}
    \begin{aligned}
        \dot{y}(s) &= f(y(s)) + B \gamma_u(s,y(s)) + F \gamma_w(s,y(s))
        \qquad s \in (0,T),\\
        y(0) &= y_0,
    \end{aligned}
    \end{equation*}
    admits a unique weak solution $y = y[\gamma_u,\gamma_w,y_0] \in \mathcal{H}_n^0$, and  $(s,y(s)) \in \overline{\mathcal{D}_{\widehat{\delta}}}$ for every $s \in [0,T]$.  Further, the control trajectories satisfy $u(\cdot) = \gamma_u(\cdot,y(\cdot)) \in \mathcal{L}_m^0$ and $w(\cdot) = \gamma_w(\cdot,y(\cdot)) \in \mathcal{L}_r^0$.
\end{lemma}

The lemma can be verified by classical arguments from the existence theory  for ordinary differential equations, cf.~\cite[\S 10, XVIII]{Wal98}. The fact that this solution evolves in $\overline{\mathcal{D}_{\widehat{\delta}}}$  can be established by a continuation argument using Gronw\"all's inequality. 
We are now prepared to define feedback saddle points. 
\begin{definition}\label{def:saddle2}
    Let $y_0$ be a fixed initial state. A pair of feedback strategies $(\bar{\gamma}_u,\bar{\gamma}_w) \in \Gamma_u \times \Gamma_w$ is said to be a feedback saddle point, if for all admissible strategies $\gamma_u \in \Gamma_u$ and $\gamma_w \in \Gamma_w$ it holds that
    \begin{equation*}
        \Tilde{J}(\bar{\gamma}_u,\gamma_w)
        \leq
        \Tilde{J}(\bar{\gamma}_u,\bar{\gamma}_w )
        \leq 
        \Tilde{J}(\gamma_u,\bar{\gamma}_w),
    \end{equation*}
    where $\Tilde{J}(\gamma_u,\gamma_w)$ is defined via an evaluation of $J$ along the trajectory and controls resulting from the feedback strategies $\gamma_u$ and $\gamma_w$.   
\end{definition}
The main result on feedback saddle points follows next.
\begin{theorem}\label{thm:FB_saddlePoint}
    There exist positive constants $c_\Gamma^u$, $c_\Gamma^w>0$ and $\delta_\mathrm{FB} \in (0,\widehat{\delta}]$ such that for all $y_0 \in \mathbb{R}^n$ satisfying $\Vert y_0 - y_{\mathrm{d},0} \Vert < \delta_\mathrm{FB}$ for the feedback game with dynamics \eqref{eq:intro_dynamcis}, cost functional \eqref{eq:intro_cost}, and strategy spaces $\Gamma_u$, $\Gamma_w$ as defined in \Cref{def:strategySpaces} the choice
    \begin{equation*}
        \bar{\gamma}_u(t,x) = -B^\top \nabla V(t,x)
        \qquad 
        \text{and}
        \qquad 
        \bar{\gamma}_w(t,x) = \tfrac{1}{\beta} F^\top \nabla V(t,x),   
    \end{equation*}
    provides a feedback saddle point.
\end{theorem}
The verification formulas are available in the literature, but they are typically obtained formally or under the assumption of $C^1$ regularity of the value function.
The proof is based on a verification argument and is presented in \Cref{sec:proofs}.
% 
%%%%%%%%%%%%%%%%%%%%%%%%%%%%%%%%%%%%%%%%%%%%%%%%%%%%%%%%%%%%%%%%%%%%%%%%%%%%%%%
%%%%%%%%%%%%%%%%%%%%%%%%%%%%%%%%%%%%%%%%%%%%%%%%%%%%%%%%%%%%%%%%%%%%%%%%%%%%%%%
\section{Local well-posedness of the inf-sup problem}\label{sec:optSys}
%%%%%%%%%%%%%%%%%%%%%%%%%%%%%%%%%%%%%%%%%%%%%%%%%%%%%%%%%%%%%%%%%%%%%%%%%%%%%%%
%%%%%%%%%%%%%%%%%%%%%%%%%%%%%%%%%%%%%%%%%%%%%%%%%%%%%%%%%%%%%%%%%%%%%%%%%%%%%%%
%
This section presents the derivation of the first order optimality system associated with the inf-sup problem. We show that, for initial states sufficiently close to the nominal trajectory, it is necessary as well as sufficient. These considerations directly yield local smoothness of the associated inf-sup value function with respect to the initial state. 

For an arbitrary initial time $t \in [0,T)$ and initial state $x \in \mathbb{R}^n$, we consider the inf-sup problem given by
\begin{align}
    &\inf_{u \in \mathcal{L}_m^t} \, \sup_{w \in \mathcal{L}_r^t} \, J(y,u,w;t)
    \qquad \text{subject to}
    \label{eq:P_cost}\\%\tag{P.1}\\
    &\quad \dot{y}(s) = f(y(s)) + B u(s) + Fw(s) 
    \qquad s \in (t,T),
    \qquad y(t) = x,
    \label{eq:P_constr}%\tag{P.2}
\end{align}
where $J$ is defined as in \eqref{eq:intro_cost}.
The associated inf-sup value function is defined as
\begin{equation}\label{eq:def_VF}
	\mathcal{V}(t,x) = \inf_{u \in \mathcal{L}_m^t} \, \sup_{w \in \mathcal{L}_r^t} J(y,u,w;t)
	\qquad \text{s.t.~\eqref{eq:P_constr}},
	\qquad t \in [0,T), 
\end{equation}
and $\mathcal{V}(T,x) = \tfrac{1}{2} \Vert x - y_\mathrm{d}(T) \Vert^2$.
Here, for brevity of notation, we wrote $\mathcal{V}$ in place of $V^+$.
\begin{remark}
    The arguments presented in this work can be applied to problems with more general cost functionals of the form 
    \begin{equation*}
    \begin{aligned}
        \widehat{J}(y,u,w;t) 
        &=
        \frac{1}{2} 
        \int_t^T (y(s) - y_\mathrm{d}(s))^\top M (y(s) - y_\mathrm{d}(s))  
        + u(s)^\top R u(s)  
        - \beta w(s)^\top Q w(s) \, \mathrm{d}s\\
        &\qquad + \frac{1}{2} (y(T) - y_\mathrm{d}(T))^\top M_T (y(T) - y_\mathrm{d}(T)),
    \end{aligned}
    \end{equation*}
    with symmetric, positive semi-definite matrices $M$, $M_t \in \mathbb{R}^{n,n}$ and symmetric, positive definite matrices $R \in \mathbb{R}^{m,m}$ and $Q \in \mathbb{R}^{r,r}$. For ease of notation, here, all weights are set to identities of appropriate dimensions. 
\end{remark}
Throughout Sections \ref{sec:optSys} and \ref{sec:reg_VF} we show results for the inf-sup problem and its value function that are analogous to Theorems \ref{thm:V_C1} and \ref{thm:OL_saddlePoint}, see Propositions \ref{prop:minimax_V_C1} and \ref{prop:minimax_WP}, below. We begin by studying the inner optimization in $w$. 
%
%%%%%%%%%%%%%%%%%%%%%%%%%%%%%%%%%%%%%%%%%%%%%%%%%%%%%%%%%%%%%%%%%%%%%%%%%%%%%%%
%%%%%%%%%%%%%%%%%%%%%%%%%%%%%%%%%%%%%%%%%%%%%%%%%%%%%%%%%%%%%%%%%%%%%%%%%%%%%%%
\subsection{Replacing the inner optimization by its optimality condition}\label{subs:innerP}
%%%%%%%%%%%%%%%%%%%%%%%%%%%%%%%%%%%%%%%%%%%%%%%%%%%%%%%%%%%%%%%%%%%%%%%%%%%%%%%
%%%%%%%%%%%%%%%%%%%%%%%%%%%%%%%%%%%%%%%%%%%%%%%%%%%%%%%%%%%%%%%%%%%%%%%%%%%%%%%
%
This subsection studies the inner optimization of \eqref{eq:P_cost}-\eqref{eq:P_constr}. To that end, throughout this subsection, let $u \in \mathcal{L}_m^t$ be fixed. We prove that, under a smallness assumption on $u$, the inner optimization is equivalent to its first order optimality system. Below, in \Cref{cor:RP}, we show that this smallness assumption is naturally satisfied by any $u$ relevant to the outer optimization.

For any fixed $t \in [0,T)$ and $u \in \mathcal{L}_m^t$, the inner maximization problem is equivalent to 

\begin{align}
    &\inf_{w \in \mathcal{L}_r^t} J^{\mathrm{I}}(y,w;t) \qquad \text{subject to}
    \label{eq:IP_cost}\\
    &\quad \dot{y}(s) = f(y(s)) + B u(s) + Fw(s) 
    \qquad s \in (t,T),
    \qquad y(t) = x,
    \label{eq:IP_constr}
\end{align}
where
\begin{equation*}
    J^{\mathrm{I}}(y,w;t)    
    =
    \int_t^T \tfrac{\beta}{2} \Vert w(s) \Vert^2 
    - \tfrac{1}{2} \Vert y(s) - y_\mathrm{d}(s) \Vert^2 \, \mathrm{d}s
    - \tfrac{1}{2} \Vert y(T) - y_\mathrm{d}(T) \Vert^2.
\end{equation*}
We begin by showing existence of a solution.
\begin{lemma}\label{lem:exMin_IP}
    Let $t \in [0,T)$, $x \in \mathbb{R}^n$ and $u \in \mathcal{L}_m^t$ be fixed. 
    There exists at least one solution to \eqref{eq:IP_cost}-\eqref{eq:IP_constr}.
\end{lemma}
\begin{proof}
    Throughout this proof we fix $t$, $x$, and $u$, abbreviate $J^\mathrm{I}(y,w) = J^\mathrm{I}(y,w;t)$,
    and denote 
    \begin{equation*}
        j \coloneqq \inf_{y,w ~\text{s.t.~\eqref{eq:IP_constr}} }
        J^\mathrm{I}(y,w).
    \end{equation*}
    To establish a lower bound for $j$, note that, due to \Cref{lem:traj_est}, for any pair $(y,w)$ satisfying \eqref{eq:IP_constr} it holds that
    \begin{equation*}
    \begin{aligned}
        J^\mathrm{I}(y,w)
        \geq 
        -\frac{c_1}{2} \Big( \Vert x - y_\mathrm{d}(t) \Vert^2 + \Vert u \Vert_{\mathcal{L}_m^t}^2 \Big)
        + \Big( \frac{\beta - c_1}{2} \Big) \Vert w \Vert_{\mathcal{L}_r^t}^2
        \geq 
        -\frac{c_1}{2} \Big( \Vert x - y_\mathrm{d}(t) \Vert^2 + \Vert u \Vert_{\mathcal{L}_m^t}^2 \Big),
    \end{aligned}
    \end{equation*}
    where the second estimate is justified by \Cref{ass:beta}.
    To obtain an upper bound for $j$, denote by $\Tilde{y}$ the unique solution of \eqref{eq:IP_constr} with $w = 0$. Then, it holds that
    $j \leq J^\mathrm{I}(\Tilde{y},0) \leq 0$.
    Now, let $(y_k,w_k) \subset \mathcal{H}_n^t \times \mathcal{L}_r^t$ be a minimizing sequence, i.e., let
    $J^\mathrm{I}(y_k,w_k) \to j$, for $k \to \infty$ and 
    \begin{equation}\label{eq:minSeqConstr}
        \dot{y}_k = f(y_k) + Bu + Fw_k, \qquad
        y_k(t) = x.
    \end{equation}
    We proceed to show boundedness of the minimizing sequence. With \Cref{lem:traj_est}, it holds that
    \begin{equation*}
    \begin{aligned}
        \beta \Vert w_k \Vert_{\mathcal{L}_r^t}
        &=
        2 J^\mathrm{I}(y_k,w_k) + \Vert y_k - y_\mathrm{d} \Vert_{\mathcal{L}_n^t}^2 + \Vert y_k(T) - y_\mathrm{d}(T) \Vert^2\\
        &\leq
        2 J^\mathrm{I}(y_k,w_k)+
        c_1 \Vert x - y_\mathrm{d}(t) \Vert^2 + c_1 \Vert u \Vert_{\mathcal{L}_m^t}^2 + c_1 \Vert w_k \Vert_{\mathcal{L}_r^t}^2.
    \end{aligned}
    \end{equation*}
    Due to \Cref{ass:beta}, we have that $\beta-c_1 >0$ and find that
    \begin{equation*}%\label{eq:est_proof1}
        \Vert w_k \Vert_{\mathcal{L}_r^t}^2
        \leq 
        \frac{1}{\beta - c_1} \Big( 2 J^\mathrm{I}(y_k,w_k)+
        c_1 \Vert x - y_\mathrm{d}(t) \Vert^2 + c_1 \Vert u \Vert_{\mathcal{L}_m^t}^2 \Big).
    \end{equation*}
    Since $J^\mathrm{I}(y_k,w_k)$ converges, it is bounded and boundedness of $w_k$ in $\mathcal{L}_r^t$ follows. 
    Boundedness of $y_k$ in $\mathcal{H}_n^t$ follows with \Cref{lem:traj_est}. Utilizing the compact embedding of $\mathcal{H}_n^t$ into $\mathcal{L}_n^t$ and $\mathcal{C}_t$, we extract a subsequence (also denoted by $(y_k,w_k)$) such that for $k \to \infty$
    \begin{equation*}
    \begin{alignedat}{2}
        &w_k \rightharpoonup \Bar{w} \quad \text{in} \quad \mathcal{L}_r^t,
        \qquad 
        &&y_k \rightharpoonup \Bar{y} \quad \text{in} \quad \mathcal{H}_n^t,\\
        &y_k \to \bar{y} \quad \text{in} \quad \mathcal{L}_n^t,
        \qquad
        &&y_k \to \bar{y} \quad \text{in} \quad \mathcal{C}_t.
    \end{alignedat}
    \end{equation*}
    Due to the regularity of $f$ and the pointwise boundedness of $y_k$, we can take the limit in \eqref{eq:minSeqConstr} to obtain that $(\bar{y},\bar{w})$ satisfies \eqref{eq:IP_constr}.
    Further, utilizing the strong convergence of $y_k$ and the fact that the squared norm $\Vert \cdot \Vert_{\mathcal{L}_r^t}^2$ is weakly sequentially lower semi continuous, we find that
    \begin{equation*}
    \begin{aligned}
        j 
        &\leq
        J^\mathrm{I}(\bar{y},\bar{w})
        =
        \frac{1}{2} \int_t^T \beta \Vert \bar{w}(s) \Vert^2 
        - \Vert \bar{y}(s) - y_\mathrm{d}(s) \Vert^2 \, \mathrm{d}s
        - \frac{1}{2} \Vert \bar{y}(T) - y_\mathrm{d}(T) \Vert^2\\
        &\leq
        \liminf_{k \to \infty} \tfrac{\beta}{2} \Vert w_k \Vert_{\mathcal{L}_r^t}^2
        - \lim_{k \to \infty} \tfrac{1}{2} \Big( \Vert y_k - y_\mathrm{d}\Vert_{\mathcal{L}_n^t}^2
        + \Vert y_k(T) - y_\mathrm{d}(T) \Vert^2 \Big)
        =
        \liminf_{k \to \infty} J^\mathrm{I}(y_k,w_k)
        = j.
    \end{aligned}
    \end{equation*}
    It follows that $(\bar{y},\bar{w} )$ is a minimizer and existence is shown.
\end{proof}

We proceed to state the first order optimality condition. The proof can be conducted by a straight-forward application of \cite[Sec.~4.14, Prop.~1]{Zei95AMS109} and the estimate follows with Gr\"onwall's inequality and Young's inequality. 
We omit the details. 
\begin{lemma}\label{lem:IP_adj}
    Let $t \in [0,T)$, $x \in \mathbb{R}^n$ and $u \in \mathcal{L}_m^t$ be fixed and let $(\bar{y},\bar{w})$ be such that \eqref{eq:IP_constr} is satisfied. Denote by $p \in V_t$ the unique weak solution of 
    \begin{equation*}
    \begin{aligned}
        \dot{p}(s) &=
        - Df(\bar{y}(s))^\top p(s) - (\bar{y}(s) - y_\mathrm{d}(s))
        \qquad s \in (t,T),\\
        p(T) &= \bar{y}(T) - y_\mathrm{d}(T).
    \end{aligned}
    \end{equation*}
    Then there exists a constant $c_3$ independent of $t$, such that
    \begin{equation*}
    \begin{aligned}
        \Vert p \Vert_{\mathcal{L}_n^t}^2
        &\leq
        T e^{T(2L_f+1)} \Big( \Vert \bar{y} - y_\mathrm{d} \Vert_{\mathcal{L}_n^t}^2 
        +
        \Vert \bar{y}(T) - y_\mathrm{d}(T) \Vert^2 \Big),\\
        \Vert p \Vert_{V_t}^2
        &\leq
        c_3 \Big( \Vert \bar{y} - y_\mathrm{d} \Vert_{\mathcal{L}_n^t}^2 
        +
        \Vert \bar{y}(T) - y_\mathrm{d}(T) \Vert^2 \Big).
    \end{aligned}
    \end{equation*}
    If $(\bar{y},\bar{w})$ is a solution to \eqref{eq:IP_cost}-\eqref{eq:IP_constr}, it additionally holds that
    \begin{equation*}
        \bar{w} = \tfrac{1}{\beta} F^\top p
        \qquad \text{in}~\mathcal{L}_r^t.
    \end{equation*}
\end{lemma}
Next, by employing the implicit function theorem, we show that for initial states sufficiently close to the nominal trajectory and appropriate controls $u$ , the system 
\begin{equation}\label{eq:IOS}
\begin{aligned}
    \dot{y} &=
    f(y) + Bu + Fw,
    \qquad \qquad \qquad~ y(t) = x,\\
    \dot{p} &= - Df(y)^\top p - (y-y_\mathrm{d}),
    \qquad \qquad p(T) = y(T) - y_\mathrm{d}(T),\\
    w &= \tfrac{1}{\beta} F^\top p,
\end{aligned}
\end{equation}
admits a locally unique solution $(\bar{y},\bar{w},\bar{p})$.
\begin{lemma}\label{lem:IFT_I}
     Let $t \in [0,T)$ be fixed. There exist constants $\delta_1$ and $\epsilon$ independent of $t$, such that for all $(x,u) \in \mathbb{R}^n \times \mathcal{L}_m^t$ satisfying 
     \begin{equation*}
         \Vert x - y_{\mathrm{d}}(t) \Vert + \Vert u \Vert_{\mathcal{L}_m^t} < \delta_1,
     \end{equation*}
     there exists exactly one triple $(y,w,p)$ that satisfies \eqref{eq:IOS} and the bound 
     \begin{equation}\label{eq:IFT_bd1}
         \Vert y - y_\mathrm{d} \Vert_{V_t}
         + \Vert w \Vert_{\mathcal{L}_r^t}
         + \Vert p \Vert_{V_t}
         \leq
         \epsilon.
     \end{equation}
\end{lemma}
\begin{proof}
    To ensure that the neighborhoods are independent of the initial time $t$, we employ the implicit function theorem as presented in \cite{Hol70}. The mapping under consideration is 
    \begin{equation*}
        P_\mathrm{I}^t \colon 
        \Big(\mathbb{R}^n \times \mathcal{L}_m^t \Big)
        \times
        \Big( V_t \times \mathcal{L}_r^t \times V_t \Big)
        \to 
        \mathbb{R}^n \times \mathcal{L}_n^t \times \mathcal{L}_n^t \times \mathbb{R}^n \times \mathcal{L}_r^t
    \end{equation*}
    defined via
    \begin{equation*}
        P_\mathrm{I}^t
        \Big( (x,u), (y,w,p) \Big)
        =
        \begin{bmatrix}
            y(t) - x\\
            \dot{y} - f(y) - Bu - Fw\\
            \dot{p} + Df(y)^\top p + (y - y_\mathrm{d})\\
            p(T) - (y(T) - y_\mathrm{d}(T)) )\\
            w - \tfrac{1}{\beta} F^\top p
        \end{bmatrix}.
    \end{equation*}
    By construction, for any given $(x,u)$, a triple $(y,w,p)$ satisfies \eqref{eq:IOS} if and only if 
    $P_\mathrm{I}^t \Big( (x,u), (y,w,p) \Big) = 0$.
    We verify the assumptions posed in \cite{Hol70} using the notation introduced therein. 

    Let $\Omega$ be any bounded subset of $X \times Y$ and note 
    that $P_\mathrm{I}^t$ is continuous from $\Omega$ to $Z$, where we set 
    $X = \mathbb{R}^n \times \mathcal{L}_m^t$, 
    $Y = V_t \times \mathcal{L}_r^t \times V_t$ 
    and 
    $Z = \mathbb{R}^n \times \mathcal{L}_n^t \times \mathcal{L}_n^t \times \mathbb{R}^n \times \mathcal{L}_r^t$. 
    We set 
    $(x_0,y_0) = \Big( (y_\mathrm{d}(t),0), (y_\mathrm{d},0,0) \Big) $.
    Next, we check the assumptions denoted in \cite{Hol70} by (i)-(vii).
    \begin{enumerate}
        \item It holds that $P_\mathrm{I}^t(x_0,y_0) = 0$.
        \item The assumed regularity of $f$ ensures that $D_{(y,w,p)}P_\mathrm{I}^t$ exists and is continuous in $\Omega$.
        \item For any $(z,\omega,q) \in Y$ and $(z_0,G_1,G_2,q_T,G_3) \in Z$ it holds that 
        \begin{equation*}
            D_{(y,w,p)}P_\mathrm{I}^t(x_0,y_0) (z,\omega,q) = (z_0,G_1,G_2,q_T,G_3)
        \end{equation*}
        if and only if $(z,\omega,q)$ satisfies the system 
        \begin{equation}\label{eq:LinOptSys}
        \begin{aligned}
            \dot{z} &= Df(y_\mathrm{d})z + F\omega + G_1,
            \qquad \quad
            z(t) = z_0,\\
            \dot{q} &= - Df(y_\mathrm{d})^\top q - z + G_2,
            \qquad ~
            q(T) = z(T) +q_T, \\
            \omega &= \tfrac{1}{\beta} F^\top q + G_3.
        \end{aligned}
        \end{equation}
        This is a special case of system \eqref{eq:ILS} studied in the appendix, obtained by setting $(\bar{y},\bar{p}) = (y_\mathrm{d},0)$. According to \Cref{prop:main_linIP}, for any given $(z_0,G_1,G_2,q_T,G_3) \in Z$ \eqref{eq:LinOptSys} admits exactly one solution $(z,\omega,q)$. Hence, $D_{(y,w,p)}P_\mathrm{I}^t(x_0,y_0)$ is invertible. 
        \Cref{prop:main_linIP} additionally ensures that 
        \begin{equation*}
        	\begin{aligned}
        		&\Vert (D_{(y,w,p)}P_\mathrm{I}^t(x_0,y_0))^{-1} (z_0,G_1,G_2,q_T,G_3) \Vert_Y\\
        		&\qquad =
        		\Vert (z,\omega,q) \Vert_Y
        		\leq
        		c_\mathrm{A}^\mathrm{I} \Vert (z_0,G_1,G_2,q_T,G_3) \Vert_Z.
        	\end{aligned}
        \end{equation*}
        It follows that $\Vert (D_{(y,w,p)}P_\mathrm{I}^t(x_0,y_0))^{-1} \Vert_{\mathcal{L}(Z,Y)} \leq c_\mathrm{A}^\mathrm{I} \eqqcolon k_1$.
        \item Define 
        \begin{equation*}
            S = \left\{ 
                    \Big( (x,u), 
                    (y,w,p) \Big)
                \colon \Vert (x-y_\mathrm{d}(t),u) \Vert_X < \delta_1,~\Vert (y-y_\mathrm{d},w,p) \Vert_Y \leq \epsilon \right\},
        \end{equation*}
        with constants $\delta_1$ and $\epsilon > 0$ that are specified below. 
        \item First note that the boundedness of $\Omega$ implies existence of a uniform pointwise bound on all $y$ such that 
        $ \Big( (x,u), (y,w,p) \Big) \in \Omega$. 
        Then, due to the regularity of $f$, there exists a constant $c_f$ depending only on $\Omega$ and $f$ such that for all such $y$ and $s \in[t,T]$ it holds that 
        \begin{equation}\label{eq:bd_D2f}
            \Vert D^2f(y(s)) \Vert_{\mathcal{L}(\mathbb{R}^n;\mathbb{R}^{n,n})} \leq c_f.
        \end{equation}
        Now, for any $ \Big( (x,u), (y,w,p) \Big) \in \Omega$
        and $(z,\omega,q) \in Y$
        it follows that
        \begin{equation}\label{eq:est_proof2}
        \begin{aligned}
            &\Vert [D_{(y,w,p)}P_\mathrm{I}^t(x,u,y,w,p) - D_{(y,w,p)}P_\mathrm{I}^t(x_0,y_0)](z,\omega,q) \Vert_{Z}\\
            \leq&
            \Vert (Df(y) - Df(y_\mathrm{d}))z \Vert_{\mathcal{L}_n^t}
            +
            \Vert D^2f(y)[p,z,\cdot] \Vert_{\mathcal{L}_n^t}
            +
            \Vert (Df(y) - Df(y_\mathrm{d}))^\top q \Vert_{\mathcal{L}_n^t}.
        \end{aligned}
        \end{equation}
        Utilizing Taylor's theorem, we estimate
        \begin{equation*}
        \begin{aligned}
            &\int_t^T \Big\Vert \Big( Df(y(s)) - Df(y_\mathrm{d}) \Big) z(s) \Big\Vert^2 \, \mathrm{d}s\\
            &\leq
            \int_t^T  
            \Big\Vert \int_0^1  D^2f \Big( y_\mathrm{d}(s) + \theta (y(s)-y_\mathrm{d}(s)) \Big) (y(s)-y_\mathrm{d}(s))  \, \mathrm{d}\theta \Big\Vert_{\mathbb{R}^{n,n}}^2
             \, \mathrm{d}s
            ~
            \Vert z \Vert_{V_t}^2\\
            &\leq
            c_f^2 \Vert y - y_\mathrm{d} \Vert_{V_t}^2 \Vert z \Vert_{V_t}^2. 
        \end{aligned}
        \end{equation*}
        An analogous estimate follows for the third summand on the right hand side of \eqref{eq:est_proof2}. Similarly, we obtain that
        \begin{equation*}
        \begin{aligned}
            \int_t^T \Vert D^2f(y(s))[p(s),z(s),\cdot] \Vert \, \mathrm{d}s
            \leq
            c_f^2 \Vert p \Vert_{V_t}^2 \Vert z \Vert_{V_t}^2.
        \end{aligned}
        \end{equation*}
        In summary, it follows that
        \begin{equation*}
        \begin{aligned}
            &\Vert [D_{(y,w,p)}P_\mathrm{I}^t(x,u,y,w,p) - D_{(y,w,p)}P_\mathrm{I}^t(x_0,y_0)]\Vert_{\mathcal{L}(Y;Z)}\\
            &\leq
            c_f (
            2 \Vert y - y_\mathrm{d} \Vert_{V_t} + \Vert p \Vert_{V_t}
            )
            \leq 
            2 c_f \Vert (y,w,p) - (y_\mathrm{d},0,0) \Vert_{Y}.
        \end{aligned}
        \end{equation*}
        Hence, the assumption is satisfied with $g_1(a,b) = 2 c_f b$.
        \item For any $(x,u) \in X$ it holds that
        \begin{equation*}
            \Big\Vert P_\mathrm{I}^t
            \Big( (x,u), 
            (y_\mathrm{d},0,0) \Big)
            \Big\Vert_Z
            =
            \Vert B u \Vert_{\mathcal{L}_n^t}
            +
            \Vert y_\mathrm{d}(t) - x \Vert 
        \end{equation*}
        Hence, the assumption is fulfilled with $g_2(a) = \max(1,\Vert B \Vert_2) a$.
        \item Finally, we specify the constants appearing in (iv) as 
        \begin{equation*}
            \delta_1 = \kappa (8 k_1^2 c_f \max(1,\Vert B \Vert_2))^{-1},
            \qquad \qquad
            \epsilon = \kappa (4 k_1 c_f)^{-1}
            ,
        \end{equation*}
        where $\kappa \in (0,1]$. For any such $\kappa$ it holds that 
        \begin{equation*}
            k_1 g_1 (\delta_1,\epsilon) \leq \tfrac{1}{2},
            \qquad \qquad 
            k_1 g_2(\delta_1)  \leq \tfrac{\epsilon}{2}.
        \end{equation*}
        Also, by choosing a sufficiently small $\kappa$, we ensure that indeed $S \subset \Omega$, where $S$ is the set defined in (iv).
    \end{enumerate}
    Since all assumptions are satisfied, it follows the existence of a continuous mapping $\mathcal{F} \colon \{ (x,u) \in X \colon \Vert x - y_\mathrm{d}(t)\Vert + \Vert u \Vert_{\mathcal{L}_m^t} < \delta_1 \} \to \{ (y,w,p) \colon \Vert y - y_\mathrm{d} \Vert_{V_t} + \Vert w \Vert_{\mathcal{L}_r^t} + \Vert p \Vert_{V_t} \leq \epsilon \}$ such that $(y,w,p) = \mathcal{F}(x,u)$ is the only element satisfying 
    $P_\mathrm{I}^t
        \Big( (x,u), 
        (y,w,p) \Big)
        = 0$
    and 
    $\Vert y - y_\mathrm{d} \Vert_{V_t} + \Vert w \Vert_{\mathcal{L}_r^t} + \Vert p \Vert_{V_t} \leq \epsilon$. This finishes the proof. 
\end{proof}
The following corollary ensures that, for $(x,u)$ sufficiently close to $(y_\mathrm{d}(t),0)$, \eqref{eq:IP_cost}-\eqref{eq:IP_constr} admits a unique solution and is equivalent to its optimality condition.  
\begin{corollary}\label{lem:IOS_suff}
    Let $t \in [0,T)$ be fixed. There exist a constant $\delta_2 \in (0,\delta_1]$, such that for all $(x,u) \in \mathbb{R}^n \times \mathcal{L}_m^t$ satisfying $\Vert x - y_\mathrm{d}(t) \Vert + \Vert u \Vert_{\mathcal{L}_m^t} < \delta_2$, the inner problem \eqref{eq:IP_cost}-\eqref{eq:IP_constr} admits exactly one solution $(\bar{y},\bar{w})$. Further, this solution,
    together with its associated adjoint $p$, is the unique solution to the optimality system \eqref{eq:IOS} and there exists a constant $c_4$ independent of $t$ such that 
    \begin{equation*}
    	\max \Big(
        \Vert \bar{y} - y_\mathrm{d} \Vert_{V_t}^2,
        \Vert \bar{w} \Vert_{\mathcal{L}_r^t}^2,
        \Vert p \Vert_{V_t}^2 
        \Big)
        \leq
        c_4 \Big( \Vert x - y_\mathrm{d}(t) \Vert^2 
    	+
    	\Vert u \Vert_{\mathcal{L}_m^t}^2 \Big).%,\\
    \end{equation*}
\end{corollary}
\begin{proof}
    For now set $\delta_2 = \delta_1$ and let $\Vert x - y_\mathrm{d}(t) \Vert + \Vert u \Vert_{\mathcal{L}_m^t} < \delta_2$. Further, let $(\bar{y},\bar{w},p)$ be a solution to \eqref{eq:IOS}. 
    We commence by showing that is satisfies the asserted estimate. This will show that, after a possible decrease of $\delta_2$, any solution to \eqref{eq:IOS} satisfies the bound \eqref{eq:IFT_bd1}. 
    We turn to proving the asserted estimates.
    By \Cref{lem:traj_est} and the optimality conditions from \eqref{eq:IOS}, it holds that
    \begin{equation*}
        \Vert \bar{y} - y_\mathrm{d} \Vert_{\mathcal{C}_t}^2 + \Vert \bar{y} - y_\mathrm{d} \Vert_{\mathcal{L}_n^t}^2
        \leq 
        c_1 \Big( \Vert x - y_\mathrm{d}(t) \Vert^2 
        + \Vert u \Vert_{\mathcal{L}_m^t}^2 
        + \Vert \tfrac{1}{\beta} F^\top p \Vert_{\mathcal{L}_r^t}^2 \Big).
    \end{equation*}
    With \Cref{lem:IP_adj} it follows that
    \begin{equation*}
    \begin{aligned}
        \Vert p \Vert_{\mathcal{L}_n^t}^2
        &\leq 
        T e^{T(2L_f+1)} \Big( \Vert \bar{y} - y_\mathrm{d} \Vert_{\mathcal{L}_n^t}^2 + \Vert \bar{y}(T) - y_\mathrm{d}(T) \Vert^2 \Big)\\
        &\leq 
        c_1^2 \Big( \Vert x - y_\mathrm{d}(t) \Vert^2 
        +
        \Vert u \Vert_{\mathcal{L}_m^t}^2 \Big)
        +
        c_1 \, T e^{T(2L_f+1)} \, \Vert F \Vert_2^2 \tfrac{1}{\beta^2} \Vert p \Vert_{\mathcal{L}_n^t}^2\\
        &\leq 
        c_1^2 \Big( \Vert x - y_\mathrm{d}(t) \Vert^2 
        +
        \Vert u \Vert_{\mathcal{L}_m^t}^2 \Big)
        +
        \tfrac{c_1^2}{\beta^2} \Vert p \Vert_{\mathcal{L}_n^t}^2.
    \end{aligned}
    \end{equation*}
    Due to \Cref{ass:beta}, there exists a constant $c$ independent of $t$, such that  
    \begin{equation*}
        \Vert p \Vert_{\mathcal{L}_n^t}^2
        \leq 
        c \Big( \Vert x - y_\mathrm{d}(t) \Vert^2 
        +
        \Vert u \Vert_{\mathcal{L}_m^t}^2 \Big).
    \end{equation*}
    An analogue estimate for $\Vert \bar{w} \Vert_{\mathcal{L}_r^t}^2$ follows from \eqref{eq:IOS}. \Cref{lem:traj_est} yields an appropriate estimate of $\Vert \bar{y} - y_\mathrm{d} \Vert_{V_t}^2$. Finally, an estimate for $\Vert p \Vert_{V_t}^2$ follows with \Cref{lem:IP_adj} and an appropriate decrease of $\delta_2$ ensures that any solution $(\bar{y},\bar{w},p)$ of \eqref{eq:IOS} satisfies the norm bound from \eqref{eq:IFT_bd1}. From \Cref{lem:IFT_I} it follows that $(\bar{y},\bar{w},p)$ is the unique solution to \eqref{eq:IOS}. 
    According to \Cref{lem:exMin_IP}, there exists at least one minimizer, and hence, $(\bar{y},\bar{w},p)$ is the unique minimizer.
\end{proof}
After showing that the inner optimization of \eqref{eq:P_cost}-\eqref{eq:P_constr} is equivalent to its first order optimality system \eqref{eq:IOS}, we can reformulate the inf-sup problem as a minimization problem.  
\begin{corollary}\label{cor:RP}
    Let $t \in [0,T)$ be fixed. There exists a constant $\delta_3 \in (0,\delta_2]$, such that for all $x \in \mathbb{R}^n$ satisfying $\Vert x - y_\mathrm{d}(t) \Vert < \delta_3$, it holds that
    \begin{enumerate}
        \item Any $u \in \mathcal{L}_m^t$ contributing to the infimum in \eqref{eq:P_cost}-\eqref{eq:P_constr} satisfies
        \begin{equation*}
            \Vert u \Vert_{\mathcal{L}_m^t}^2 \leq c_1 \Vert x - y_\mathrm{d}(t) \Vert^2.
        \end{equation*}
        \item For any $u \in \mathcal{L}_m^t$ contributing to the outer infimum in \eqref{eq:P_cost}-\eqref{eq:P_constr} it holds that
        \begin{equation*}
            \Vert x - y_\mathrm{d}(t) \Vert + \Vert u \Vert_{\mathcal{L}_m^t}
            <
            \delta_2.
        \end{equation*}
        \item The inf-sup problem \eqref{eq:P_cost}-\eqref{eq:P_constr} is equivalent to
        \begin{align}
            &\inf_{u \in \mathcal{L}_m^t} \, J^\mathrm{r}(y,p,u;t)
            \qquad \text{subject to}
            \label{eq:RP_cost}
            \\
            &\quad \dot{y}(s) = f(y(s)) + B u(s) + \tfrac{1}{\beta}FF^\top p(s),
            \qquad y(t) = x,
            \label{eq:RP_constr_y}
            \\
            &\quad \dot{p}(s) = - Df(y(s))^\top p(s) - y(s),
            \qquad \qquad ~ p(T) = y(T),
            \label{eq:RP_constr_p}
        \end{align}
        where
        \begin{equation*}
            J^\mathrm{r}(y,p,u;t)
            =
            \frac{1}{2} 
            \int_t^T \Vert y(s) - y_\mathrm{d}(s) \Vert^2 + \Vert u(s) \Vert^2 - \tfrac{1}{\beta} \Vert F^\top p(s) \Vert^2 \, \mathrm{d}s
            + \frac{1}{2} \Vert y(T) - y_\mathrm{d}(T) \Vert^2.
        \end{equation*}
        \end{enumerate}
\end{corollary}
\begin{proof}   
    We begin by proving (i). First, we show that the squared norm of $u$ yields a lower bound for the associated inner maximization. To that end, for any $u \in \mathcal{L}_m^t$ and $w \in \mathcal{L}_r^t$ denote by $y[u,w]$ the unique weak solution to 
    \begin{equation*}
        \dot{y} = f(y) + Bu + Fw,
        \qquad y(t) = x.
    \end{equation*}
    Then, for any fixed $u$, it holds that
    \begin{equation*}
        \sup_{w \in \mathcal{L}_r^t} J(y[u,w],u,w;t) 
        \geq
        J(y[u,0],u,0;t)
        \geq \frac{1}{2} \Vert u \Vert_{\mathcal{L}_m^t}^2.
    \end{equation*}
    Next, we derive an upper bound for the inf-sup value. 
    With \Cref{lem:traj_est}, we find that
    \begin{equation*}
    \begin{aligned}
        2 \inf_{u \in \mathcal{L}_m^t} \, \sup_{w \in \mathcal{L}_r^t} \, J(y[u,w],u,w;t)
        &\leq 
        2 \sup_{w \in \mathcal{L}_r^t} \, J(y[0,w],0,w;t)\\
        \leq 
        &\sup_{w \in \mathcal{L}_r^t} c_1 \Big( \Vert x - y_\mathrm{d}(t) \Vert^2 + \Vert w \Vert_{\mathcal{L}_r^t}^2 \Big) - \beta \Vert w \Vert_{\mathcal{L}_r^t}^2.
    \end{aligned}
    \end{equation*}
    Since $c_1 - \beta <0$, it follows that 
    \begin{equation}\label{eq:est_proof10}
        \inf_{u \in \mathcal{L}_m^t} \, \sup_{w \in \mathcal{L}_r^t} \, J(y[u,w],u,w;t)
        \leq \frac{c_1}{2} \Vert x - y_\mathrm{d}(t)\Vert^2. 
    \end{equation}
    Combining the two estimates, yields (i). Now, it follows that, for all $\Vert x - y_\mathrm{d}(t) \Vert < \delta_3$ and $u$ relevant to the infimum, it holds that
    \begin{equation*}
        \Vert x - y_\mathrm{d}(t) \Vert + \Vert u \Vert_{\mathcal{L}_m^t}
        < \delta_3 + \frac{c_1}{2} \delta_3^2.
    \end{equation*}
    Hence, choosing a sufficiently small $\delta_3$ yields (ii).
    
    We turn to (iii) and observe that (ii) justifies an application of \Cref{lem:IOS_suff}. Then, for any fixed $u$, the inner maximization is equivalent to the associated optimality system \eqref{eq:IOS}. Inserting the optimality condition for $w$ into the state equation yields (iii).
\end{proof}

The reduced formulation \eqref{eq:RP_cost}-\eqref{eq:RP_constr_p} is more suitable for a local analysis than the inf-sup formulation.

%
%%%%%%%%%%%%%%%%%%%%%%%%%%%%%%%%%%%%%%%%%%%%%%%%%%%%%%%%%%%%%%%%%%%%%%%%%%%%%%%
%%%%%%%%%%%%%%%%%%%%%%%%%%%%%%%%%%%%%%%%%%%%%%%%%%%%%%%%%%%%%%%%%%%%%%%%%%%%%%%
\subsection{Analysis of the reduced problem}\label{subs:RP}
%%%%%%%%%%%%%%%%%%%%%%%%%%%%%%%%%%%%%%%%%%%%%%%%%%%%%%%%%%%%%%%%%%%%%%%%%%%%%%%
%%%%%%%%%%%%%%%%%%%%%%%%%%%%%%%%%%%%%%%%%%%%%%%%%%%%%%%%%%%%%%%%%%%%%%%%%%%%%%%
%
This subsection presents the proof that, for initial values $x$ sufficiently close to $y_\mathrm{d}(t)$, \eqref{eq:RP_cost}-\eqref{eq:RP_constr_p} is well-posed. Further, the regularity of the solution's dependence on $x$ is investigated. First, existence of a solution is shown. 
\begin{lemma}\label{lem:existence_RP}
    Let $t \in [0,T)$ and assume $\Vert x - y_\mathrm{d}(t) \Vert < \delta_3$. Then there exists at least one solution to \eqref{eq:RP_cost}-\eqref{eq:RP_constr_p}. Further, there exists a constant $c_5$ independent of $t$ and $x$ such that every solution $(\bar{y},\bar{p},\bar{u})$ satisfies
    \begin{equation*}
        \max \Big(
        \Vert \bar{y} - y_\mathrm{d} \Vert_{V_t}^2,
        \Vert \bar{u} \Vert_{\mathcal{L}_m^t}^2,
        \Vert \bar{p} \Vert_{V_t}^2
        \Big)
        \leq
        c_5 \Vert x - y_\mathrm{d}(t) \Vert^2.
    \end{equation*}
\end{lemma}
\begin{proof}
    Due to the assumption on $x$ and $u$, \Cref{cor:RP} applies. Then, (i) yields that any $u$ relevant to the minimization satisfies $\Vert u \Vert_{\mathcal{L}_m^t}^2 \leq c_1 \Vert x - y_\mathrm{d}(t) \Vert^2$. Further, \Cref{cor:RP}(ii) implies that $\Vert x - y_\mathrm{d}(t) \Vert + \Vert u \Vert_{\mathcal{L}_m^t} < \delta_2$. Hence, according to \Cref{lem:IOS_suff}, for any such $u$, there exists exactly one pair $(y[u],p[u]) = (\bar{y},p) = (\bar{y},\tfrac{1}{\beta}FF^\top \bar{w})$ satisfying \eqref{eq:RP_constr_y}-\eqref{eq:RP_constr_p}.
    We abbreviate $J^\mathrm{r}(y,p,u;t) = J^\mathrm{r}(y,p,u)$ and denote $j = \inf_{u \in \mathcal{L}_m^t} J^\mathrm{r}(y[u],p[u],u)$. In the proof of \Cref{cor:RP} it was already established that $j \leq \frac{c_1}{2} \Vert x - y_\mathrm{d}(t) \Vert^2$. Utilizing the estimate from \Cref{lem:IP_adj}, we find that
    \begin{equation*}
    \begin{aligned}
        2 J^\mathrm{r}(y[u],p[u],u)
        &\geq 
        \Vert y - y_\mathrm{d} \Vert_{\mathcal{L}_n^t}^2 + \Vert y(T) - y_\mathrm{d}(T)\Vert^2
        - \tfrac{\Vert F \Vert_2^2}{\beta} \Vert p \Vert_{\mathcal{L}_n^t}^2\\
        &\geq 
        (1 - \tfrac{c_1}{\beta}) \Big( \Vert y - y_\mathrm{d} \Vert_{\mathcal{L}_n^t}^2 + \Vert y(T) - y_\mathrm{d}(T) \Vert^2 \Big)
        \geq 0.
    \end{aligned}
    \end{equation*}
    It follows that $-\infty< j < \infty$. Now, let $(y_k,p_k,u_k)$ be a sequence such that 
    $J^\mathrm{r}(y_k,p_k,u_k) \to j$ for $k \to \infty$ and for all $k$ it holds that 
    $\Vert u_k \Vert_{\mathcal{L}_m^t} + \Vert x - y_\mathrm{d}(t)\Vert < \delta_2$ and
    \begin{equation}\label{eq:constr_k}
    \begin{alignedat}{2}
        & \dot{y}_k(s) = f(y_k(s)) + B u_k(s) + \tfrac{1}{\beta}FF^\top p_k(s),
        \qquad &&y(t) = x,\\
        & \dot{p}_k(s) = - Df(y_k(s))^\top p_k(s) - (y_k(s) - y_\mathrm{d}(s)),
        \qquad \qquad ~ &&p_k(T) = y_k(T) - y_\mathrm{d}(T).
    \end{alignedat}
    \end{equation}
    The estimate from \Cref{lem:IOS_suff} yields that 
    $y_k$, $p_k$, and $u_k$ are bounded in their respective spaces and we extract a subsequence (also denoted by $(y_k,p_k,u_k)$) such that for $k \to \infty$
    \begin{equation}\label{eq:conv_minS}
    \begin{aligned}
        &y_k \rightharpoonup \bar{y}, \qquad p_k \rightharpoonup \bar{p}
        \qquad \text{in}~\mathcal{H}_n^t,
        \qquad \qquad \qquad 
        u_k \rightharpoonup \bar{u} \qquad \text{in}~\mathcal{L}_m^t,\\
        &y_k \to \bar{y}, \qquad p_k \to \bar{p}
        \qquad \text{in}~\mathcal{L}_n^t ~\text{and}~\mathcal{C}_t.
    \end{aligned}
    \end{equation}
    The regularity of $f$ and the pointwise bounds on $y_k$ and $p_k$ allow moving to the limit in \eqref{eq:constr_k} and we find that $(\bar{y},\bar{p},\bar{u})$ satisfies \eqref{eq:RP_constr_y}-\eqref{eq:RP_constr_p}. Utilizing \eqref{eq:conv_minS} and the weak lower semi continuity of $\Vert \cdot \Vert_{\mathcal{L}_m^t}^2$ yields that $(\bar{y},\bar{p},\bar{u})$ is a minimizer. The asserted estimates follow with \Cref{lem:IOS_suff} and the fact that $\Vert \bar{u} \Vert_{\mathcal{L}_m^t}^2 \leq c_1 \Vert x - y_\mathrm{d}(t) \Vert^2$.
\end{proof}
We proceed by deriving the necessary optimality condition for the reduced problem. In \eqref{eq:RP_cost}-\eqref{eq:RP_constr_p} both $y$ and $p$ are considered as components of the state trajectory. Consequently, we obtain an adjoint state for each of them. 
\begin{lemma}\label{lem:OCP_RP}
	Let $t \in [0,T)$ and assume $\Vert x -y_\mathrm{d}(t)\Vert < \delta_3$. Let $(\bar{y},\bar{p},\bar{u})$ be a solution to \eqref{eq:RP_cost}-\eqref{eq:RP_constr_p}. Then there exist $\gamma \in V_t$ and $\rho \in V_t$ such that 
	\begin{equation*}
	\begin{alignedat}{2}
		\dot{\gamma} &= -Df(\bar{y})^\top \gamma 
			+ D^2f(\bar{y})[\bar{p},\rho,\cdot] + \rho + (\bar{y} - y_\mathrm{d}),
			\qquad &&\gamma(T) = -\rho(T) - (\bar{y}(T) -y_\mathrm{d}(T)),\\
			\dot{\rho} &= Df(\bar{y}) \rho - \tfrac{1}{\beta} FF^\top (\gamma + \bar{p}),
			\qquad &&\rho(t) = 0,\\
			\bar{u} &= B^\top \gamma. &&
	\end{alignedat}
	\end{equation*}
\end{lemma}
\begin{proof}
    Utilizing that \eqref{eq:RP_cost}-\eqref{eq:RP_constr_p} is equivalent to 
	\begin{equation*}
		\min_{y,p,u} J(y,p,u)
		\qquad \text{subject to}~
		G(y,p,u) = 0,
	\end{equation*} 
	where $J(y,p,u) = J^\mathrm{r}(y,p,u;t)$ and 
	\begin{equation*}
		G \colon (y,p,u) \in V_t \times V_t \times \mathcal{L}_m^t
		\mapsto
		\begin{bmatrix}
			\dot{y} - f(y) - Bu - \tfrac{1}{\beta} FF^\top p\\
			y(t) - x\\
			\dot{p} + Df(y)^\top p + (y - y_\mathrm{d})\\
			p(T) - (y(T) - y_\mathrm{d}(T) )
		\end{bmatrix} 
		\in \mathcal{L}_n^t \times \mathbb{R}^n \times \mathcal{L}_n^t \times \mathbb{R}^n,
	\end{equation*}
    the proof can be done using standard techniques.
\end{proof}
For sufficiently small initial values, the optimality condition reduces to a more classical form. 
\begin{proposition}\label{prop:OCP_P}
	Let $t \in [0,T)$. There exists $\delta_4 \in (0,\delta_3]$ independent of $t$ such that for all $\Vert x - y_\mathrm{d}(t) \Vert < \delta_4$ the following holds. 
	Let $(\bar{y},\bar{u},\bar{w})$ be a solution of \eqref{eq:P_cost}-\eqref{eq:P_constr} and denote by $p$ the unique solution of 
	\begin{equation*}
		\dot{p} = -Df(\bar{y})^\top p - (\bar{y}-y_\mathrm{d}),
		\qquad p(T) = \bar{y}(T) - y_\mathrm{d}(T).
	\end{equation*}
	Then, it holds that 
	\begin{equation*}
		\bar{u} = -B^\top p,
		\qquad \qquad
		\bar{w} = \tfrac{1}{\beta} F^\top p.
	\end{equation*}
    Further, it holds that $\bar{y} \in \mathcal{C}_t^2$, $\bar{u} \in \mathcal{C}_t^1$, $\bar{w} \in \mathcal{C}_t^1$, and $\bar{p} \in \mathcal{C}_t^1$.
	\end{proposition}
	\begin{proof}
	For now set $\delta_4 = \delta_3$ and assume that  $\Vert x - y_\mathrm{d}(t) \Vert < \delta_4$.
	Then \Cref{cor:RP} implies that $(\bar{y},p)$ is a solution of \eqref{eq:RP_cost}-\eqref{eq:RP_constr_p} and it directly follows $\bar{w} = \tfrac{1}{\beta}F^\top p$.
	Now, let $(\gamma,\rho)$ be as in \Cref{lem:OCP_RP}. 
    
	The remainder of this proof is dedicated to showing that $\gamma = -p$, which then implies that $\bar{u} = B^\top \gamma = -B^\top p $.
	To that end, we denote $\eta = \gamma + p$. Adding the equations satisfied by $\gamma$ and $p$, respectively, we find that 
	\begin{equation*}
		\dot{\eta} 
		=
		-Df(\bar{y})^\top \eta 
		+ D^2f(\bar{y}) [p,\cdot,\cdot] \rho + \rho,
		\qquad \eta(T) = - \rho(T).
	\end{equation*}
	Using standard methods, one can show that 
	\begin{equation}\label{eq:est_proof4}
	\begin{aligned}
		\Vert \eta \Vert_{\mathcal{L}_n^t}^2
		&\leq 
		T e^{T(2L_f+2)} \Big( \Vert \rho(T) \Vert^2
		+ \Big\Vert D^2f(\bar{y}) [p,\cdot,\cdot] \rho \Big\Vert_{\mathcal{L}_n^t}^2 
		+ \Vert \rho \Vert_{\mathcal{L}_n^t}^2 \Big)\\
		&\leq
		\Big(
		1 + \sup_{\tau \in [t,T]} \Vert D^2f(\bar{y}(\tau)) \Vert_{\mathcal{L}(\mathbb{R}^n;\mathbb{R}^{n,n})}^2 \Vert p \Vert_{V_t}^2
		\Big)
		T e^{T(2L_f+2)} \Big( \Vert \rho(T) \Vert^2
		+ \Vert \rho \Vert_{\mathcal{L}_n^t}^2 \Big).
	\end{aligned}
	\end{equation}
	According to \Cref{lem:existence_RP}, it holds that $\Vert \bar{y} - y_\mathrm{d} \Vert_{V_t}^2 \leq c_5 \Vert x - y_\mathrm{d}(t) \Vert^2 < c_5 \delta_4^2 $, yielding a uniform pointwise bound for $\bar{y}$ independent of $x$ and $t$. Consequently, there exists $c$ independent of $x$ and $t$, such that 
	$\sup_{\tau \in [t,T]} \Vert D^2f(\bar{y}(\tau)) \Vert_{\mathcal{L}(\mathbb{R}^n;\mathbb{R}^{n,n})}^2 \leq c$.
	From the equation satisfied by $\rho$, it straight forwardly follows that 
	\begin{equation*}
	\begin{aligned}
		\Vert \rho(T) \Vert^2 
		+ 
		\Vert \rho \Vert_{\mathcal{L}_n^t}^2
		&\leq 
		(1+T) e^{2T L_f} \Vert \tfrac{1}{\beta}FF^\top \eta \Vert_{\mathcal{L}_n^t}^2
		\leq 
		(1+T) e^{2T L_f} \tfrac{\Vert F \Vert_2^4}{\beta^2} \Vert \eta \Vert_{\mathcal{L}_n^t}^2\\
		&\leq 
		(1+T) e^{2T L_f} \tfrac{\Vert F \Vert_2^4}{\beta^2}
		\Big(
		1 + c \Vert p \Vert_{V_t}^2
		\Big)
		T e^{T(2L_f+2)} \Big( \Vert \rho(T) \Vert^2
		+ \Vert \rho \Vert_{\mathcal{L}_n^t}^2 \Big)\\
		&\leq
		\tfrac{c_1^2}{\beta^2} \Big(
		1 + c \Vert p \Vert_{V_t}^2
		\Big)
		\Big( \Vert \rho(T) \Vert^2
		+ \Vert \rho \Vert_{\mathcal{L}_n^t}^2 \Big).
	\end{aligned}
	\end{equation*}
	Due to \Cref{ass:beta}, it holds that $\tfrac{c_1^2}{\beta^2}<1$. \Cref{lem:existence_RP} ensures that $\Vert p \Vert_{V_t}^2 \leq c_5 \Vert x - y_\mathrm{d}(t) \Vert^2 < c_5 \delta_4^2$. Hence, an appropriate decrease of $\delta_4$ yields that 
	\begin{equation*}
		\tfrac{c_1^2}{\beta^2} \Big(
		1 + c \Vert p \Vert_{V_t}^2
		\Big) <1.
	\end{equation*}
	It readily follows that $\rho = 0$ and consequently $\gamma = -p$.
    The regularity of optimal trajectories, controls, and adjoints follows directly from the optimality conditions.
\end{proof}
Analogously to \Cref{lem:IFT_I}, we show that, for appropriate initial states, the optimality system 
\begin{equation}\label{eq:OS}%\tag{OS}
\begin{aligned}
	\dot{y} &= f(y) + Bu + Fv,
	\qquad\qquad\qquad~~ y(t) = x,\\
	\dot{p} &= -Df(y)^\top p - (y - y_\mathrm{d} ),
	\qquad\qquad p(T) = y(T) - y_\mathrm{d}(T),\\
	u &= -B^\top p,
    \qquad\qquad\qquad\qquad\quad\qquad\quad
	w = \tfrac{1}{\beta}F^\top p,
\end{aligned}
\end{equation}
admits a locally unique solution.
To that end, for any fixed $t \in[0,T)$, we define the mapping
\begin{equation}\label{eq:Phi_def}
	\Phi^t \colon \mathcal{Y}^t \to \mathcal{Z}^t,
	\qquad 
	\Phi_t(y,u,w,p)
	= 
	\begin{bmatrix}
		y(t)\\
		\dot{y} - f(y) - Bu - Fw\\
		\dot{p} + Df(y)^\top p + (y-y_\mathrm{d})\\
		p(T) - (y(T)-y_\mathrm{d}(T))\\
		u + B^\top p\\
		w - \tfrac{1}{\beta} F^\top p 
	\end{bmatrix},
\end{equation}
where $\mathcal{Y}^t = V_t \times \mathcal{L}_m^t \times \mathcal{L}_r^t \times V_t$
and $\mathcal{Z}^t = \mathbb{R}^n \times \mathcal{L}_n^t \times \mathcal{L}_n^t \times \mathbb{R}^n \times \mathcal{L}_m^t \times \mathcal{L}_r^t$.
For convenience, we denote 
$ U_\epsilon^t = \{ x \in \mathbb{R}^n \colon \Vert x - y_\mathrm{d}(t) \Vert < \epsilon \} $.

\begin{lemma}\label{lem:ITF_magic_P}
	Let $t \in [0,T)$. There exist constants $\delta_5$ and $\Tilde{\epsilon}>0$ independent of $t$ such that for every $x \in \mathbb{R}^n$ with $\Vert x - y_\mathrm{d}(t) \Vert < \delta_5$ there exists exactly one triple $(y,u,w) = (y[x],u[x],w[x])$ that satisfies \eqref{eq:OS} and the bound 
	\begin{equation}\label{eq:normBD_P}
		\Vert y - y_\mathrm{d}\Vert_{V_t} 
		+
		\Vert u \Vert_{\mathcal{L}_m^t}
		+
		\Vert w \Vert_{\mathcal{L}_r^t}
		\leq \Tilde{\epsilon}.
	\end{equation}
	Further, the mappings 
	\begin{equation*}
	\begin{aligned}
		&x \in U_{\delta_5}^t \mapsto y[t,x] \in V_t,
		\qquad \qquad
		x \in U_{\delta_5}^t \mapsto u[t,x] \in \mathcal{L}_m^t,\\
		&x \in U_{\delta_5}^t \mapsto w[t,x] \in \mathcal{L}_r^t,
		\qquad \qquad
		x \in U_{\delta_5}^t \mapsto p[t,x] \in V_t,
	\end{aligned}
	\end{equation*}
	are twice continuously differentiable. 
\end{lemma}
\begin{proof}
	Again, we apply the implicit function theorem presented in \cite{Hol70}. The mapping under consideration is 
	\begin{equation*}
		P^t \colon \mathbb{R}^n \times \mathcal{Y}^t \to \mathcal{Z}^t,
		\qquad 
		P^t
            \Big( x, %\\
			(y, u, w, p) \Big)
		=
		\Phi^t(y,u,w,p) - (x,0,0,0,0,0).
	\end{equation*}
	For any initial condition $x$, the quadruple $(y, u, w, p)$ satisfies the associated optimality system \eqref{eq:OS} if and only if 
    $P^t \Big( x, (y, u, w, p) \Big) = 0$.
	In the following, we denote the partial derivative of $P^t$ with respect to $(y,u,w,p)$ by $D_\mathcal{Y}P^t$. 
	Again, we verify the assumptions using the notation presented in \cite{Hol70}. To that end, we set $X = \mathbb{R}^n$, $Y = \mathcal{Y}^t$, and $Z = \mathcal{Z}^t$. Now, let $\Omega$ be any bounded subset of $X \times Y$, then $P^t$ is continuous from $\Omega$ to $Z$. For the anchor point we set 
    $(x_0,y_0) = \Big( y_\mathrm{d}(t), (y_\mathrm{d},0,0,0) \Big)$. We proceed by checking the assumptions (i)-(vii).
	\begin{enumerate}
		\item By construction, it holds that $P^t(x_0,y_0) = 0$.
		\item \Cref{ass:general} ensures that $D_\mathcal{Y}P^t$ exists and is continuous in $\Omega$.
		\item For any $x \in X = \mathbb{R}^n$, $(z,v,\omega,q) \in Y$, and $(z_0,G_1,G_2,q_T,G_3,G_4) \in Z$ it holds that 
		\begin{equation*}
			D_\mathcal{Y}P^t
				\Big( y_\mathrm{d}(t), 
				(y_\mathrm{d} ,0,0,0) \Big)
			(z,v,\omega,q)
			=
			(z_0,G_1,G_2,q_T,G_3,G_4),
		\end{equation*}
		if and only if $(z,v,\omega,q)$ satisfies the system 
        \begin{equation}\label{eq:linSys_P}
		\begin{aligned}
			\dot{z} &= Df(y_\mathrm{d})z + Bv + F \omega + G_1,
			\qquad~ z(t) = z_0,\\
			\dot{q} &= -Df(y_\mathrm{d})^\top q - z + G_2,
			\qquad \qquad q(T) = z(T) + q_T,\\
			v &= -B^\top q + G_3,
            \qquad\qquad\quad 
            \omega = \tfrac{1}{\beta}F^\top q + G_4.
		\end{aligned}
		\end{equation}
        According to \Cref{prop:main_linP}, this system admits a unique solution $(z,v,\omega,q)$. Consequently, $D_\mathcal{Y}P^t(x_0,y_0)$ is invertible. \Cref{prop:main_linP} further ensures existence of $k_1 \coloneqq c_\mathrm{A}$ independent of $t$ and $(z_0,G_1,G_2,q_T,G_3,G_4)$ such that
        \begin{equation*}
        \begin{aligned}
            \Vert D_\mathcal{Y}P^t(x_0,y_0)^{-1}(z_0,G_1,G_2,q_T,G_3,G_4) \Vert_{Y}
            &=
            \Vert (z,v,\omega,q) \Vert_{Y}\\
            &\leq 
            c_\mathrm{A} \Vert (z_0,G_1,G_2,q_T,G_3,G_4) \Vert_Z.
        \end{aligned}
        \end{equation*}
        It follows that 
        $\Vert D_\mathcal{Y}P(x_0,y_0)^{-1} \Vert_{\mathcal{L}(Z,Y)} \leq k_1$.
		\item We set 
		\begin{equation*}
			S = \left\{ 
				\Big( x, %\\
				(y,u,w,p) \Big)
			\colon \Vert x - y_\mathrm{d}(t) \Vert < \delta_5, \Vert (y-y_\mathrm{d},u,w,p) \Vert_Y \leq \Tilde{\epsilon} \right\}.
		\end{equation*}
		The constants $\delta_5 $ and $\Tilde{\epsilon}$ will be specified below.
		\item Entirely analogously to (v) in the proof of \Cref{lem:IFT_I}, we set $g_1(a,b) = 2 c_f b$ and obtain that, for all $(x,y,u,w,p) \in \Omega$ it holds that 
		\begin{equation*}
			\Vert D_\mathcal{Y}P^t(x,y,u,w,p)
			- D_\mathcal{Y}P^t(x_0,y_0)
			 \Vert_{\mathcal{L}(Y,Z)}
			 \leq g_1(\Vert x - y_\mathrm{d}(t) \Vert, \Vert (y-y_\mathrm{d},u,w,p) \Vert_Y).
		\end{equation*}
		\item We set $g_2(a) = a$ and obtain that, for any $x$ it holds that 
		\begin{equation*}
			\left \Vert P^t(x,y_0)\right\Vert_Z
			=
		\left\Vert P^t
				\Big(x, 
				(y_\mathrm{d},0,0,0) \Big)
            \right\Vert_Z
			= \Vert x - y_\mathrm{d}(t) \Vert 
			= g_2(\Vert x - y_\mathrm{d}(t) \Vert).
		\end{equation*}
		\item We specify the constants defined in (iv) as
		\begin{equation*}
			\delta_5 = \frac{\kappa}{8 k_1^2 c_f }, 
			\qquad \qquad 
			\Tilde{\epsilon} = \frac{\kappa}{4 k_1 c_f},
		\end{equation*}
		where again choosing a sufficiently small $\kappa \in (0,1]$ ensures $S \subset \Omega$. Further, it holds that
		\begin{equation*}
			k_1 g_1(\delta_5,\Tilde{\epsilon}) \leq \frac{1}{2},
			\qquad \qquad
			k_1 g_2(\delta_5) \leq \frac{\epsilon}{2}.
		\end{equation*}
	\end{enumerate}
	Now, according to \cite{Hol70}, there exists a continuous operator $\mathcal{F} \colon U_{\delta_5} \to \{ (y,u,w,p) \in Y \colon \Vert (y-y_\mathrm{d},u,w,p) \Vert_Y \leq \Tilde{\epsilon} \}$, such that $(y,u,w,p) = (y[t,x],u[t,x],w[t,x],p[t,x] ) \coloneqq \mathcal{F}(x)$ is the unique quadruplet satisfying 
    $P^t \Big( x, (y,u,w,p) \Big)= 0$ and
	\begin{equation}\label{eq:IFT_bd2}
		\Vert (y-y_\mathrm{d},u,w,p) \Vert_Y
		= 
		\Vert y-y_\mathrm{d} \Vert_{V_t} 
		+
		\Vert u \Vert_{\mathcal{L}_m^t}
		+
		\Vert w \Vert_{\mathcal{L}_r^t}
		+
		\Vert p \Vert_{V_t} \leq \Tilde{\epsilon}.
	\end{equation}
	Extending \cite{Hol70} by standard arguments appearing in classical proofs of the implicit function theorem shows that $\mathcal{F}$ inherits the regularity of $P^t$. Since $P^t$ is twice continuously differentiable, the assertion follows.
\end{proof}
We are now in a position to show local well-posedness of \eqref{eq:P_cost}-\eqref{eq:P_constr}.
\begin{proposition}\label{prop:well-posed_P}
	Let $t \in [0,T)$. There exists a constant $\delta_6 \in (0,\delta_5]$ independent of $t$ such that for all initial states $x$ satisfying $\Vert x -y_\mathrm{d}(t)\Vert < \delta_6$, the inf-sup problem \eqref{eq:P_cost}-\eqref{eq:P_constr} admits exactly one solution. It is given in terms of the mappings from the previous lemma via $(\bar{y},\bar{u},\bar{w}) = (y[t,x],u[t,x],w[t,x])$ with associated adjoint state $\bar{p} = p[t,x]$. 
\end{proposition}
\begin{proof}
	For now set $\delta_6 = \delta_5$ and assume $\Vert x -y_\mathrm{d}(t)\Vert < \delta_6$.
	We begin by showing uniqueness. To that end, let $(\bar{y},\bar{u},\bar{w})$ be a solution and denote the associated adjoint by $\bar{p}$. 
	
	Then, according to \Cref{cor:RP}, $(\bar{y},\bar{p},\bar{u})$ is a solution of \eqref{eq:RP_cost}-\eqref{eq:RP_constr_p} and \Cref{lem:existence_RP} yields that 
	\begin{equation*}
    \Vert \bar{y} - y_\mathrm{d} \Vert_{V_t}^2 \leq c_5 \Vert x - y_\mathrm{d}(t) \Vert^2,
	\qquad 
	\Vert \bar{p} \Vert_{V_t}^2 \leq c_5 \Vert x - y_\mathrm{d}(t) \Vert^2,
	\qquad 
	\Vert \bar{u} \Vert_{\mathcal{L}_m^t}^2 \leq c_5 \Vert x - y_\mathrm{d}(t) \Vert^2.
	\end{equation*}
	It directly follows that
	\begin{equation}\label{eq:est_proof9}
		\Vert \bar{w} \Vert_{\mathcal{L}_r^t}^2
		=
		\Vert \tfrac{1}{\beta} F^\top \bar{p} \Vert_{\mathcal{L}_r^t}^2
		\leq c_5 \tfrac{\Vert F \Vert_2^2}{\beta^2} \Vert x -y_\mathrm{d}(t) \Vert^2.
	\end{equation}
	By assumption, it holds that $\Vert x - y_\mathrm{d}(t) \Vert^2 < \delta_6^2$, hence a possible reduction of $\delta_6$ ensures that every minimizer and their adjoint $(\bar{y},\bar{p},\bar{u},\bar{p})$ satisfy the bound from \eqref{eq:IFT_bd2}. According to \Cref{prop:OCP_P}, they also satisfy the optimality system \eqref{eq:OS}. However, according to \Cref{lem:ITF_magic_P}, the only element satisfying both the bound and \eqref{eq:OS} is given by $(y[t,x],u[t,x],w[t,x],p[t,x])$ and uniqueness follows.  \Cref{lem:existence_RP} ensures the existence. %of a minimizer.
\end{proof}
The previous result implies spatial regularity of the inf-sup value function, which is the starting point of the following section.
%	
%%%%%%%%%%%%%%%%%%%%%%%%%%%%%%%%%%%%%%%%%%%%%%%%%%%%%%%%%%%%%%%%%%%%%%%%%%%%%%%
%%%%%%%%%%%%%%%%%%%%%%%%%%%%%%%%%%%%%%%%%%%%%%%%%%%%%%%%%%%%%%%%%%%%%%%%%%%%%%%
\section{Regularity of the inf-sup value function}\label{sec:reg_VF}
%%%%%%%%%%%%%%%%%%%%%%%%%%%%%%%%%%%%%%%%%%%%%%%%%%%%%%%%%%%%%%%%%%%%%%%%%%%%%%%
%%%%%%%%%%%%%%%%%%%%%%%%%%%%%%%%%%%%%%%%%%%%%%%%%%%%%%%%%%%%%%%%%%%%%%%%%%%%%%%
%
In this section we study the regularity of the inf-sup value function and show that, locally, it is a classical solution to the Hamilton--Jacobi--Isaacs equation. We thereby rigorously derive the optimal feedback controls in terms of the inf-sup value function.
%
%%%%%%%%%%%%%%%%%%%%%%%%%%%%%%%%%%%%%%%%%%%%%%%%%%%%%%%%%%%%%%%%%%%%%%%%%%%%%%%
%%%%%%%%%%%%%%%%%%%%%%%%%%%%%%%%%%%%%%%%%%%%%%%%%%%%%%%%%%%%%%%%%%%%%%%%%%%%%%%
\subsection{Properties of spatial derivatives}\label{subsec:spatial_derivatives}
%%%%%%%%%%%%%%%%%%%%%%%%%%%%%%%%%%%%%%%%%%%%%%%%%%%%%%%%%%%%%%%%%%%%%%%%%%%%%%%
%%%%%%%%%%%%%%%%%%%%%%%%%%%%%%%%%%%%%%%%%%%%%%%%%%%%%%%%%%%%%%%%%%%%%%%%%%%%%%%
%	
This subsection focuses on spatial regularity. 	
The first result is an immediate consequence of \Cref{prop:well-posed_P}.
\begin{corollary}\label{cor:VF_smooth_inSpace}
	Let $\mathcal{V}$ be the inf-sup value function as defined in \eqref{eq:def_VF}. Then, for every fixed $t \in [0,T]$, $x \mapsto \mathcal{V}(t,x)$ is twice continuously differentiable in $\big\{ x \in \mathbb{R}^n \colon \Vert x - y_\mathrm{d}(t) \Vert < \delta_6  \big\}$.
\end{corollary}
\begin{proof}
	For any $t \in [0,T)$ and any $x$ satisfying the associated bound, it holds that 
	\begin{equation*}
		\mathcal{V}(t,x)
		=
		J(y[t,x],u[t,x],w[t,x];t),
	\end{equation*}
	and the assertion follows with the chain rule and the regularity established in \Cref{prop:well-posed_P}.
\end{proof}
Next, we establish the connection between the adjoint state and the gradient of the inf-sup value function. 
\begin{lemma}\label{lem:Adj_and_Vgrad}
	Let $t \in [0,T)$ and assume $\Vert x -y_\mathrm{d}(t) \Vert < \tfrac{1}{2} \delta_6$. Then it holds that
	\begin{equation*}
		p[t,x](t) = \nabla \mathcal{V}(t,x),
		\qquad 
		u[t,x](t) = -B^\top \nabla \mathcal{V}(t,x),
		\qquad 
		w[t,x](t) = \tfrac{1}{\beta} F^\top \nabla \mathcal{V}(t,x).
	\end{equation*}
\end{lemma}
The proof can be done using standard techniques, see, e.g., \cite[Lem.~3.4]{BreKu19} for the proof of a similar assertion.

Next, we establish uniform bounds for the first and second order spatial derivatives of the inf-sup value function. As a first step, we derive such bounds for the mappings introduced in \Cref{lem:ITF_magic_P}. The derivation relies on the results presented in the appendix and features the constant $\delta_\mathrm{A}$ introduced therein, cf.~\Cref{subsec:LinSadProb}.
\begin{lemma}\label{lem:bd_y_u_w_p}
    Let $t \in [0,T)$. There exist constants 
    $\delta_7 \in(0,\tfrac{1}{2}\delta_6 ]$ and
    $c_\mathrm{D}$ independent of $t$, such that for all $x \in \mathbb{R}^n$ satisfying $\Vert x - y_\mathrm{d}(t) \Vert < \delta_7$ and $\xi_1,\xi_2 \in \mathbb{R}^n$ it holds that 
    \begin{equation}\label{eq:OCP_deriv_sys}
        D_x u[t,x] \xi_1 = -B^\top D_x p[t,x] \xi_1,
        \qquad \qquad
        D_x w[t,x] \xi_1 = \tfrac{1}{\beta} F^\top D_x p[t,x] \xi_1,
    \end{equation}
    as well as 
    \begin{equation*}
        \Vert D_x y[t,x] \xi_1 \Vert_{V_t}
        +
        \Vert D_x u[t,x] \xi_1 \Vert_{\mathcal{L}_m^t}
        +
        \Vert D_x w[t,x] \xi_1 \Vert_{\mathcal{L}_r^t}
        +
        \Vert D_x p[t,x] \xi_1 \Vert_{V_t}
        \leq 
        c_\mathrm{D} \Vert \xi_1 \Vert
    \end{equation*}
    and 
    \begin{equation*}
    \begin{aligned}
        &\Vert D^2_{xx} y[t,x] (\xi_1,\xi_2) \Vert_{V_t}
        +
        \Vert D^2_{xx} u[t,x] (\xi_1,\xi_2) \Vert_{\mathcal{L}_m^t}\\
        &+
        \Vert D^2_{xx} w[t,x] (\xi_1,\xi_2) \Vert_{\mathcal{L}_r^t}
        +
        \Vert D^2_{xx} p[t,x] (\xi_1,\xi_2) \Vert_{V_t}
        \leq 
        c_\mathrm{D} \Vert \xi_1 \Vert ~ \Vert \xi_2 \Vert.
    \end{aligned}
    \end{equation*}
\end{lemma}
\begin{proof}
    For now set $\delta_7 = \tfrac{1}{2} \delta_6$ and assume $\Vert x - y_\mathrm{d}(t) \Vert < \delta_7$.
    By construction, it holds that
    \begin{equation}\label{eq:Phi_Id}
        \Phi^t(y[t,x], u[t,x], w[t,x], p[t,x])
        = (y[t,x](t),0,0,0,0,0).
    \end{equation}
    Taking an $x$-derivative in direction $\xi_1$ on both sides, reveals that the quadruple $(z,v,\omega,q) = (D_x y[t,x] \xi_1, D_x u[t,x] \xi_1, D_x w[t,x] \xi_1, D_x p[t,x] \xi_1)$ satisfies the general linear system studied in \Cref{prop:main_linP} in the appendix, where 
    $\bar{y} = y[t,x]$,
    $\bar{p} = p[t,x]$,
    $z_0 = \xi_1$,
    $q_T = 0$,
    $h_1 = 0$,
    $h_2 = 0$,
    $h_3 = 0$, and
    $h_4 = 0$,
    and \eqref{eq:OCP_deriv_sys} follows.
    Further, according to \Cref{prop:well-posed_P}, it holds that
    \begin{equation*}
        \Vert y[t,x] - y_\mathrm{d} \Vert_{V_t}^2
        \leq c_5 \Vert x - y_\mathrm{d}(t) \Vert^2 
        < c_5 \delta_7^2,
        \qquad \qquad
        \Vert p[t,x] \Vert_{V_t}^2
        \leq c_5 \Vert x - y_\mathrm{d}(t) \Vert^2 
        < c_5 \delta_7^2.
    \end{equation*}
    Hence, an appropriate decrease of $\delta_7$ ensures that $\Vert y[t,x] - y_\mathrm{d} \Vert_{V_t}^2$ and $\Vert p[t,x] \Vert_{V_t}^2$ are bounded from above by $\delta_\mathrm{A}$. 
    Then, \Cref{prop:main_linP} is applicable and the first estimate follows.  

    Similarly, by taking two $x$-derivatives in directions $\xi_1$ and $\xi_2$ on both sides of \eqref{eq:Phi_Id}, we find that the quadruple 
    \begin{equation*}
        (z,v,\omega,q) 
        =
        (D^2_{xx} y[t,x] (\xi_1,\xi_2), 
        D^2_{xx} u[t,x] (\xi_1,\xi_2), 
        D^2_{xx} w[t,x] (\xi_1,\xi_2), 
        D^2_{xx} p[t,x] (\xi_1,\xi_2)  )
    \end{equation*}
    satisfies \eqref{eq:LS} with
    $\bar{y} = y[t,x]$, $\bar{p} = p[t,x]$, $z_0 = 0$, $q_T = 0$, $h_3 = 0$, $h_4 = 0$, 
    \begin{equation*}
        h_1 = D^2f(\bar{y}) \left[\cdot,D_x y[t,x] \xi_1,D_x y[t,x] \xi_2 \right],
    \end{equation*}
    and
    \begin{equation*}
    \begin{aligned}
        h_2 &= -D^3f(\bar{y})[\bar{p},D_x y[t,x] \xi_1, D_x y[t,x] \xi_2,\cdot]
        - D^2f(\bar{y})[D_x p[t,x] \xi_2, D_x y[t,x] \xi_1,\cdot]\\
        &\quad - D^2f(\bar{y})[D_x p[t,x] \xi_1, D_x y[t,x] \xi_2,\cdot]
    \end{aligned}
    \end{equation*}
    The estimate for the second order derivatives follows using \Cref{prop:main_linP}, uniform bounds for $D^2f(\bar{y})$ and $D^3f(\bar{y})$, and the estimates for first order derivatives.  
\end{proof}
We are now in a position to derive the bounds for spatial derivatives of the inf-sup value function, which will be essential to the analysis of the temporal regularity.
\begin{lemma}\label{lem:Deriv_V_bd}
    Let $t \in [0,T]$ and $x \in \mathbb{R}^n$ be such that $\Vert x - y_\mathrm{d}(t) \Vert < \delta_7$. Then there exist constants $c_\mathcal{V}$ and $c_\mathcal{V}^\prime$ independent of $t$ and $x$, such that 
    \begin{equation*}
        \Vert \nabla \mathcal{V}(t,x) \Vert
        \leq
        c_\mathcal{V}^\prime \Vert x - y _\mathrm{d}(t) \Vert
        \leq
        c_\mathcal{V},
        \qquad \qquad
        \Vert \nabla^2 \mathcal{V}(t,x) \Vert_2 \leq c_\mathcal{V}.
    \end{equation*}
\end{lemma}
\begin{proof}
    Let $t \in [0,T)$, $x$ be as in the assumption and $\xi_1,\xi_2 \in \mathbb{R}^n$. Within this proof denote 
    \begin{equation*}
        (\bar{y},\bar{u},\bar{w},\bar{p})
        =
        (y[t,x], u[t,x], w[t,x], p[t,x]),
    \end{equation*}
    \begin{equation*}
        (\nabla y^i,\nabla u^i,\nabla w^i,\nabla p^i)
        =
        (D_x y[t,x] \xi_i, D_x u[t,x] \xi_i, D_x w[t,x] \xi_i, D_x p[t,x] \xi_i), 
        \qquad i=1,2,
    \end{equation*}
    and
    \begin{equation*}
    \begin{aligned}
        &(\nabla^2 y,\nabla^2 u,\nabla^2 w,\nabla^2 p)\\
        &\quad =
        (D^2_{xx} y[t,x] (\xi_1,\xi_2), D^2_{xx} u[t,x] (\xi_1,\xi_2), D^2_{xx} w[t,x] (\xi_1,\xi_2), D^2_{xx} p[t,x] (\xi_1,\xi_2) ).
    \end{aligned}
    \end{equation*}
    It holds that
	\begin{equation}\label{eq:proof_Id2}
		\mathcal{V}(t,x)
		=
		J(y[t,x],u[t,x],w[t,x];t),
	\end{equation}
    and taking an $x$-derivative in direction $\xi_1$ on both sides yields that 
    \begin{equation*}
    \begin{aligned}
        &\nabla \mathcal{V}(t,x) \cdot \xi_1
        =
        \int_t^T
            (\bar{y} - y_\mathrm{d}) \cdot \nabla y^1
            +
            \bar{u} \cdot \nabla u^1
            -
            \beta \bar{w} \cdot \nabla w^1
        \, \mathrm{d}s
        +
        (\bar{y}(T) - y_\mathrm{d}(T)) \cdot \nabla y^1(T)\\
        &\qquad =
        \int_t^T
            (\bar{y} - y_\mathrm{d}) \cdot \nabla y^1
            -
            B^\top \bar{p} \cdot \nabla u^1
            -
            \beta \tfrac{1}{\beta} F^\top \bar{p} \nabla w^1
        \, \mathrm{d}s
        +
        (\bar{y}(T) -y_\mathrm{d}(T) ) \cdot \nabla y^1(T).
    \end{aligned}
    \end{equation*}
    With \Cref{lem:bd_y_u_w_p}, it follows that 
    \begin{equation*}
    \begin{aligned}
        \sup_{\Vert \xi_1 \Vert = 1} \vert \nabla \mathcal{V}(t,x) \cdot \xi_1 \vert
        &\leq 
        \sup_{\Vert \xi_1 \Vert = 1} \Big(
        \sqrt{T} \Vert \bar{y} - y_\mathrm{d} \Vert_{V_t} \Vert \nabla y^1 \Vert_{V_t}
        +
        \sqrt{T} \Vert B \Vert_2 \Vert \bar{p} \Vert_{V_t} \Vert \nabla u^1 \Vert_{\mathcal{L}_m^t}\\
        &\qquad \qquad \qquad+
        \sqrt{T} \Vert F \Vert_2 \Vert \bar{p} \Vert_{V_t} \Vert \nabla w^1 \Vert_{\mathcal{L}_r^t}
        +
        \Vert \bar{y} - y_\mathrm{d} \Vert_{V_t} \Vert \nabla y^1 \Vert_{V_t} \Big)\\
        &\leq  c_\mathrm{D} \Big( 
        (\sqrt{T}+1) \Vert \bar{y} - y_\mathrm{d} \Vert_{V_t} 
        + \sqrt{T} (\Vert B \Vert_2 + \Vert F \Vert_2) \Vert \bar{p} \Vert_{V_t}
        \Big).
    \end{aligned}
    \end{equation*}
    The bound for the gradient then follows with \Cref{prop:well-posed_P}.

    Taking two $x$-derivatives in directions $\xi_1$ and $\xi_2$ on both sides of \eqref{eq:proof_Id2} yields that 
    \begin{equation*}
    \begin{aligned}
        &\quad \xi_2^\top \nabla^2 \mathcal{V}(t,x) \xi_1\\
        &=
        \int_t^T
            \nabla y^2 \cdot \nabla y^1
            +
            (\bar{y} - y_\mathrm{d}) \cdot \nabla^2 y
            +
            \nabla u^2 \cdot \nabla u^1
            +
            \bar{u} \cdot \nabla^2 u
            - 
            \beta \nabla w^2 \cdot \nabla w^1\\
            &\qquad 
            -
            \beta \bar{w} \cdot \nabla^2 w
        \, \mathrm{d}s
        + 
        \nabla y^2(T) \cdot \nabla y^1(T)
        +
        (\bar{y}(T) - y_\mathrm{d}(T)) \cdot \nabla^2 y(T)\\
        &=
        \int_t^T
            \nabla y^2 \cdot \nabla y^1
            +
            (\bar{y}-y_\mathrm{d}) \cdot \nabla^2 y
            -
            B^\top \nabla p^2 \cdot \nabla u^1
            -
            B^\top \bar{p} \cdot \nabla^2 u
            + 
            \beta \tfrac{1}{\beta} F^\top \nabla p^2 \cdot \nabla w^1\\
            &\qquad 
            +
            \beta \tfrac{1}{\beta} F^\top \bar{p} \cdot \nabla^2 w
        \, \mathrm{d}s
        + 
        \nabla y^2(T) \cdot \nabla y^1(T)
        +
        (\bar{y}(T)-y_\mathrm{d}(T)) \cdot \nabla^2 y(T),
    \end{aligned} 
    \end{equation*} 
    where we used \eqref{eq:OCP_deriv_sys}. 
    Consequently, using \Cref{lem:bd_y_u_w_p}, it follows that
    \begin{equation*}
    \begin{aligned}
        &\sup_{\Vert \xi_1 \Vert = \Vert \xi_2 \Vert = 1}
        \left\vert \xi_2^\top \nabla^2 \mathcal{V}(t,x) \xi_1 \right\vert\\
        &\leq
        \sup_{\Vert \xi_1 \Vert = \Vert \xi_2 \Vert = 1} 
        \Big(
        (\sqrt{T}+1) \Vert \nabla y^1 \Vert_{V_t} \Vert \nabla y^2 \Vert_{V_t}
        +
        (\sqrt{T}+1) \Vert \bar{y} - y_\mathrm{d} \Vert_{V_t} \Vert \nabla^2 y \Vert_{V_t}\\
        &\qquad \qquad +
        \sqrt{T} \Vert B \Vert_2 \Vert \nabla^2 p \Vert_{V_t} \Vert \nabla u^1 \Vert_{\mathcal{L}_m^t}
        +
        \sqrt{T} \Vert B \Vert_2 \Vert \bar{p} \Vert_{V_t} \Vert \nabla^2 u \Vert_{\mathcal{L}_m^t}\\
        &\qquad \qquad +
        \sqrt{T} \Vert F \Vert_2 \Vert \nabla p^2 \Vert_{V_t} \Vert \nabla w^1 \Vert_{\mathcal{L}_r^t}
        +
        \sqrt{T} \Vert F \Vert_2 \Vert \bar{p} \Vert_{V_t} \Vert \nabla^2 w \Vert_{\mathcal{L}_r^t}
        \Big)\\
        &\leq
        (\sqrt{T} + 1) c_\mathrm{D}^2 
        + (\sqrt{T} + 1) c_\mathrm{D} \Vert \bar{y} - y_\mathrm{d} \Vert_{V_t}
        + \sqrt{T} \Vert B \Vert_2 c_\mathrm{D}^2\\
        &\qquad + \sqrt{T} \Vert B \Vert_2 \Vert \bar{p} \Vert_{V_t} c_\mathrm{D}
        + \sqrt{T} \Vert F \Vert_2 c_\mathrm{D}^2
        + \sqrt{T} \Vert F \Vert_2 \Vert \bar{p} \Vert_{V_t} c_\mathrm{D},
    \end{aligned}
    \end{equation*}
    and the bound for the second order derivative follows with \Cref{prop:well-posed_P}.
    By definition of $\mathcal{V}(T,\cdot)$, it follows that 
    $\nabla \mathcal{V}(T,x) = x - y_\mathrm{d}(T)$ and $\nabla^2 \mathcal{V}(T,x) = \mathrm{I}_n $. The assertion for $t = T$ follows and the proof is finished. 
\end{proof}
With this technical result at hand, we are prepared to study the regularity with respect to time.
%
%%%%%%%%%%%%%%%%%%%%%%%%%%%%%%%%%%%%%%%%%%%%%%%%%%%%%%%%%%%%%%%%%%%%%%%%%%%%%%%
%%%%%%%%%%%%%%%%%%%%%%%%%%%%%%%%%%%%%%%%%%%%%%%%%%%%%%%%%%%%%%%%%%%%%%%%%%%%%%%
\subsection{Regularity in time and the Hamilton--Jacobi--Isaacs equation}\label{subsec:HJI}
%%%%%%%%%%%%%%%%%%%%%%%%%%%%%%%%%%%%%%%%%%%%%%%%%%%%%%%%%%%%%%%%%%%%%%%%%%%%%%%
%%%%%%%%%%%%%%%%%%%%%%%%%%%%%%%%%%%%%%%%%%%%%%%%%%%%%%%%%%%%%%%%%%%%%%%%%%%%%%%
%	
In this subsection, we prove the following theorem.
\begin{theorem}\label{thm:HJI}
    Let $t \in [0,T]$ and $x \in \mathbb{R}^n$ be fixed and 
    assume that $\Vert x - y_\mathrm{d}(t) \Vert < \delta_7$. Then the mapping $s \mapsto \mathcal{V}(s,x)$ is classically differentiable at $s =t $ with
    \begin{equation}\label{eq:HJI_deriv}
    \begin{aligned}
        \partial_t \mathcal{V}(t,x)
        &=
        - \nabla \mathcal{V}(t,x) \cdot f(x)
        + 
        \tfrac{1}{2} \Vert B^\top \nabla \mathcal{V}(t,x) \Vert^2
        - 
        \tfrac{1}{2 \beta} \Vert F^\top \nabla \mathcal{V}(t,x) \Vert^2
        -
        \tfrac{1}{2} \Vert x - y_\mathrm{d}(t) \Vert^2.
    \end{aligned}
    \end{equation}
\end{theorem}
For any fixed $(t,x)$, the proof will consist of three steps: It begins by establishing continuity of $ s \mapsto \mathcal{V}(s,\xi)$ in a neighborhood of $t$ for any fixed $\xi$ sufficiently close to $x$ in \Cref{lem:V_cont_t}.
Since the neighborhoods are fixed, in \Cref{lem:V_grad_cont_t}, the continuity of $s \mapsto \nabla \mathcal{V}(s,\xi)$ can be shown. Finally, using the technical \Cref{lem:intConv}, at the end of the section, the proof of \Cref{thm:HJI} is conducted by an analysis of the difference quotient.

These arguments require an appropriate notion of the mentioned neighborhoods. The following definition is justified by the fact that $y_\mathrm{d}$ is continuously differentiable. 
\begin{definition}\label{def:neighborhoods}
    Let $t \in [0,T]$ be fixed and let $\delta > 0 $ be a positive constant. For any $x \in \mathbb{R}^n$ satisfying $\Vert x - y_\mathrm{d}(t) \Vert < \delta$ we define the constants
    \begin{equation*}
        \epsilon^{\delta,x,t} = \delta - \Vert x - y_\mathrm{d}(t) \Vert
        > 0,
        \qquad
        \gamma^{\delta,x,t} = \frac{\epsilon^{\delta,x,t}}{4 \Vert \dot{y}_\mathrm{d} \Vert_{\mathcal{C}_0} },
    \end{equation*}
    the closed interval 
    \begin{equation*}
        \mathcal{I}_{\delta}^{t,x}
        =
        [t-\gamma^{\delta,x,t},t+\gamma^{\delta,x,t}] \cap [0,T],
    \end{equation*}
    and the open ball
    \begin{equation*}
        \mathcal{U}_{\delta}^{t,x}
        =
        \{  
            \xi \in \mathbb{R}^n \colon \Vert \xi - x \Vert < \tfrac{\epsilon^{\delta,x,t}}{4}
        \}.
    \end{equation*}
\end{definition}
This neighborhood is constructed in a way such that, with $\delta = \delta_7$, it contains only pairs of initial times and initial states that allow for an application of the established regularity results and bounds. 
\begin{lemma}\label{lem:neighborhoods}
    Let $t \in [0,T]$ and $x \in \mathbb{R}^n$ such that $\Vert x - y_{\mathrm{d}}(t) \Vert < \delta_7$. Then for every pair $(s,\xi) \in \mathcal{I}_{\delta_7}^{t,x} \times \mathcal{U}_{\delta_7}^{t,x}$ we have that
    \begin{equation*}
        \Vert \xi - y_\mathrm{d}(s) \Vert < \delta_7.
    \end{equation*}
\end{lemma}
\begin{proof}
    For every $s \in \mathcal{I}_{\delta_7}^{t,x}$ and $\xi \in \mathcal{U}_{\delta_7}^{t,x}$, it holds that
    \begin{equation*}%\label{eq:interv_prop}
    \begin{aligned}
        \Vert \xi - y_\mathrm{d}(s) \Vert
        &\leq 
        \Vert \xi - x \Vert
        +
        \Vert x - y_\mathrm{d}(t) \Vert
        +
        \Vert y_\mathrm{d}(t) - y_\mathrm{d}(s) \Vert\\
        &<
        \frac{\epsilon^{\delta,x,t}}{4}
        +
        \Vert x - y_\mathrm{d}(t) \Vert
        +
        \vert t-s \vert~\Vert \dot{y}_\mathrm{d} \Vert_{\mathcal{C}_0}\\
        &\leq
        \frac{\epsilon^{\delta,x,t}}{2}
        +
        \Vert x - y_\mathrm{d}(t) \Vert
        =
        \frac{\delta_7 + \Vert x - y_\mathrm{d}(t) \Vert }{2} 
        < 
        \delta_7.
    \end{aligned}
    \end{equation*}
\end{proof}
This implies, for example, that for such pairs the inf-sup problem \eqref{eq:P_cost}-\eqref{eq:P_constr} is well-posed with the unique solution given by $(y[s,\xi],u[s,\xi],w[s,\xi])$.
With this preparation at hand, we are able to show local continuity with respect to time of the inf-sup value function.  
\begin{lemma}\label{lem:V_cont_t}
    Let $t \in [0,T]$ be fixed and assume that $\Vert x - y_\mathrm{d}(t) \Vert < \delta_7$. Then, for all $\xi \in \mathcal{U}_{\delta_7}^{t,x}$,
    the mapping
    $s \in \mathcal{I}_{\delta_7}^{t,x} \mapsto \mathcal{V}(s,\xi)$ is continuous.
\end{lemma}
\begin{proof}
    Throughout this proof let $t \in [0,T]$ and $x$ be fixed.
    For simplicity, we abbreviate $\mathcal{I} = \mathcal{I}_{\delta_7}^{t,x}$ and $\mathcal{U} = \mathcal{U}_{\delta_7}^{t,x}$.
    Let $(s,\xi) \in \mathcal{I} \times \mathcal{U}$ be fixed. 
    To show continuity, we prove that 
    \begin{equation*}
        \vert \mathcal{V}(s + \tau,\xi) - \mathcal{V}(s,\xi) \vert 
        \to 0,
    \end{equation*}
    for $\tau \to 0$, with $\tau$ such that $s+\tau \in \mathcal{I}$.
    
    We study the left and right limit separately. First, let $s \in \mathcal{I} $ and $\tau > 0$ such that $s + \tau \in \mathcal{I}$. Note that this implies $s \neq T$. 
    By \Cref{lem:neighborhoods}, we have that $\Vert \xi - y_\mathrm{d}(s+\tau) \Vert < \delta_7$.
    In addition, $y[s,\xi](\cdot)$ is well defined and continuous and $y[s,\xi](s) = \xi$. Consequently, $\tau$ can be chosen sufficiently small such that $\Vert y[s,\xi](s+\tau) - y_\mathrm{d}(s+\tau) \Vert < \delta_7$ holds.
    With \Cref{cor:VF_smooth_inSpace}, it follows that the mapping $\varsigma \mapsto \mathcal{V}(s+\tau,\varsigma)$ is continuously differentiable along the convex line segment that connects $\xi$ and $y[s,\xi](s+\tau)$.
    Then, using Bellman's principle, Taylor's theorem, and the optimality condition, it follows that
    \begin{equation*}
    \begin{aligned}
        \vert \mathcal{V}(s+\tau,\xi) - \mathcal{V}(s,\xi) \vert
        &\leq
        \left\vert
            \mathcal{V}(s+\tau,\xi) - \mathcal{V}(s+\tau,y[s,\xi](s+\tau))
        \right\vert\\
        &+
        \frac{1}{2}
        \int_s^{s+\tau}
            \Vert y[s,\xi](\nu) - y_\mathrm{d}(\nu) \Vert^2
            +
            \Vert u[s,\xi](\nu) \Vert^2
            +
            \beta \Vert w[s,\xi](\nu) \Vert^2
        \, \mathrm{d}\nu\\
        &\leq
        \int_0^1 
            \Big\Vert \nabla \mathcal{V} \Big(s+\tau, \xi + \theta (y[s,\xi](s+\tau) - \xi ) \Big) \Big\Vert \, \Vert y[s,\xi](s+\tau) - \xi \Vert
        \, \mathrm{d}\theta\\
        &+
        \frac{\tau}{2} \Big(
            \Vert y[s,\xi] - y_\mathrm{d} \Vert_{V_t}^2
            +
            \Vert B \Vert_2^2 \Vert p[s,\xi] \Vert_{V_t}^2 
            +
            \tfrac{1}{\beta} \Vert F \Vert_2^2 \Vert p[s,\xi] \Vert_{V_t}^2
        \Big).
    \end{aligned}
    \end{equation*}
    With \Cref{prop:well-posed_P}, \Cref{lem:Deriv_V_bd}, and the fact that $y[s,\xi](s) = \xi$, it follows that 
    \begin{equation*}
        \vert \mathcal{V}(s+\tau,\xi) - \mathcal{V}(s,\xi) \vert
        \leq 
        c_\mathcal{V} \Vert y[s,\xi](s+\tau) - y[s,\xi](s) \Vert
        +
        \frac{\tau}{2} \delta_7^2 c_5 \Big(  
            1 + \Vert B \Vert_2^2 + \tfrac{1}{\beta} \Vert F \Vert_2^2
        \Big).
    \end{equation*}
    Due to the continuity of $y[s,\xi](\cdot)$, the right hand side goes to zero for $\tau \to 0$. 

    Now, let $s \in \mathcal{I} $ and $\tau > 0$ such that $s-\tau \in \mathcal{I}$.
    Since $y[s-\tau,\xi](\cdot)$ is continuously differentiable, cf.~\Cref{prop:OCP_P}, it holds that
    \begin{equation*}
    \begin{aligned}
        &\Vert y[s-\tau,\xi](s) - \xi \Vert
        =
        \Big\Vert \int_{s-\tau}^s \tfrac{\mathrm{d}}{\mathrm{d}\nu} y[s-\tau,\xi](\nu) \, \mathrm{d}\nu \Big\Vert\\
        &\leq
        \int_{s-\tau}^s
            \Vert f(y[s-\tau,\xi](\nu)) \Vert
            + \Vert B \Vert_2 \Vert u[s-\tau,\xi](\nu) \Vert 
            + \Vert F \Vert_2 \Vert w[s-\tau,\xi](\nu) \Vert 
        \, \mathrm{d}\nu\\
        &\leq
        \int_{t-\tau}^t
            L_f \Vert y[s-\tau,\xi](\nu) - y_\mathrm{d}(\nu) \Vert
            + \Vert f(y_\mathrm{d}(\nu)) \Vert
            + \Vert B \Vert_2^2 \Vert p[s-\tau,\xi](\nu) \Vert\\ 
            &\qquad + \tfrac{1}{\beta} \Vert F \Vert_2^2 \Vert p[s-\tau,\xi](\nu) \Vert 
        \, \mathrm{d}\nu.
    \end{aligned}   
    \end{equation*}
    With \Cref{prop:well-posed_P}, it follows that 
    \begin{equation}\label{eq:est_proof6}
        \Vert y[s-\tau,\xi](s) - \xi \Vert
        \leq 
        \tau \sqrt{c_5} \delta_7 \Big(  
            L_f + \Vert B \Vert_2^2 + \tfrac{1}{\beta} \Vert F \Vert_2^2,
        \Big) 
        + \tau \sup_{\nu \in [0,T]} \Vert f(y_\mathrm{d}(\nu)) \Vert,
    \end{equation}
    and we obtain that 
    \begin{equation}\label{eq:proof_Id3}
        y[s-\tau,\xi](s) \to \xi, \qquad \text{for}~ \tau \to 0.
    \end{equation}
    We can therefore assume $\tau$ to be sufficiently small such that $\Vert y[s-\tau,\xi](s) - y_\mathrm{d}(s) \Vert < \delta_7$. 
    Analogously to above, we find that 
    \begin{equation*}
    \begin{aligned}
        &\ \vert \mathcal{V}(s,\xi) - \mathcal{V}(s-\tau,\xi) \Vert
        \leq 
        \vert \mathcal{V}(s,\xi) - \mathcal{V}(s,y[s-\tau,\xi](s)) \vert\\
        &\qquad \qquad  \quad + \frac{1}{2} 
        \int_{s-\tau}^s
            \Vert y[s-\tau,\xi](\nu) - y_\mathrm{d}(\nu) \Vert^2
            +
            \Vert u[s-\tau,\xi](\nu) \Vert^2
            +
            \beta \Vert w[s-\tau,\xi](\nu) \Vert^2
        \, \mathrm{d}\nu\\
        &\qquad \qquad \leq
        \int_0^1
            \Big\Vert \nabla \mathcal{V} \Big(s, \xi + \theta ( y[s-\tau,\xi](s)-\xi) \Big) \Big\Vert ~
            \Vert y[s-\tau,\xi](s)-\xi \Vert 
        \, \mathrm{d}\theta\\
        &\qquad \qquad  \qquad+
        \frac{\tau}{2} \Big(
            \Vert y[s-\tau,\xi] - y_\mathrm{d} \Vert_{V_t}^2
            +
            \Vert B \Vert_2^2 \Vert p[s-\tau,\xi] \Vert_{V_t}^2
            +
            \tfrac{1}{\beta} \Vert F \Vert_2^2 \Vert p[s-\tau,\xi] \Vert_{V_t}^2
        \Big).
    \end{aligned}
    \end{equation*}
    With \Cref{prop:well-posed_P}, \Cref{lem:Deriv_V_bd}, and \eqref{eq:proof_Id3}, the right hand side converges to zero for $\tau \to 0$ and the proof is finished. Note that, the last estimate holds true for $s = T$. 
\end{proof}
We proceed to show that the continuity carries over to the gradient. 
\begin{lemma}\label{lem:V_grad_cont_t}
    Let $t \in [0,T]$, $x \in \mathbb{R}^n$ be fixed and let $\Vert x - y_\mathrm{d}(t) \Vert < \delta_7$. Let $\mathcal{I}_{\delta_7}^{t,x}$ and $\mathcal{U}_{\delta_7}^{t,x}$ be as in \Cref{def:neighborhoods}.
    Then, for all $\xi \in \mathcal{U}_{\delta_7}^{t,x}$, the mapping $s \in \mathcal{I}_{\delta_7}^{t,x} \mapsto \nabla \mathcal{V}(s,\xi)$ is continuous.
\end{lemma}
\begin{proof}
    Let $t$ and $x$ be fixed. Denote $\mathcal{I} = \mathcal{I}_{\delta_7}^{t,x}$ and $\mathcal{U} = \mathcal{U}_{\delta_7}^{t,x}$ and fix an arbitrary $\xi \in \mathcal{U}_{\delta_7}^{t,x}$.
    It suffices to show that, for an arbitrary $i \in \{ 1,\dots,n \}$, the partial derivative 
    \begin{equation*}
        g \colon s \in \mathcal{I} \mapsto g(s) = \partial_{x_i} \mathcal{V}(s,\xi) \in \mathbb{R},
    \end{equation*}
    is continuous. Now, for any $ h $ with sufficiently small absolute value it holds that $\xi + h e_i \in \mathcal{U}$ and for all $s \in \mathcal{I}$ it holds that 
    \begin{equation*}
        \Vert \xi + e_i h - y_\mathrm{d}(s) \Vert 
        \leq
        \Vert \xi +e_i h - x \Vert
        +
        \Vert x - y_\mathrm{d}(t) \Vert
        +
        \Vert y_\mathrm{d}(t) - y_\mathrm{d}(s) \Vert
        \leq 
        \tfrac{\epsilon^{\delta_7,x,t}}{4}
        + \delta_7 - \epsilon^{\delta_7,x,t}
        + \tfrac{\epsilon}{4}
        < \delta_7.
    \end{equation*}
    where $\epsilon^{\delta_7,x,t} > 0$ is defined as above.
    For such $h$, we define 
    \begin{equation*}
        g_h \colon s \in \mathcal{I} \mapsto  \frac{1}{h} \Big(
        \mathcal{V}(s,\xi + h e_i) - \mathcal{V}(s,\xi)
        \Big) \in \mathbb{R},
    \end{equation*}
    and find that, due to \Cref{lem:V_cont_t}, $g_h$ is continuous in $\mathcal{I}$. By definition of the partial derivative, for every $s \in \mathcal{I}$, it holds that 
    \begin{equation*}
        g_h(s) \to g(s),
    \end{equation*}
    for $h \to 0$, i.e., $g$ is the pointwise limit of $g_h$. We proceed to prove that this convergence holds uniformly in $s$. This will show that, as the uniform limit of functions $g_h \in C(\mathcal{I};\mathbb{R}^n)$, $g$ belongs to the same space, implying its continuity on $\mathcal{I}$. To that end, consider that for all $s \in \mathcal{I}$ it holds that
    \begin{equation*}
    \begin{aligned}
        &\Vert g_h(s) - g(s) \Vert
        =
        \Big\Vert
        \frac{1}{h} \Big(
        \mathcal{V}(s,\xi + h e_i) - \mathcal{V}(s,\xi)
        \Big)
        -
        \partial_{x_i} \mathcal{V}(s,\xi)
        \Big\Vert\\
        &= 
        \frac{1}{h} \Big\Vert
            \nabla \mathcal{V}(s,\xi) \cdot h e_i
            +
            \int_0^1 (1-\theta) h e_i^\top \nabla^2 \mathcal{V}(s,\xi + \theta h e_i) h e_i \, \mathrm{d}\theta
            - h \nabla \mathcal{V}(s,\xi) \cdot e_i
        \Big\Vert
        \leq 
        h \, c_\mathcal{V}.
    \end{aligned}
    \end{equation*}
    where we used Taylor's theorem and \Cref{lem:Deriv_V_bd}.
    It follows that 
    $\Vert g_h - g \Vert_{C(\mathcal{I};\mathbb{R})} \to 0$,
    for $h \to 0$. Since $\mathcal{I}$ is closed, $C(\mathcal{I};\mathbb{R})$ is a closed space and the proof is finished.
\end{proof}
Next, we prove a technical lemmas required for studying the left difference quotient of the value function.
\begin{lemma}\label{lem:intConv}
    Let $t \in (0,T]$ and $x \in \mathbb{R}^n$ be fixed and assume that $\Vert x - y_\mathrm{d}(t) \Vert < \delta_7$. Then 
    \begin{equation*}
    \begin{alignedat}{2}
        &\tfrac{1}{\tau}
        \int_{t-\tau}^t
        \Vert 
            y[t-\tau,x](s) 
            -
            x
        \Vert \, \mathrm{d}s
        \to
        0, \quad &&\tau \to 0,\\
        &\tfrac{1}{\tau} \int_{t-\tau}^t 
        \Vert p[t-\tau,x](s)
        -
        p[t,x](t)
        \Vert
        \, \mathrm{d}s
        \to
        0, \quad &&\tau \to 0.
    \end{alignedat}
    \end{equation*}
\end{lemma}
\begin{proof}
    Only the assertion for $p$ is shown, the claim for $y$ can be shown analogously. Define
    \begin{equation*}
        \eta \colon \zeta \in [0,T-t+\tau] \mapsto \eta(\zeta) = p[t-\tau,x](t-\tau + \zeta).
    \end{equation*}
    It follows that
    \begin{equation*}
    \begin{aligned}
        \dot{\eta}(\zeta) 
        = \dot{p}[t-\tau,x](t-\tau + \zeta)
        &= 
        -Df(y[t-\tau,x](t-\tau+\zeta))^\top p[t-\tau,x](t-\tau + \zeta)\\ 
        &\qquad- \big(y[t-\tau,x](t-\tau+\zeta) - y_\mathrm{d}(t-\tau+\zeta) \big).
    \end{aligned}
    \end{equation*}
    Now, for any fixed $s \in [t-\tau,t]$, we test both sides with $\eta(\zeta) - p[t,x](t)$ and integrate over $(0,s-t+\tau)$ to find that
    \begin{equation*}
    \begin{aligned}
        &\int_{0}^{s-t+\tau} \dot{\eta}(\zeta) \cdot ( \eta(\zeta) - p[t,x](t) ) \, \mathrm{d}\zeta\\
        &=
        \int_{0}^{s-t+\tau}
        \Big(
            -Df(y[t-\tau,x](t-\tau+\zeta))^\top p[t-\tau,x](t-\tau + \zeta)\\ 
        &\qquad - \big(y[t-\tau,x](t-\tau+\zeta) - y_\mathrm{d}(t-\tau+\zeta) \big)
        \Big) \cdot ( \eta(\zeta) - p[t,x](t) )
        \, \mathrm{d}\zeta.
    \end{aligned}
    \end{equation*}
    Since $\dot{\eta}(\zeta) \cdot ( \eta(\zeta) - p[t,x](t) ) = \frac{\mathrm{d}}{\mathrm{d}\zeta} \tfrac{1}{2} \Vert \eta(\zeta) - p[t,x](t) \Vert^2$, it follows that
    \begin{equation*}
    \begin{aligned}
        &\tfrac{1}{2} \Vert \eta(s-t+\tau) - p[t,x](t) \Vert^2
        =
        \tfrac{1}{2} \Vert \eta(0) - p[t,x](t) \Vert^2\\
        &+
        \int_{0}^{s-t+\tau}
        \Big(
            -Df(y[t-\tau,x](t-\tau+\zeta))^\top p[t-\tau,x](t-\tau + \zeta)\\ 
        &\qquad - \big(y[t-\tau,x](t-\tau+\zeta) - y_\mathrm{d}(t-\tau+\zeta) \big)
        \Big) \cdot ( \eta(\zeta) - p[t,x](t) )
        \, \mathrm{d}\zeta.
    \end{aligned}
    \end{equation*}
    With the definition of $\eta$ and \Cref{lem:Adj_and_Vgrad}, we obtain that 
    \begin{equation*}
    \begin{aligned}
        &\tfrac{1}{2} \Vert p[t-\tau,x](s) - p[t,x](t) \Vert^2
        =
        \tfrac{1}{2} \Vert p[t-\tau,x](t-\tau) - p[t,x](t) \Vert^2\\
         &\quad+
        \int_{0}^{s-t+\tau}
        \Big(
            -Df(y[t-\tau,x](t-\tau+\zeta))^\top p[t-\tau,x](t-\tau + \zeta)\\ 
        &\qquad - \big(y[t-\tau,x](t-\tau+\zeta) - y_\mathrm{d}(t-\tau+\zeta) \big)
        \Big) \cdot ( \eta(\zeta) - p[t,x](t) )
        \, \mathrm{d}\zeta\\
        &\leq
        \tfrac{1}{2} \Vert \nabla \mathcal{V}(t-\tau,x) - \nabla \mathcal{V}(t,x) \Vert^2\\
        &\quad+
        \tau \sup_{\zeta \in [t-\tau,t]}
        \Big\Vert
            -Df(y[t-\tau,x](\zeta))^\top p[t-\tau,x](\zeta) 
            - \big(y[t-\tau,x](\zeta) - y_\mathrm{d}(\zeta) \big)
        \Big\Vert\\
        &\quad \sup_{\zeta \in [0,\tau]}
        \Vert \eta(\zeta) - p[t,x](t) \Vert \\
        &\leq 
        \tfrac{1}{2} \Vert \nabla \mathcal{V}(t-\tau,x) - \nabla \mathcal{V}(t,x) \Vert^2\\
        &\quad+
        \tau 
        \Big( 
            L_f \Vert p[t-\tau,x] \Vert_{V_{t-\tau}}
            + \Vert y[t-\tau,x] - y_\mathrm{d} \Vert_{V_{t-\tau}}
        \Big)
        \Big(
            \Vert p[t-\tau,x] \Vert_{V_{t-\tau}} \Vert
            +
            \Vert p[t,x] \Vert_{V_t}
        \Big).
    \end{aligned}
    \end{equation*}
    Now, \Cref{lem:bd_y_u_w_p} ensures existence of a constant $c$, independent of $\tau$ and $s$, such that 
    \begin{equation*}
        \Vert p[t-\tau,x](s) - p[t,x](t) \Vert
        \leq 
        \Vert \nabla \mathcal{V}(t-\tau,x) - \nabla \mathcal{V}(t,x) \Vert
        +
        \sqrt{\tau} c.
    \end{equation*}
    It directly follows that
    \begin{equation*}
    \begin{aligned}
        \tfrac{1}{\tau} \int_{t-\tau}^t
        \Vert p[t-\tau,x](s) 
        -
        p[t,x](t) \Vert \, \mathrm{d}s
        &\leq
        \tfrac{1}{\tau} \int_{t-\tau}^t
            \Vert \nabla \mathcal{V}(t-\tau,x) - \nabla \mathcal{V}(t,x) \Vert
        \, \mathrm{d}s
        +
        \tfrac{1}{\tau} \int_{t-\tau}^t
            \sqrt{\tau} c
        \, \mathrm{d}s\\
        &=
        \Vert \nabla \mathcal{V}(t-\tau,x) - \nabla \mathcal{V}(t,x) \Vert
        +
        \sqrt{\tau} c.
    \end{aligned}
    \end{equation*}
    Due to the continuity of the gradient, cf.~\Cref{lem:V_grad_cont_t}, the right hand side converges to $0$ for $\tau \to 0$ and the proof is finished.
\end{proof}

We are now in a position to show differentiability with respect to time by studying the limit of the difference quotient.
\begin{proof} of \Cref{thm:HJI}~\\
    We denote by $\mathcal{I}= \mathcal{I}_{\delta_7}^{t,x}$ and $\mathcal{U}= \mathcal{U}_{\delta_7}^{t,x}$ the neighborhoods defined in \Cref{def:neighborhoods}. We study the left and right difference quotients separately.\\
    \vspace{1mm}\\
    \underline{Step 1: The right difference quotient}\\
    \vspace{1mm}\\
    First, let $\tau > 0$ be sufficiently small such that $t+\tau \in \mathcal{I}$. Note that this implies $t<T$. With the dynamic programming principle, it follows that 
    \begin{equation*}
    \begin{aligned}
        \mathcal{V}(t+\tau,x) - \mathcal{V}(t,x)
        &=
        \mathcal{V}(t+\tau,x) - \mathcal{V}(t+\tau, y[t,x](t+\tau) )\\
        &\quad-
        \tfrac{1}{2} \int_t^{t+\tau}
            \Vert y[t,x](s) - y_\mathrm{d}(s) \Vert^2
            + \Vert u[t,x](s) \Vert^2
            - \beta \Vert w[t,x](s) \Vert^2
        \, \mathrm{d}s.
    \end{aligned}
    \end{equation*}
    Analogously to the proof of \Cref{lem:V_cont_t}, we can assume $\tau$ to be sufficiently small such that $\mathcal{V}(t,\cdot)$ is differentiable along the line segment connecting $x$ and $y[t,x](t+\tau)$. We transform the first summand on the right hand side utilizing a second order Taylor approximation and rewrite the integral term using the optimality conditions. It follows that
    \begin{equation}\label{eq:diff_q}
    \begin{aligned}
        &\mathcal{V}(t+\tau,x) - \mathcal{V}(t,x)\\
        &=
        - \nabla \mathcal{V}(t+\tau,x) 
        \cdot
        (y[t,x](t+\tau) - x)\\
        &-
        \int_0^1 (1-\theta)
        (y[t,x](t+\tau) - x)^\top 
        \nabla^2 \mathcal{V}\big(t+\tau, x + \theta (y[t,x](t+\tau) - x) \big)
        (y[t,x](t+\tau) - x) \, \mathrm{d}\theta\\
        &-
        \tfrac{1}{2} \int_t^{t+\tau}
            \Vert y[t,x](s) - y_\mathrm{d}(s) \Vert^2
            + \Vert B^\top p[t,x](s) \Vert^2
            - \tfrac{1}{\beta} \Vert F^\top p[t,x](s) \Vert^2
        \, \mathrm{d}s.
    \end{aligned}
    \end{equation}
    We proceed dividing each term on the right hand side by $\tau$ to study convergence for $\tau \to 0$. 
    With $y[t,x](t) = x$, \Cref{prop:OCP_P}, \Cref{lem:Adj_and_Vgrad}, and \Cref{lem:V_grad_cont_t} it follows that 
    \begin{equation*}
    \begin{aligned}
        &\quad \lim_{\tau \to 0}\frac{1}{\tau} (- \nabla \mathcal{V}(t+\tau,x) 
        \cdot
        (y[t,x](t+\tau) - x))\\
        &=
        - \nabla \mathcal{V}(t,x) \cdot \dot{y}[t,x](t)
        =
        - \nabla \mathcal{V}(t,x) \cdot 
        ( f(y[t,x](t) + B u[t,x](t) + F w[t,x](t) )\\
        &=
        - \nabla \mathcal{V}(t,x) \cdot f(x)
        + \Vert B^\top \nabla \mathcal{V}(t,x) \Vert^2
        - \frac{1}{\beta} \Vert F^\top \nabla \mathcal{V}(t,x) \Vert^2
    \end{aligned}
    \end{equation*}
    We turn to the second order term. First, notice that with the continuous differentiability of $y[t,x](\cdot)$, cf.~\Cref{prop:OCP_P}, it holds that 
    \begin{equation*}
    \begin{aligned}
        &\Vert y[t,x](t+\tau) - x \Vert
        =
        \Big\Vert   
            \int_t^{t+\tau} \dot{y}[t,x](s) \, \mathrm{d}s
        \Big\Vert\\
        &\leq
        \int_t^{t+\tau}
            \Vert f(y[t,x](s)) \Vert  + \Vert Bu[t,x](s) \Vert 
            + \Vert Fw[t,x](s) \Vert
        \, \mathrm{d}s\\
        &\leq 
        \int_t^{t+\tau}
            L_f \Vert y[t,x](s) - y_\mathrm{d}(s) \Vert  
            + \Vert f(y_\mathrm{d}(s)) \Vert
            + \Vert B \Vert_2^2 \Vert p[t,x](s) \Vert 
            + \tfrac{1}{\beta} \Vert F \Vert_2^2 \Vert p[t,x](s) \Vert
        \, \mathrm{d}s.
    \end{aligned}
    \end{equation*}
    With \Cref{prop:well-posed_P}, we obtain existence of an appropriate constant $c$ uniform in $\tau$, $t$, and $x$, such that 
    \begin{equation*}
        \Vert y[t,x](t+\tau) - x \Vert
        \leq
        c \, \tau.
    \end{equation*}
    Hence, using \Cref{lem:Deriv_V_bd}, for the second order term in \eqref{eq:diff_q} we find that 
    \begin{equation*}
    \begin{aligned}
        &\frac{1}{\tau}
        \int_0^1 (1-\theta)
        (y[t,x](t+\tau) - x)^\top 
        \nabla^2 \mathcal{V}\big(t+\tau, x + \theta (y[t,x](t+\tau) - x) \big)
        (y[t,x](t+\tau) - x) \, \mathrm{d}\theta\\
        &\leq
        \frac{1}{\tau} \Vert y[t,x](t+\tau) - x \Vert^2 c_\mathcal{V} 
        \leq \tau~ c~ c_\mathcal{V},
    \end{aligned}
    \end{equation*}
    implying convergence to zero for $\tau \to 0$. 
    Finally, convergence of the third summand on the right hand side of \eqref{eq:diff_q} divided by $\tau$ follows from the continuity of the integrand.
    In total, it is now shown that 
    \begin{equation*}
    \begin{aligned}
        &\lim_{\tau \searrow 0}
        \tfrac{1}{\tau} \big(\mathcal{V}(t+\tau,x) - \mathcal{V}(t,x) \big)\\
        &=
        - \nabla \mathcal{V}(t,x) \cdot f(x)
        + \Vert B^\top \nabla \mathcal{V}(t,x) \Vert^2
        - \frac{1}{\beta} \Vert F^\top \nabla \mathcal{V}(t,x) \Vert^2\\
        &\quad
        -
        \tfrac{1}{2} \Vert y[t,x](t) - y_\mathrm{d}(t) \Vert^2
        - 
        \tfrac{1}{2} \Vert B^\top p[t,x](t) \Vert^2
        +
        \tfrac{1}{2 \beta} \Vert F^\top p[t,x](t) \Vert^2\\
        &=
        - \nabla \mathcal{V}(t,x) \cdot f(x)
        + 
        \tfrac{1}{2} \Vert B^\top \nabla \mathcal{V}(t,x) \Vert^2
        - 
        \tfrac{1}{2 \beta} \Vert F^\top \nabla \mathcal{V}(t,x) \Vert^2
        -
        \tfrac{1}{2} \Vert x - y_\mathrm{d}(t) \Vert^2.
    \end{aligned}
    \end{equation*}
    \vspace{1mm}\\
    \underline{Step 2: The left difference quotient}\\
    \vspace{1mm}\\
    Now, let $\tau > 0$ be sufficiently small such that $t-\tau \in \mathcal{I}$. Again, with the dynamic programming principle, it follows that 
    \begin{equation*}
    \begin{aligned}
        &\mathcal{V}(t,x) - \mathcal{V}(t-\tau,x)
        =
        \mathcal{V}(t,x) - \mathcal{V}(t,y[t-\tau,x](t))\\
        &\qquad-
        \tfrac{1}{2} \int_{t-\tau}^t
            \Vert y[t-\tau,x](s) - y_{\mathrm{d}}(s) \Vert^2
            +
            \Vert u[t-\tau,x](s) \Vert^2
            - \beta \Vert w[t-\tau,x](s) \Vert^2
        \, \mathrm{d}s.
    \end{aligned}
    \end{equation*}
    This holds, in particular, for the special case $t = T$.
    Since \eqref{eq:est_proof6} holds for all $s \in \mathcal{I}$ and $\xi \in \mathcal{U}$, we obtain existence of a constant $c$ such that 
    \begin{equation}\label{eq:est_proof8}
        \Vert y[t-\tau,x](t) - x \Vert 
        \leq 
        \tau ~c.
    \end{equation}
    Consequently, assuming $\tau$ to be sufficiently small, we can apply Taylor's theorem to see that 
    \begin{equation*}
    \begin{aligned}
        &\mathcal{V}(t,x) - \mathcal{V}(t-\tau,x)
        =
        - \nabla \mathcal{V}(t,x) \cdot ( y[t-\tau,x](t) - x )\\
        &-
        \int_0^1 (1 - \theta)
            ( y[t-\tau,x](t) - x )^\top
            \nabla^2 \mathcal{V}\big( t, x + \theta ( y[t-\tau,x] - x ) \big)
             (y[t-\tau,x](t) - x) 
        \, \mathrm{d}\theta\\
        &- \tfrac{1}{2} \int_{t-\tau}^t
        \Vert y[t-\tau,x](s) - y_{\mathrm{d}}(s) \Vert^2
        +
        \Vert B^\top p[t-\tau,x](s) \Vert^2
        - \tfrac{1}{\beta} \Vert F^\top p[t-\tau,x](s) \Vert^2
        \, \mathrm{d}s.
    \end{aligned}
    \end{equation*}
    As in the first step, we study convergence of each summand divided by $\tau$ individually. Using \Cref{lem:Deriv_V_bd} and \eqref{eq:est_proof8}, convergence of the summand involving $\nabla^2 \mathcal{V}$ to zero follows analogously to step 1. 
    To see convergence of
    \begin{equation}\label{eq:proof_Id4}
        -\nabla \mathcal{V}(t,x) 
        \cdot
        \frac{ (y[t-\tau,x](t) - x ) }{\tau}
        =
        -\nabla \mathcal{V}(t,x) 
        \cdot
        \frac{ \big(y[t-\tau,x](t) - y[t-\tau,x](t-\tau) \big) }{\tau},
    \end{equation}
    consider that
    \begin{equation*}
    \begin{aligned}
        &\quad y[t-\tau,x](t) - y[t-\tau,x](t-\tau)
        =
        \int_{t-\tau}^t
            \dot{y}[t-\tau,x](s)
        \, \mathrm{d}s\\
        &=
        \int_{t-\tau}^t
            f( y[t-\tau,x](s) ) + B u[t-\tau,x](s) + Fw[t-\tau,x](s)
        \, \mathrm{d}s\\
        &=
        \int_{t-\tau}^t
            f( y[t-\tau,x](s) ) - BB^\top p[t-\tau,x](s) 
            +\tfrac{1}{\beta} FF^\top p[t-\tau,x](s)
        \, \mathrm{d}s.
    \end{aligned}
    \end{equation*}
    Utilizing \Cref{lem:Adj_and_Vgrad} and \Cref{lem:intConv}, we obtain that, for $\tau \to 0$, \eqref{eq:proof_Id4} converges to
    \begin{equation*}
    \begin{aligned}
        \quad&
        -\nabla \mathcal{V}(t,x) 
        \cdot
        \Big( 
        f(y[t,x](t)) - BB^\top p[t,x](t) 
        + \tfrac{1}{\beta} FF^\top p[t,x](t)
        \Big)\\
        &=
        - \nabla \mathcal{V}(t,x) 
        \cdot
        f(x)
        +
        \Vert B^\top \nabla \mathcal{V}(t,x) \Vert^2
        - \tfrac{1}{\beta} \Vert F^\top \nabla \mathcal{V}(t,x) \Vert^2.
    \end{aligned}
    \end{equation*}
    It remains to show that 
    \begin{equation*}
    \begin{aligned}
        & - \tfrac{1}{2\tau} \int_{t-\tau}^t
        \Vert y[t-\tau,x](s) - y_{\mathrm{d}}(s) \Vert^2
        +
        \Vert B^\top p[t-\tau,x](s) \Vert^2
        - \tfrac{1}{\beta} \Vert F^\top p[t-\tau,x](s) \Vert^2
        \, \mathrm{d}s\\
        \to&
        -
        \tfrac{1}{2} \Vert x - y_\mathrm{d}(t) \Vert^2
        -
        \tfrac{1}{2}\Vert B^\top \nabla \mathcal{V}(t,x) \Vert^2
        +
        \tfrac{1}{2\beta} \Vert F^\top \nabla \mathcal{V}(t,x) \Vert^2,
    \end{aligned}
    \end{equation*}
    for $\tau \to 0$. We conduct the proof for one of the summands, the remaining two can be handled analogously.
    With \Cref{lem:Adj_and_Vgrad}, we find that
    \begin{equation*}
    \begin{aligned}
        &\quad
        -\tfrac{1}{2\tau} \int_{t-\tau}^t
            \Vert B^\top p[t-\tau,x](s) \Vert^2
        \, \mathrm{d}s
        +
        \tfrac{1}{2} \Vert B^\top \nabla \mathcal{V}(t,x) \Vert^2\\
        &=
        -\tfrac{1}{2\tau} \int_{t-\tau}^t
        \Big(
            \Vert B^\top p[t-\tau,x](s) \Vert^2
            -
            \Vert B^\top p[t,x](t) \Vert^2
        \Big)
        \, \mathrm{d}s\\
        &=
        -\tfrac{1}{2\tau} \int_{t-\tau}^t
        \Big(
            B^\top ( p[t-\tau,x](s) - p[t,x](t) ) 
        \Big)
        \cdot
        \Big(
            B^\top ( p[t-\tau,x](s) + p[t,x](t) ) 
        \Big)
        \, \mathrm{d}s\\
    \end{aligned}
    \end{equation*}
    It follows that 
    \begin{equation*}
    \begin{aligned}
        &\Big\vert
        -\tfrac{1}{2\tau} \int_{t-\tau}^t
            \Vert B^\top p[t-\tau,x](s) \Vert^2
        \, \mathrm{d}s
        +
        \tfrac{1}{2} \Vert B^\top \nabla \mathcal{V}(t,x) \Vert^2
        \Big\vert\\
        &\leq 
        -\tfrac{1}{2\tau} \int_{t-\tau}^t
        \Big\Vert
            B^\top ( p[t-\tau,x](s) - p[t,x](t) ) 
        \Big\Vert
        ~
        \Big\Vert
            B^\top ( p[t-\tau,x](s) + p[t,x](t) ) 
        \Big\Vert
        \, \mathrm{d}s\\
        &\leq
        -\tfrac{\Vert B \Vert_2^2}{2\tau} \int_{t-\tau}^t
        \Vert
            p[t-\tau,x](s) - p[t,x](t) 
        \Vert
        \, \mathrm{d}s
        ~
        \Big( \Vert p[t-\tau,x] \Vert_{V_t} 
        + 
        \Vert p[t,x] \Vert_{V_t} \Big).
    \end{aligned}
    \end{equation*}
    Then, \Cref{lem:intConv} and the uniform bound from \Cref{prop:well-posed_P} ensure that the right hand side converges to zero for $\tau \to 0$ and the proof is complete.
\end{proof}
%
%%%%%%%%%%%%%%%%%%%%%%%%%%%%%%%%%%%%%%%%%%%%%%%%%%%%%%%%%%%%%%%%%%%%%%%%%%%%%%%
%%%%%%%%%%%%%%%%%%%%%%%%%%%%%%%%%%%%%%%%%%%%%%%%%%%%%%%%%%%%%%%%%%%%%%%%%%%%%%%
\subsection{Joint regularity of the inf-sup value function in time and space}\label{subsec:jointReg}
%%%%%%%%%%%%%%%%%%%%%%%%%%%%%%%%%%%%%%%%%%%%%%%%%%%%%%%%%%%%%%%%%%%%%%%%%%%%%%%
%%%%%%%%%%%%%%%%%%%%%%%%%%%%%%%%%%%%%%%%%%%%%%%%%%%%%%%%%%%%%%%%%%%%%%%%%%%%%%%
%
This section studies the time-space regularity of the inf-sup value function and provides the main results on the inf-sup problem.
First, we establish continuity of the gradient $\nabla \mathcal{V}$ jointly in time and space. 
\begin{lemma}\label{lem:gradV_spaceTime_cont}
    The mapping $(t,x) \mapsto \nabla \mathcal{V}(t,x)$ is continuous in $\mathcal{D}_{\delta_7}$, where the domain is defined as in \eqref{eq:def_D}.
\end{lemma}
\begin{proof}
    We show the regularity for the partial derivative $\partial_{x_i} \mathcal{V}(t,x)$ for an arbitrary $i \in \{ 1,\dots,n \}$. For any $(t,x) \in \mathcal{D}_{\delta_7}$ and $(\Delta t, \Delta x)$ such that $(t + \Delta t,x + \Delta x) \in \mathcal{D}_{\delta_7}$, it holds that 
    \begin{equation*}
    \begin{aligned}
    	&\quad\vert
    		\partial_{x_i} \mathcal{V}(t+\Delta t,x + \Delta x)
    		-
    		\partial_{x_i} \mathcal{V}(t,x)
    	\vert\\
    	&\leq
    	\vert
    	\partial_{x_i} \mathcal{V}(t+\Delta t,x + \Delta x)
    	-
    	\partial_{x_i} \mathcal{V}(t+\Delta t,x)
    	\vert
    	+
    	\vert
    	\partial_{x_i} \mathcal{V}(t+\Delta t,x )
    	-
    	\partial_{x_i} \mathcal{V}(t,x)
    	\vert.
    \end{aligned}
    \end{equation*}
    Due to the gradient's continuity with respect to time, cf.~\Cref{lem:V_grad_cont_t}, the second summand on the right hand side converges to zero for $(\Delta t,\Delta x) \to 0$. Turning to the remaining summand, utilizing Taylor's theorem, we find that 
    \begin{equation*}
    \begin{aligned}
        \vert
    	\partial_{x_i} \mathcal{V}(t+\Delta t,x + \Delta x)
    	-
    	\partial_{x_i} \mathcal{V}(t+\Delta t,x)
    	\vert
    	&\leq
    	\int_0^1 \vert
    	\nabla ( \partial_{x_i} \mathcal{V}(t+\Delta t,x + \theta \Delta x) ) \cdot \Delta x \vert
    	\, \mathrm{d}\theta\\
    	=& 
    	\int_0^1 \vert e_i^\top
    	\nabla^2 \mathcal{V}(t+\Delta t,x + \theta \Delta x) \Delta x \vert
    	\, \mathrm{d}\theta
    	\leq 
    	c_\mathcal{V} \Vert \Delta x \Vert,
    \end{aligned}
    \end{equation*}
    where the last estimate is justified by \Cref{lem:Deriv_V_bd}. This concludes the proof. 
\end{proof}
It follows that the inf-sup value function $\mathcal{V}$, locally, is a classical solution to the HJI equation. 
\begin{proposition}\label{prop:minimax_V_C1}
    For every $(t,x) \in \mathcal{D}_{\delta_7}$ the inf-sup value function $\mathcal{V}$ is continuously Fr\'echet differentiable in $\mathcal{D}_{\delta_7}$ and, locally in $\mathcal{D}_{\delta_7}$, satisfies the HJI equation \eqref{eq:HJI}. 
\end{proposition}
\begin{proof}
	According to \Cref{cor:VF_smooth_inSpace} and \Cref{thm:HJI}, both partial derivatives exist in $\mathcal{D}_{\delta_7}$. Further, \Cref{lem:gradV_spaceTime_cont} ensures continuity of the spatial derivative in $\mathcal{D}_{\delta_7}$. With the formula for the time derivative \eqref{eq:HJI_deriv}, it follows that $\partial_t \mathcal{V}$ is continuous on $\mathcal{D}_{\delta_7}$ as well. Since both partial derivatives exist and are continuous on the joint space, $\mathcal{V}$ is continuously differentiable in $\mathcal{D}_{\delta_7}$. The HJI equation follows from \Cref{thm:HJI} and the boundary condition follows from \eqref{eq:def_VF}.
\end{proof}
Further, the inf-sup value function produces optimal controls. 
\begin{proposition}\label{prop:minimax_WP}
    There exists a constant $\delta_\mathrm{IS}\in(0,\delta_7]$ such that for all $t \in[0,T)$ and $x \in \mathbb{R}^n$ with $\Vert x - y_\mathrm{d}(t) \Vert < \delta_{\mathrm{IS}}$, the following holds: The unique solution $(\bar{u},\bar{w})$ with associated state $\bar{y} = y[\bar{u},\bar{w}]$ of the inf-sup problem \eqref{eq:P_cost}-\eqref{eq:P_constr} with initial time $t$ and initial state $x$, satisfies $(s,\bar{y}(s)) \in \mathcal{D}_{\delta_7}$, for all $s \in [t,T]$, and further
    \begin{equation*}
        \bar{u}(s) = -B^\top \nabla \mathcal{V}(s,\bar{y}(s))
        \qquad \text{and} \qquad
        \bar{w}(s) = \tfrac{1}{\beta} F^\top \nabla \mathcal{V}(s,\bar{y}(s)).
    \end{equation*}
\end{proposition}
\begin{proof}
    For now, set $\delta_\mathrm{IS} = \delta_7$ and fix $x \in \mathbb{R}^n$ satisfying the assumption. Then, \Cref{prop:well-posed_P} ensures that $(\bar{y},\bar{u},\bar{w})= (y[t,x],u[t,x],p[t,x])$ is the unique solution.
    With \Cref{lem:traj_est}, \Cref{lem:existence_RP}, and \eqref{eq:est_proof9}, we obtain that for every $s \in [t,T]$ it holds that
    \begin{equation}\label{eq:est_proof7}
        \Vert \bar{y}(s) - y_\mathrm{d}(s) \Vert^2
        \leq
        c_1 \Big(
            \Vert x - y_\mathrm{d}(t) \Vert^2
            +
            \Vert \bar{u} \Vert_{\mathcal{L}_m^t}^2
            +
            \Vert \bar{w} \Vert_{\mathcal{L}r^t}^2
        \Big)
        \leq 
        \Big(c_1 + c_5 +  c_5 \tfrac{\Vert F \Vert_2^2}{\beta^2}\Big)  \delta_\mathrm{IS}^2.
    \end{equation}
    Hence, an appropriate decrease of $\delta_\mathrm{IS}$ ensures that
    \begin{equation}\label{eq:proofEstimate}
        \Big(c_1 + c_5 +  c_5 \tfrac{\Vert F \Vert_2^2}{\beta^2}\Big)  \delta_\mathrm{IS}^2 
        \leq 
        \delta_7,
    \end{equation}
    and for all $s \in [t,T]$ it follows that $(s,\bar{y}(s)) \in \mathcal{D}_{\delta_7}$.

    It remains to show the feedback formulas. For any fixed $s \in [t,T)$, the dynamic programming principle ensures that $(\bar{y},\bar{u},\bar{w})$ is optimal on $[s,T]$ with initial time $s$ and initial state $\bar{y}(s)$. In other words,
    \begin{equation*}
        (\bar{y}(\tau),\bar{u}(\tau),\bar{w}(\tau))
        =
        (y[s,\bar{y}(s)](\tau),u[s,\bar{y}(s)](\tau),w[s,\bar{y}(s)](\tau))
        \qquad \tau \in [t,T].
    \end{equation*}
    The proof is finished by considering $\tau = s$, and noting that, due to \eqref{eq:est_proof7}, \Cref{lem:Adj_and_Vgrad} can be applied.  
\end{proof}
%
%%%%%%%%%%%%%%%%%%%%%%%%%%%%%%%%%%%%%%%%%%%%%%%%%%%%%%%%%%%%%%%%%%%%%%%%%%%%%%%
%%%%%%%%%%%%%%%%%%%%%%%%%%%%%%%%%%%%%%%%%%%%%%%%%%%%%%%%%%%%%%%%%%%%%%%%%%%%%%%
\section{Extension to differential games}\label{sec:proofs}
%%%%%%%%%%%%%%%%%%%%%%%%%%%%%%%%%%%%%%%%%%%%%%%%%%%%%%%%%%%%%%%%%%%%%%%%%%%%%%%
%%%%%%%%%%%%%%%%%%%%%%%%%%%%%%%%%%%%%%%%%%%%%%%%%%%%%%%%%%%%%%%%%%%%%%%%%%%%%%%
%
This section extends the results to open-loop and feedback games and presents the proofs to Theorems \ref{thm:V_C1} and \ref{thm:OL_saddlePoint}. The first technical result is required for the proof that inf-sup solutions are in fact open-loop saddle points.
\begin{lemma}\label{lem:small_u}
    Let $(t,x) \in \mathcal{D}_{\delta_\mathrm{IS}}$ and denote $\bar{w} = w[t,x]$, with the right hand side as introduced in \Cref{lem:ITF_magic_P}. 
    There exists $\delta^\prime > 0$ independent of $t$, such that for all $u \in \mathcal{L}_m^t$ satisfying $\Vert u \Vert_{\mathcal{L}_m^t}^2 < \delta^\prime$ and $s \in [t,T]$ it holds that $(s,y(s)) \in \mathcal{D}_{\delta_7}$, where $y$ denotes the solution of 
    \begin{equation*}
        \dot{y} = f(y) + Bu + F\bar{w}
        \qquad \text{in}~(t,T),
        \qquad \qquad y(t) = x.
    \end{equation*}
\end{lemma}
\begin{proof}
    Analogously to \eqref{eq:est_proof7}, we obtain that 
    \begin{equation*}
        \Vert y(s) - y_\mathrm{d}(s) \Vert^2
        \leq
        c_1 \Big(
            \Vert x - y_\mathrm{d}(t) \Vert^2
            +
            \Vert u \Vert_{\mathcal{L}_m^t}^2
            +
            \Vert \bar{w} \Vert_{\mathcal{L}r^t}^2
        \Big)
        < 
        \Vert u \Vert_{\mathcal{L}_m^t}^2 + 
        \Big(c_1 + c_5 \tfrac{\Vert F \Vert_2^2}{\beta^2}\Big)  \delta_\mathrm{IS}^2.
    \end{equation*}
    After setting $\delta^\prime = c_5 \delta_{\mathrm{IS}}^2$, \eqref{eq:proofEstimate} yields the claim.
\end{proof}
Next, we show that, for appropriate initial times and states, the unique solution of the inf-sup problem is also an open-loop saddle point. 
\begin{proposition}\label{prop:infsupToSaddle}
    There exists a constant $\Tilde{\delta} \in (0, \delta_\mathrm{IS}]$ such that for all $(t,x) \in \mathcal{D}_{\Tilde{\delta}}$ the following holds: The unique solution of the inf-sup problem \eqref{eq:P_cost}-\eqref{eq:P_constr} with initial time $t$ and initial state $x$ is an open-loop saddle point of the game with dynamics \eqref{eq:intro_dynamcis} and cost \eqref{eq:intro_cost} starting at $t$ in $x$.
\end{proposition}
\begin{proof}
    For now set $\Tilde{\delta} = \delta_\mathrm{IS}$ and let $(t,x) \in \mathcal{D}_{\Tilde{\delta}}$. According to \Cref{prop:well-posed_P}, the inf-sup problem \eqref{eq:P_cost}-\eqref{eq:P_constr} with initial time $t$ and initial state $x$ admits exactly one solution. We denote the optimal trajectory and controls by $(\bar{y},\bar{u},\bar{w})$ and show that they satisfy the saddle point estimates \eqref{eq:OLSP}. To that end, for any $u \in \mathcal{L}_m^t$ and $w \in \mathcal{L}_r^t$ we denote by $y[u,w]$ the associated solution of the state equation \eqref{eq:P_constr} with initial time and state given by $t$ and $x$, respectively.
    Then, for all $w \in \mathcal{L}_r^t$ it holds that
    \begin{equation*}
        J(y[\bar{u},w],\bar{u},w;t)
        \leq
        \sup_{\Tilde{w} \in \mathcal{L}_r^t} J(y[\bar{u},\Tilde{w}],\bar{u},\Tilde{w};t)
        =
        J(\bar{y},\bar{u},\bar{w};t),
    \end{equation*}
    and the first saddle point estimate is shown. It remains to prove that for all $u \in \mathcal{L}_m^t$ it holds that 
    \begin{equation}\label{eq:SP_est}
        J(\bar{y},\bar{u},\bar{w};t)
        \leq 
        J(y[u,\bar{w}],u,\bar{w};t).
    \end{equation}
    We begin by verifying that the estimate holds for all $u \in \mathcal{L}_m^t$ with $\Vert u \Vert_{\mathcal{L}_m^t}^2 < \delta^\prime$. To that end, we fix such an arbitrary $u \in \mathcal{L}_m^t $ with this property. 
    We denote  $\varepsilon:=\|x-y_\mathrm{d}(t)\|<\tilde\delta$,
    $y:=y[u,\bar{w}]$, and $\delta y \coloneqq y-\bar{y}$ and $\delta u \coloneqq u-\bar{u}$.
    According to \Cref{lem:small_u}, for all $s \in [t,T]$, it holds that $(s,y(s)) \in \mathcal{D}_{\delta_7}$ and with \Cref{prop:minimax_WP} we obtain $\bar{w} = \tfrac{1}{\beta} F^\top \nabla \mathcal{V}(\cdot,\bar{y}) $.
    Now, for $s\in[t,T]$, $\xi\in \mathbb{R}^n$ and $v\in\mathbb{R}^m$ define
    \begin{align*}
        H(s,\xi,v)
        &=
        \ell(s,\xi,v)+\bar{p}(s)\cdot\big(f(\xi)+Bv+F\bar{w}(s)\big),\\
        \ell(s,\xi,v)
        &=
        \tfrac12\|\xi-y_\mathrm{d}(s)\|^2+\tfrac12\|v\|^2-\tfrac\beta2\|\bar{w}(s)\|^2,
    \end{align*}
    and $\varphi(\xi)=\frac12\|\xi-y_\mathrm{d}(T)\|^2$. Then
    $J(y,u,\bar{w};t)=\int_t^T\ell(s,y,u)\,\mathrm{d}s+\varphi(y(T))$, and analogously for $(\bar{y},\bar{u})$.
    By Propositions \ref{prop:OCP_P} and \ref{prop:well-posed_P}, we have that
    \begin{equation}\label{eq:kk3}
        \dot {\bar{p}}=-\partial_\xi H(s,\bar{y},\bar{u}),
        \qquad \bar{p}(T)=\nabla\varphi(\bar{y}(T)),
        \qquad
        \partial_vH(s,\bar{y},\bar{u})=\bar{u}+B^\top \bar{p}=0,
    \end{equation}
    and further it holds that
    \begin{equation}\label{eq:kk4}
        \ell(s,y,u)-\ell(s,\bar{y},\bar{u})
        =
        H(s,y,u)-H(s,\bar{y},\bar{u})-\bar{p}\cdot\big(f(y)-f(\bar{y})\big)
        -\bar{p}\cdot B\,\delta u. 
    \end{equation}
    Since $\varphi$ is quadratic, it holds that
    \begin{equation}\label{eq:kk5}
        \varphi(y(T))-\varphi(\bar{y}(T))=\bar{p}(T)\cdot\delta y(T)+\frac12\|\delta y(T)\|^2
        \ge \bar{p}(T)\cdot\delta y(T).
    \end{equation}
    Integrating  $\frac{\mathrm{d}}{\mathrm{d}s}(\bar{p} ~\delta y) = \frac{\mathrm{d}}{\mathrm{d}s}\bar{p} ~\delta y +  \bar{p} ~\frac{\mathrm{d}}{\mathrm{d}s} \delta y$ on $(t,T)$, we obtain by \eqref{eq:kk3} that
    \begin{equation}\label{eq:kk55}
        \bar{p}(T)\cdot\delta y(T)=\int_t^T\Big(-\partial_\xi H(s,\bar{y},\bar{u})\cdot\delta y
        +\bar{p}\cdot\big(f(y)-f(\bar{y})\big)+\bar{p}\cdot B\,\delta u\Big) \, \mathrm{d}s .
   \end{equation}
    Next, integrating \eqref{eq:kk4} on $(t,T)$, adding \eqref{eq:kk5}, and observing \eqref{eq:kk3} leads to 
    \begin{equation*}
    \begin{array}l
        \int^T_t ( \ell(s,y,u)-\ell(s,\bar{y},\bar{u}) ) \, \mathrm{d}s 
        + \varphi(y(T))-\varphi(\bar{y}(T))\\[1.5ex]
        \ge \bar{p}(T)\cdot\delta y(T) + \int^T_t \big(H(s,y,u)-H(s,\bar{y},\bar{u})-\bar{p}\cdot\big(f(y)-f(\bar{y})\big)
        -\bar{p}\cdot B\,\delta u \big) \,\mathrm{d}s\\[1.5ex]
        =
        \int^T_t \big(H(s,y,u)-H(s,\bar{y},\bar{u})
        - \partial_\xi H(s,\bar{y},\bar{u})\delta y\big) \,\mathrm{d}s \eqqcolon \int^T_t G(s)\, \mathrm{d}s,
    \end{array}
    \end{equation*}
    where in the last equality \eqref{eq:kk55} was used. Consequently, we find that 
    \begin{equation}\label{eq:bregman}
        J(y,u,\bar{w};t)-J(\bar{y},\bar{u},\bar{w};t)\ \ge\ \int_t^T G(s)\,\mathrm{d}s.
    \end{equation}
    Our next objective is to estimate the right hand side from below. We require some preliminaries: 
    Again, using the reasoning presented in (v) in the proof of \Cref{lem:IFT_I}, we obtain a constant $c_f >0$ depending only on $y_\mathrm{d}$, $T$, and $\delta_7$, such that for all trajectories $z$ satisfying for all $s \in [t,T]$ that $(s,z(s)) \in \mathcal{D}_{\delta_7}$, it holds that
    \begin{equation*}
        \max_{s \in [t,T]} \Vert D^2f(z(s)) \Vert_{\mathcal{L}(\mathbb{R}^n;\mathbb{R}^{n,n})} \leq c_f.
    \end{equation*}
    Next, in addition to $\tilde\delta\le\delta_{\mathrm{IS}}$, we assume that
    \begin{equation*}
        c_f\sqrt{c_5}\,\tilde\delta\le1 .
    \end{equation*}
    By \Cref{lem:existence_RP}, we get that
    \begin{equation}\label{eq:kk6}
        c_f\|\bar{p}\|_{\mathcal{C}_t}
        \le
        c_f\sqrt{c_5}\,\varepsilon \le 1,
    \end{equation}
    and 
    \begin{equation}\label{eq:kk7}
    \big\|D^2f\big(\bar{y}(s)+\theta\,\delta y(s)\big)\big\|\le c_f \qquad\text{for all }s\in[t,T],\ \theta\in[0,1],
    \end{equation}
    where we used that $(s,y(s))\in \mathcal{D}_{\delta_7}$ and
    $(s,\bar{y}(s))\in\mathcal{D}_{\delta_7}$ for all $s\in[t,T]$ by \Cref{lem:small_u} and \Cref{prop:minimax_WP}, respectively.
    
    Since the Hamiltonian has no mixed terms in $(\xi,v)$, $G$ in \eqref{eq:bregman} can be estimated separately for these two variables. For the $v$-part of $G$  we obtain 
    $\frac12\|u\|^2-\frac12\|\bar{u}\|^2-\bar{u}\cdot\delta u=\frac12\|\delta u\|^2$.
    For the $\xi$-part, we utilize Taylor's formula with second order integral remainder term applied to $g(\xi)= \frac12\|\xi-y_\mathrm{d}(s)\|^2+\bar{p}(s)\cdot f(\xi)\in C^2(\mathbb{R}^n)$. Consequently, we have that
    \begin{equation*}
        g(y)-g(\bar{y})-\nabla g(\bar{y})\cdot\delta y
        =\int_0^1(1-\theta)\Big(\|\delta y\|^2+\bar{p}\cdot D^2f(\bar{y}+\theta\,\delta y)[\delta y,\delta y]\Big)\mathrm{d}\theta .
    \end{equation*}
    Inserting  these estimates in the definition of $G$ and using \eqref{eq:kk7} one obtains pointwise a.e. 
    \begin{equation*}
        G(s)\ \ge\ \tfrac12\|\delta u(s)\|^2+\tfrac12\big(1-c_f\|\bar{p}\|_{\mathcal{C}_t}\big)\|\delta y(s)\|^2 .
    \end{equation*}
    By \eqref{eq:kk6}, the last term is nonnegative. Integrating on $(t,T)$ and utilizing \eqref{eq:bregman} imply
    \begin{equation*}
        J(y[u,\bar{w}],u,\bar{w};t)-J(\bar{y},\bar{u},\bar{w};t)\ \ge\ \tfrac12\|u-\bar{u}\|^2_{\mathcal{L}_m^t}
        \qquad
        \text{for all }u\in \mathcal{L}_m^t\text{ with }\|u\|^2_{\mathcal{L}_m^t}<\delta'.
    \end{equation*}
    It remains to show that \eqref{eq:SP_est} holds for all $u \in \mathcal{L}_m^t$ with $\Vert u \Vert_{\mathcal{L}_m^t}^2 \geq \delta^\prime$.
    To that end, first note that with \eqref{eq:est_proof9}, we obtain that
    \begin{equation*}
        \Vert \bar{w} \Vert_{\mathcal{L}_r^t}^2
        \leq
        c_5 \tfrac{\Vert F \Vert_2^2}{\beta^2} \Vert x - y_\mathrm{d}(t) \Vert^2.
    \end{equation*}
    For all $u \in \mathcal{L}_r^t$ satisfying 
    $\Vert u \Vert_{\mathcal{L}_m^t}^2 
    \geq \Big(c_1 + c_5 \frac{\Vert F \Vert_2^2}{\beta} \Big) \Vert x - y_\mathrm{d}(t) \Vert^2$, it follows that 
    \begin{equation*}
    \begin{aligned}
        J(y[u,\bar{w}],u,\bar{w};t)
        &\geq 
        \tfrac{1}{2} \Vert u \Vert_{\mathcal{L}_m^t}^2
        -
        \tfrac{\beta}{2} \Vert \bar{w} \Vert_{\mathcal{L}_r^t}^2
        \geq 
        \tfrac{1}{2} \Vert u \Vert_{\mathcal{L}_m^t}^2
        -
        \tfrac{c_5}{2} \tfrac{\Vert F \Vert_2^2}{\beta} \Vert x - y_\mathrm{d}(0) \Vert^2\\
        &
        \geq 
        \tfrac{c_1}{2} \Vert x - y_\mathrm{d}(0) \Vert^2.
    \end{aligned}
    \end{equation*}
    Utilizing the estimate from \eqref{eq:est_proof10}, for all $u \in \mathcal{L}_m^t$ satisfying 
    $\Vert u \Vert_{\mathcal{L}_m^t}^2 
    \geq \Big(c_1 + c_5 \frac{\Vert F \Vert_2^2}{\beta} \Big) \Vert x - y_\mathrm{d}(t) \Vert^2$, it follows that
    \begin{equation*}
        J(y[u,\bar{w}],u,\bar{w};t )
        \geq 
        \inf_{\Tilde{u} \in \mathcal{L}_m^t} \sup_{w \in \mathcal{L}_r^t}
        J(y[\Tilde{u},w],\Tilde{u},w;t )
        =
        J(\bar{y},\bar{u},\bar{w};t ).
    \end{equation*}
    It is shown that \eqref{eq:OLSP} holds for all $u \in \mathcal{L}_m^t$ satisfying $\Vert u \Vert_{\mathcal{L}_m^t}^2 
    \geq \Big(c_1 + c_5 \frac{\Vert F \Vert_2^2}{\beta} \Big) \Vert x - y_\mathrm{d}(t) \Vert^2$.
    A possible decrease of $\Tilde{\delta}$ ensures that 
    $\delta^\prime > \Big(c_1 + c_5 \tfrac{\Vert F \Vert_2^2}{\beta} \Big) \Tilde{\delta}^2$.    
    Then, any $u$ with $\Vert u \Vert_{\mathcal{L}_m^t}^2 \geq \delta^\prime$ satisfies
    \begin{equation*}
        \Vert u \Vert_{\mathcal{L}_m^t}^2 
        \geq \delta^\prime
        >
        \Big(c_1 + c_5 \frac{\Vert F \Vert_2^2}{\beta} \Big) \Tilde{\delta}^2
        >
        \Big(c_1 + c_5 \frac{\Vert F \Vert_2^2}{\beta} \Big) \Vert x - y_\mathrm{d}(t) \Vert^2,
    \end{equation*}
    and the proof is finished.
\end{proof}
With this result at hand, the result on the open-loop value function follows. 
\begin{proof} of \Cref{thm:V_C1}\\
    Let $\Tilde{\delta}$ be the constant from \Cref{prop:infsupToSaddle}. The same proposition yields that for any $(t,x) \in \mathcal{D}_{\Tilde{\delta}}$, the open-loop game starting at $t$ in $x$ admits a saddle point $(\bar{u},\bar{w})$ with associated state trajectory $\bar{y}$. It follows that the game has value 
    \begin{equation*}
        V(t,x) = J(\bar{y},\bar{u},\bar{w};t) = \mathcal{V}(t,x).
    \end{equation*}
    The assertion follows with \Cref{prop:minimax_V_C1}.
\end{proof}
Next, we prove the result on the characterization of open-loop saddle points.
\begin{proof} of \Cref{thm:OL_saddlePoint}\\
    For now, we set $\delta_\mathrm{OL} = \Tilde{\delta}$ and let $(0,y_0) \in \mathcal{D}_{\delta_\mathrm{OL}}$. By \Cref{prop:minimax_WP}, the inf-sup problem \eqref{eq:P_cost}-\eqref{eq:P_constr} with initial time $t=0$ and initial state $y_0$ admits a unique solution $(\bar{y},\bar{u},\bar{w})$ and, for $s \in [0,T)$, the controls are characterized via 
    \begin{equation}\label{eq:FBEQ}
        \bar{u}(s) 
        = -B^\top \nabla \mathcal{V}(s,\bar{y}(s)),
        \qquad \qquad \qquad
        \bar{w}(s) 
        = \tfrac{1}{\beta} F^\top \nabla \mathcal{V}(s,\bar{y}(s)).
    \end{equation}
    Due to \Cref{prop:infsupToSaddle}, $(\bar{y},\bar{u},\bar{w})$ also is a saddle point of the open-loop game starting at $t = 0$ in $y_0$. We note that any saddle point is also a solution of the inf-sup problem. Hence, uniqueness follows from the fact that the inf-sup problem admits exactly one solution, cf.~\Cref{prop:minimax_V_C1} and (i) is shown. 
    Next, analogously to the proof of \Cref{prop:minimax_WP}, a decrease of $\delta_\mathrm{OL}$ ensures that for all $s \in [0,T]$ it holds that $(s,\bar{y}(s)) \in \mathcal{D}_{\Tilde{\delta}}$ and (ii) is shown. 
    Further, with \Cref{thm:V_C1}, it follows that $V$ and $V^+ = \mathcal{V}$ coincide in $\mathcal{D}_{\Tilde{\delta}}$, hence the same holds for their gradients. Finally, (iii) follows with \eqref{eq:FBEQ}.
\end{proof}
Finally, we show that the obtained feedback strategies are a saddle point of a local differential game with perfect state information structure.
\begin{proof} of \Cref{thm:FB_saddlePoint}\\
    For now, set $\delta_\mathrm{FB} = \widehat{\delta} = \tfrac{1}{2} \Tilde{\delta}$. By \Cref{thm:V_C1}, $\bar{\gamma}_u(t,x) = -B^\top V(t,x)$ and $\bar{\gamma}_w(t,x) = \tfrac{1}{\beta} F^\top V(t,x)$ are well defined on $\overline{\mathcal{D}_{\widehat{\delta}}} \subset \mathcal{D}_{\Tilde{\delta}}$.
    We proceed to verify that this pair satisfies \Cref{ass:admFB}. First, note that (i) follows immediately from the regularity of $V$ on $\overline{\mathcal{D}_{\widehat{\delta}}}$.
    To verify (ii), fix an arbitrary $t \in [0,T]$ and, for $i=1,2$ let $x_i \in \mathbb{R}^n$ be such that $\Vert x_i - y_\mathrm{d}(t) \Vert \leq \widehat{\delta}$. Then, utilizing Taylor's theorem, it follows that
    \begin{equation*}
    \begin{aligned}
        \Vert \bar{\gamma}_u(t,x_1) - \bar{\gamma}_u(t,x_2) \Vert
        &=
        \Vert B^\top (\nabla V(t,x_1) - \nabla V(t,x_2)) \Vert\\
        &\leq
        \Vert B \Vert_2 
        \int_0^1
            \Vert
            \nabla^2 V(t,x_2 + \theta (x_1 - x_2)) (x_1 - x_2) 
            \Vert
        \, \mathrm{d}\theta.
    \end{aligned}
    \end{equation*}
    With \Cref{lem:Deriv_V_bd}, it follows that
    \begin{equation*}
        \Vert \bar{\gamma}_u(t,x_1) - \bar{\gamma}_u(t,x_2) \Vert
        \leq 
        c_\mathcal{V} \, \Vert B \Vert_2 \, \Vert x_1 - x_2 \Vert,
    \end{equation*}
    and $\bar{\gamma}_u$ satisfies (ii). For $\bar{\gamma}_w$, the property can be shown analogously. 
    We turn to (iii) and, again using \Cref{lem:Deriv_V_bd}, observe that for all $(t,x) \in \overline{\mathcal{D}_{\widehat{\delta}}}$ it holds that
    \begin{equation*}
    \begin{aligned}
        \Vert \bar{\gamma}_u(t,x) \Vert
        &= 
        \Vert B^\top \nabla V(t,x) \Vert
        \leq
        c_\mathcal{V}^\prime \Vert B \Vert_2 \Vert x - y_\mathrm{d}(t) \Vert,\\
        \Vert \bar{\gamma}_w(t,x) \Vert
        &= 
        \Vert \tfrac{1}{\beta} F^\top \nabla V(t,x) \Vert
        \leq
        \tfrac{c_\mathcal{V}^\prime}{\beta} \Vert F \Vert_2 \Vert x - y_\mathrm{d}(t) \Vert.
    \end{aligned}
    \end{equation*}
    Hence, for any choices $c_\Gamma^u \geq c_\mathcal{V}^\prime \Vert B \Vert_2$ and $c_\Gamma^w \geq \tfrac{c_\mathcal{V}^\prime}{\beta} \Vert F \Vert_2$, (iii) is satisfied and it follows that $\bar{\gamma}_u \in \Gamma_u$ and $\bar{\gamma}_w \in \Gamma_w$. 
    We choose any such pair $c_\Gamma^u$, $c_\Gamma^w$ and adjust $\delta_\mathrm{FB} = \min ( \widehat{\delta}, \delta(c_\Gamma^u,c_\Gamma^w) )$, ensuring that \Cref{lem:FB_well-posed} is applicable.

    It remains to show that $(\bar{\gamma}_u,\bar{\gamma}_w)$ satisfies the saddle point inequalities.
    For this purpose, assume that $\Vert y_0-y_{\mathrm{d},0}\Vert < \delta_\mathrm{FB}$, let $(\gamma_u,\gamma_w) \in \Gamma_u \times \Gamma_w$, and set $y= y[\gamma_u,\gamma_w,y_0]$ as the closed-loop trajectory guaranteed by \Cref{lem:FB_well-posed}. 
    Subsequently, define $u(s)= \gamma_u(s,y(s))$ and  $w(s)= \gamma_w(s,y(s))$. Since $y \in \mathcal{H}^0_n$ and $V\in C^1(D_{\tilde \delta})$, it is quite straightforward to argue that $s\to V(s,y(s))$ is absolutely continuous on $[0,T]$. Consequently, for a.e.~$s\in (0,T)$ it holds that
    \begin{equation}\label{eq:kk2}
        \tfrac{\mathrm{d}}{\mathrm{d}t} 
        V(s,y(s))= \partial_t V(s,y(s)) + \nabla V(s,y(s))\cdot ( f(y(s)) + B u(s) + Fw(s)).
    \end{equation}
    Setting $\mathfrak{p}=\nabla V(s,y(s))$, from \eqref{eq:HJI_deriv} we obtain that for a.e.~$s$
    \begin{equation*}
         \partial_t V(s,y(s)) + \mathfrak{p}(s)\cdot f(y(s))=\frac{1}{2} \Vert B^\top\mathfrak{p}(s)\Vert^2- \frac{1}{2\beta} \Vert F^\top\mathfrak{p}(s)\Vert^2- \frac{1}{2}\Vert y(s) -y_\mathrm{d}(s)\Vert^2.
    \end{equation*}
    Integration over $(0,T)$ of \eqref{eq:kk2} and this last equation imply that 
    \begin{equation*}
    \begin{aligned}
        &\quad \frac{1}{2}\Vert y(T) -y_\mathrm{d}(T)\Vert^2 - V(0,y_0) \\
        & =
        \frac{1}{2}\int_0^T 
        \big( \Vert B^\top \mathfrak{p}\Vert^2- \frac{1}{\beta} \Vert F^\top \mathfrak{p}\Vert^2  
        - \Vert y-y_\mathrm{d}\Vert^2 \big) \, \mathrm{d}s 
        + \int_0^T \mathfrak{p}\cdot( Bu+ Fw) \, \mathrm{d} s.
    \end{aligned}
    \end{equation*}
    Addition of $\tfrac{1}{2}\int_0^T (\Vert y-y_\mathrm{d} \Vert^2 + \Vert u\Vert^2 - \beta \Vert w\Vert^2)\,\mathrm{d}s $ to either side of this equation gives
    \begin{equation*}
        \tilde J(\gamma_u,\gamma_w) - V(0,y_0) 
        =
        \frac{1}{2}\int_0^T \big( \Vert B^\top \mathfrak{p}\Vert^2 
        + \Vert u \Vert^2 - \beta \Vert w \Vert^2 - \frac{1}{\beta} \Vert F^\top \mathfrak{p}\Vert^2  \big) \, \mathrm{d}s 
        + \int_0^T \mathfrak{p}\cdot( Bu+ Fw) \, \mathrm{d}s,
    \end{equation*}
    with $ \tilde J(\gamma_u,\gamma_w)$ defined in Definition \ref{def:saddle2}. Consequently, we obtain that
    \begin{equation*}
        \tilde J(\gamma_u,\gamma_w) 
        =
        V(0,y_0) 
        + \frac{1}{2}\int^T_0 \Big(\Vert u(s)+B^\top\nabla V(s,y(s))\Vert^2
        %- \frac{\beta}{2}
        - \beta
        \Vert w(s)- \tfrac{1}{\beta}F^\top\nabla V(s,y(s))\Vert^2 \Big) \, \mathrm{d}s. 
    \end{equation*}
    For $(\gamma_u,\gamma_w)= (\bar{\gamma}_u,\bar{\gamma}_w)$, we obtain $\tilde J(\bar{\gamma}_u,\bar{\gamma}_w)=V(0,y_0)$. For $(\gamma_u,\gamma_w)=(\bar{\gamma}_u,\gamma_w)$, the first integrand vanishes, and hence $\tilde J(\bar{\gamma}_u,\gamma_w) \le \tilde J(\bar{\gamma}_u,\bar{\gamma}_w)$. Similarly, for 
     $ (\gamma_u,\gamma_w)=(\gamma_u,\bar{\gamma}_w)$, the second integrand vanishes, and thus $\tilde J(\gamma_u,\bar{\gamma}_w) \le \tilde J(\bar{\gamma}_u,\bar{\gamma}_w)$. Since $(\gamma_u,\gamma_w) \in \Gamma_u \times \Gamma_w$ was arbitrary, the saddle point property of $(\bar{\gamma}_u,\bar{\gamma}_w)$ follows. 
\end{proof}   
%
%%%%%%%%%%%%%%%%%%%%%%%%%%%%%%%%%%%%%%%%%%%%%%%%%%%%%%%%%%%%%%%%%%%%%%%%%%%%%%%
%%%%%%%%%%%%%%%%%%%%%%%%%%%%%%%%%%%%%%%%%%%%%%%%%%%%%%%%%%%%%%%%%%%%%%%%%%%%%%%
%Literature
%%%%%%%%%%%%%%%%%%%%%%%%%%%%%%%%%%%%%%%%%%%%%%%%%%%%%%%%%%%%%%%%%%%%%%%%%%%%%%%
%%%%%%%%%%%%%%%%%%%%%%%%%%%%%%%%%%%%%%%%%%%%%%%%%%%%%%%%%%%%%%%%%%%%%%%%%%%%%%%
%

%%-----------------------------
\bibliographystyle{siam}
\bibliography{references_arxiv} 
%%-----------------------------
\appendix
%
%%%%%%%%%%%%%%%%%%%%%%%%%%%%%%%%%%%%%%%%%%%%%%%%%%%%%%%%%%%%%%%%%%%%%%%%%%%%%%%
%%%%%%%%%%%%%%%%%%%%%%%%%%%%%%%%%%%%%%%%%%%%%%%%%%%%%%%%%%%%%%%%%%%%%%%%%%%%%%%
\section{General linear optimization problems}\label{sec:LinProb}
%%%%%%%%%%%%%%%%%%%%%%%%%%%%%%%%%%%%%%%%%%%%%%%%%%%%%%%%%%%%%%%%%%%%%%%%%%%%%%%
%%%%%%%%%%%%%%%%%%%%%%%%%%%%%%%%%%%%%%%%%%%%%%%%%%%%%%%%%%%%%%%%%%%%%%%%%%%%%%%
%
This section discusses the two general linear optimization problems required for the technical analysis of this work. The results we are going to show are closely related to standard linear-quadratic problems. However, the affine terms which appear in the cost and state equation require special attention for our purposes.  
%
%%%%%%%%%%%%%%%%%%%%%%%%%%%%%%%%%%%%%%%%%%%%%%%%%%%%%%%%%%%%%%%%%%%%%%%%%%%%%%%
%%%%%%%%%%%%%%%%%%%%%%%%%%%%%%%%%%%%%%%%%%%%%%%%%%%%%%%%%%%%%%%%%%%%%%%%%%%%%%%
\subsection{The general linear-quadratic minimization problem}\label{subsec:LinMinProb}
%%%%%%%%%%%%%%%%%%%%%%%%%%%%%%%%%%%%%%%%%%%%%%%%%%%%%%%%%%%%%%%%%%%%%%%%%%%%%%%
%%%%%%%%%%%%%%%%%%%%%%%%%%%%%%%%%%%%%%%%%%%%%%%%%%%%%%%%%%%%%%%%%%%%%%%%%%%%%%%
%
We begin with a general linear-quadratic optimization problem. For a fixed $t \in [0,T)$, trajectories $\bar{y} \in V_t$ and $\bar{p} \in V_t$ and a given set of data
$ (z_0,g_1,g_2,q_T,g_3) \in \mathbb{R}^n \times \mathcal{L}_n^t \times \mathcal{L}_n^t \times \mathbb{R}^n \times \mathcal{L}_r^t $, it reads
\begin{equation}\label{eq:linMinProb}
\begin{aligned}
    &\inf_{\omega \in \mathcal{L}_r^t}
    \int_t^T 
    - \tfrac{1}{2} \Vert z \Vert^2 
    - \tfrac{1}{2} D^2f(\bar{y})[\bar{p},z,z]
    + z \cdot g_2
    + \frac{\beta}{2} \Vert \omega \Vert^2 
    - \beta \, w(s) \cdot g_3(s) \, \mathrm{d}s
    - \tfrac{1}{2} \Vert z(T) + q_T \Vert^2\\
    &\text{subject to}\\
    & \dot{z} = Df(\bar{y}) z + F \omega + g_1,
    \qquad z(t) = z_0.
\end{aligned}
\end{equation}
The remainder of this subsection is dedicated to showing the following result.
\begin{proposition}\label{prop:main_linIP}
    There exists $\delta_\mathrm{A}^\mathrm{I} >0$ independent of $t\in [0,T)$ and $(z_0,g_1,g_2,q_T,g_3)\in \mathbb{R}^n \times \mathcal{L}_n^t \times \mathcal{L}_n^t \times \mathbb{R}^n \times \mathcal{L}_r^t$, such that for all $\bar{y}, \bar{p} \in V_t$ satisfying $\Vert \bar{y} - y_\mathrm{d} \Vert_{V_t}^2 $, $\Vert \bar{p} \Vert_{V_t}^2 < \delta_\mathrm{A}^\mathrm{I}$, it holds that
	\begin{enumerate}
		\item The minimization problem \eqref{eq:linMinProb} admits exactly one solution.
		\item The pair $(z,\omega) \in V_t \times \mathcal{L}_r^t$ solves \eqref{eq:linMinProb}, if and only if, together with  the adjoint $q \in V_t$ it solves
		\begin{equation}\label{eq:ILS}
		\begin{aligned}
			\dot{z} &= Df(\bar{y}) z +F\omega + g_1,
			\qquad \qquad \qquad \qquad \quad~~ z(t) = z_0,\\
			\dot{q} &= -Df(\bar{y})^\top q - z - D^2f(\bar{y})[\bar{p},z,\cdot] + g_2,
			\qquad q(T) = z(T) + q_T,\\
			\omega &= \tfrac{1}{\beta} F^\top q + g_3.
		\end{aligned}
		\end{equation}
		\item The unique solution $(z,\omega,q)$ of \eqref{eq:ILS} satisfies
		\begin{equation*}
		\begin{aligned}
			\Vert z \Vert_{V_t}
			+ \Vert \omega \Vert_{\mathcal{L}_r}
			+ \Vert q \Vert_{V_t}
			\leq
			c_\mathrm{A}^\mathrm{I} \Big(
			\Vert z_0 \Vert 
			+ \Vert g_1 \Vert_{\mathcal{L}_n^t}
			+ \Vert g_2 \Vert_{\mathcal{L}_n^t}
			+ \Vert q_T \Vert 
			+ \Vert g_3 \Vert_{\mathcal{L}_r^t} 
			\Big),
		\end{aligned}
		\end{equation*}
		where $c_\mathrm{A}^\mathrm{I}$ is a suitable constant independent of $t$ and $(z_0,g_1,g_2,q_T,g_3)$. 
	\end{enumerate}
\end{proposition}

The proof is conducted by showing that \eqref{eq:linMinProb} is equivalent to the minimization of a weakly coercive, strictly convex functional. 
We begin by introducing the linear solution operator $\mathcal{L} \colon \mathcal{L}_r^t \to V_t$ via $\mathcal{L}(\omega) = z$, where $z$ is the unique weak solution to 
\begin{equation*}
    \dot{z} = Df(\bar{y}) z + F\omega,
    \qquad \qquad z(t) = 0.
\end{equation*}
By $\mathcal{G}$ we denote the unique weak solution to 
\begin{equation*}
    \dot{z} = Df(\bar{y}) z + g_1,
    \qquad \qquad z(t) = z_0,
\end{equation*}
and note that 
\begin{equation}\label{eq:est_proof3}
    \Vert \mathcal{L}(\omega) \Vert_{\mathcal{L}_n^t}^2
    +
    \Vert \mathcal{L}(\omega)(T) \Vert^2 
    \leq 
    c_1 \Vert \omega \Vert_{\mathcal{L}_r^t}^2,
    \qquad \qquad
    \Vert \mathcal{G} \Vert_{V_t}^2
    \leq 
    c_2 \Big( \Vert z_0 \Vert^2 + \Vert g_1 \Vert_{\mathcal{L}_n^t}^2 \Big).
\end{equation}
Now, \eqref{eq:linMinProb} is equivalent to the unconstrained problem
\begin{equation*}
    \inf_{\omega \in \mathcal{L}_r^t} F^\mathrm{I}(\omega),
\end{equation*}
where 
\begin{equation*}
\begin{aligned}
    F^\mathrm{I}(\omega)
    &=
    \int_t^T 
    - \tfrac{1}{2} \Vert \mathcal{L}(\omega) + \mathcal{G} \Vert^2 
    - \tfrac{1}{2} D^2f(\bar{y})[\bar{p},\mathcal{L}(\omega) + \mathcal{G},\mathcal{L}(\omega) + \mathcal{G}]
    + (\mathcal{L}(\omega) + \mathcal{G}) \cdot g_2\\
    &\qquad 
    + \tfrac{\beta}{2} \Vert \omega \Vert^2 
    - \beta \, \omega \cdot g_3 \, \mathrm{d}s
    - \tfrac{1}{2} \Vert \mathcal{L}(\omega)(T) + \mathcal{G}(T) + q_T \Vert^2.
\end{aligned}
\end{equation*}
Next, assuming bounds on $\Vert \bar{y} -y_\mathrm{d} \Vert_{V_t}$ and $\Vert \bar{p} \Vert_{V_t}$, we show that $F^\mathrm{I}$ is weakly coercive and strictly convex.
\begin{lemma}\label{lem:IP_coerc_conv}
    Let \Cref{ass:general} and \Cref{ass:beta} hold. Then there exists $\delta_\mathrm{A}^\mathrm{I} >0$, independent of $t$ and $(z_0,g_1,g_2,q_T,g_3)$, such that for all $\bar{y}, \bar{p} \in V_t$ satisfying $\Vert \bar{y} -y_\mathrm{d} \Vert_{V_t}^2 $, $\Vert \bar{p} \Vert_{V_t}^2 < \delta_\mathrm{A}^\mathrm{I}$, the mapping $F^\mathrm{I}$ is weakly coercive and strictly convex. 
\end{lemma}
\begin{proof}
    We begin by showing weak coercivity. The reasoning from the proof of \Cref{lem:IFT_I} (v) and the pointwise bound on $\bar{y} - y_\mathrm{d}$, yield existence of a constant $c_f$, such that 
    \begin{equation}\label{eq:D2f_BD}
    	\forall s \in [t,T] \quad \Vert D^2f(\bar{y}(s)) \Vert_{\mathcal{L}(\mathbb{R}^n;\mathbb{R}^{n,n})} \leq c_f.
    \end{equation}
	Utilizing Young's inequality, we find that for all $\omega \in \mathcal{L}_r^t$ and $\epsilon >0$ it holds that
    \begin{equation*}
    \begin{aligned}
        2 F^\mathrm{I}(\omega)
        &\geq 
        - (1 + \epsilon + \epsilon + c_f \Vert \bar{p} \Vert_{V_t} + \epsilon) \Vert \mathcal{L}(\omega) \Vert_{\mathcal{L}_r^t}^2
        - (1 + \tfrac{1}{\epsilon} + 1 + c_f \Vert \bar{p} \Vert_{V_t} + \tfrac{c_f^2 \Vert \bar{p} \Vert_{V_t}^2}{\epsilon}) \Vert \mathcal{G} \Vert_{\mathcal{L}_r^t}^2\\
        &-(1 + \tfrac{1}{\epsilon}) \Vert g_2 \Vert_{\mathcal{L}_n^t}^2
        + (1- \epsilon) \beta \Vert \omega \Vert_{\mathcal{L}_r^t}^2 
        - \tfrac{\beta}{\epsilon} \Vert g_3 \Vert_{\mathcal{L}_r^t}^2
        - (1+\epsilon) \Vert \mathcal{L}(\omega)(T) \Vert^2\\
        &- (1 + \tfrac{1}{\epsilon})\Vert \mathcal{G}(T) + q_T \Vert^2.
    \end{aligned}
    \end{equation*}
    With \eqref{eq:est_proof3} and the assumption on $\bar{p}$, it follows that
    \begin{equation}\label{eq:coerc_I}
    \begin{aligned}
        2 F^\mathrm{I}(\omega)
        &\geq 
        \Big[ (\beta- c_1) -\epsilon (\beta + 3 c_1 ) - c_f \delta_\mathrm{A}^\mathrm{I} \Big]
        \Vert \omega \Vert_{\mathcal{L}_r^t}^2
        - (2 + 2 \epsilon^{-1} + c_f \delta_\mathrm{A}^\mathrm{I} + \tfrac{1}{\epsilon} {c_f}^2 {\delta_\mathrm{A}^\mathrm{I}}^2 ) \Vert \mathcal{G} \Vert_{V_t}^2\\
        &\quad - (1 + \epsilon^{-1}) \Vert g_2 \Vert_{\mathcal{L}_n^t}^2
        - \beta \epsilon^{-1} \Vert g_3 \Vert_{\mathcal{L}_r^t}^2
        - (2 + 2\epsilon^{-1}) \Vert q_T \Vert^2.
    \end{aligned}
    \end{equation}
    By assumption, it holds that $\beta- c_1 >0$. Hence, we can choose $\epsilon$ and $\delta_\mathrm{A}^\mathrm{I}$ sufficiently small such that $ (\beta- c_1) -\epsilon (\beta - 3 c_1 ) - c_f \delta_\mathrm{A}^\mathrm{I} > 0$ and weak coercivity of $F^\mathrm{I}$ follows.

    To show strict convexity of $F^\mathrm{I}$, it suffices to show strict convexity of 
    \begin{equation*}
        Q(\omega) = - \Vert \mathcal{L}(\omega) \Vert_{\mathcal{L}_n^t}^2
        - \int_t^T D^2f(\bar{y}) [\bar{p},\mathcal{L}(\omega),\mathcal{L}(\omega)] \, \mathrm{d}s
        - \Vert \mathcal{L}(\omega)(T) \Vert^2 
        + \beta \Vert \omega \Vert_{\mathcal{L}_r^t}^2.
    \end{equation*}
    To that end, for $\alpha \in [0,1]$ and $\omega,v \in \mathcal{L}_r^t$ consider that 
    \begin{equation*}
    \begin{aligned}
        &Q(\alpha \omega + (1-\alpha) v )
        =
        \alpha Q(\omega) + (1-\alpha) Q(v)\\
        &\quad
        - (\alpha^2 - \alpha) \Vert \mathcal{L}(\omega) \Vert_{\mathcal{L}_n^t}^2
        - (\alpha^2-\alpha) \Vert \mathcal{L}(v) \Vert_{\mathcal{L}_n^t}^2 
        + 2 (\alpha^2-\alpha) \langle \mathcal{L}(\omega), \mathcal{L}(v) \rangle_{\mathcal{L}_n^t}\\
        &\quad 
        - (\alpha^2 - \alpha) \int_t^T D^2f(\bar{y})[\bar{p},\mathcal{L}(\omega),\mathcal{L}(\omega)] \, \mathrm{d}s 
        - (\alpha^2 - \alpha) \int_t^T D^2f(\bar{y})[\bar{p},\mathcal{L}(v),\mathcal{L}(v)] \, \mathrm{d}s \\
        &\quad 
        + 2 (\alpha^2 - \alpha) \int_t^T D^2f(\bar{y})[\bar{p},\mathcal{L}(\omega),\mathcal{L}(v)] \, \mathrm{d}s\\
        &\quad
        - (\alpha^2 - \alpha) \Vert \mathcal{L}(\omega)(T) \Vert^2 
        - (\alpha^2-\alpha) \Vert \mathcal{L}(v)(T) \Vert^2
        + 2 (\alpha^2-\alpha) \langle \mathcal{L}(\omega)(T) , \mathcal{L}(v)(T) \rangle\\
        &\quad
        + (\alpha^2 -\alpha) \beta \Vert \omega \Vert_{\mathcal{L}_r^t}^2
        + (\alpha^2-\alpha) \beta \Vert v \Vert_{\mathcal{L}_r^t}^2
        - 2 (\alpha^2-\alpha) \beta \langle \omega,v \rangle_{\mathcal{L}_r^t}\\
        &=
        \alpha Q(\omega) + (1-\alpha) Q(v)
        +(\alpha^2 - \alpha) 
        \Big( - \Vert \mathcal{L}(\omega-v) \Vert_{\mathcal{L}_n^t}^2\\
        &\qquad- \int_t^T D^2f(\bar{y})[\bar{p},\mathcal{L}(\omega-v),\mathcal{L}(\omega-v)] \, \mathrm{d}s
        \qquad- \Vert \mathcal{L}(\omega-v)(T) \Vert^2
        + \beta \Vert \omega - v\Vert_{\mathcal{L}_r^t}^2 \Big).
    \end{aligned}
    \end{equation*}
    Since $\alpha^2 - \alpha \leq 0$, with \eqref{eq:est_proof3}, \eqref{eq:D2f_BD}, and the assumed bound on $\bar{p}$, it follows that 
    \begin{equation*}
    \begin{aligned}
        &Q(\alpha \omega + (1-\alpha) v )
        \leq 
        \alpha Q(\omega) + (1-\alpha) Q(v)
        + (\alpha^2 - \alpha ) (\beta - c_1 - c_1 c_f \delta_\mathrm{A}^\mathrm{I} ) \Vert \omega - v\Vert_{\mathcal{L}_r^t}^2.
    \end{aligned}
    \end{equation*}
    Due to \Cref{ass:beta}, for a sufficiently small $\delta_\mathrm{A}^\mathrm{I}$, the last summand on the right hand side is non positive, and convexity follows. For $\alpha \in (0,1)$ and $\omega \neq v$, it is strictly negative, and strict convexity is shown. 
\end{proof}
Next, we establish the first Fr\'echet derivative of $F^\mathrm{I}$.
\begin{lemma}\label{lem:IP_deriv}
    Let \Cref{ass:general} and \Cref{ass:beta} hold. Then $F^\mathrm{I}$ is continuously differentiable with derivative
    \begin{equation*}
        DF^\mathrm{I}(\bar{\omega}) = -F^\top q + \beta \bar{\omega} - \beta g_3,
    \end{equation*}
    where for $\bar{z} = \mathcal{L}(\bar{\omega}) + \mathcal{G}$, the function $q$ is the unique weak solution of 
    \begin{equation}\label{eq:lin_ad}
        \dot{q} = - Df(\bar{y})^\top q - \bar{z} - D^2f(\bar{y})[\bar{p},\bar{z},\cdot] + g_2,
        \qquad q(T) = \bar{z}(T) + q_T.
    \end{equation}
\end{lemma}
\begin{proof}
    For any $\mu \in \mathcal{L}_r^t$ denote $\Tilde{z} = \mathcal{L}(\mu)$. By testing \eqref{eq:lin_ad} with $\Tilde{z}$ and testing the equation satisfied by $\Tilde{z}$ with $q$, we obtain the duality relation
    \begin{equation*}
        \int_t^T F^\top q(s) \cdot \mu(s) \, \mathrm{d}s
        =
        \int_t^T \bar{z}(s) \cdot \Tilde{z}(s) 
        + D^2f(\bar{y})[\bar{p},\bar{z},\Tilde{z}] 
        - g_2(s) \cdot \Tilde{z}(s) \, \mathrm{d}s + \Tilde{z}(T) \cdot q(T).
    \end{equation*}
    The assertion follows with an application of the chain rule and the fact that $D\mathcal{L}(\omega) \mu = \mathcal{L}(\mu) = \Tilde{z}$.
\end{proof}
With these preparations at hand we are now in a position to prove \Cref{prop:main_linIP}.
\begin{proof} of \Cref{prop:main_linIP}~\\
	(i) The unique solvability of \eqref{eq:linMinProb} follows directly by an application of \cite[Sec.~2.9, Prop.~1]{Zei95AMS109}. \Cref{lem:IP_coerc_conv} and \Cref{lem:IP_deriv} verify, that the assumptions are satisfied.\\
	(ii) Again, according to \cite[Sec.~2.9, Prop.~1]{Zei95AMS109}, any $\omega$ solves \eqref{eq:linMinProb}, if and only if $DF^\mathrm{I}(\omega) = 0$. The assertion follows with \Cref{lem:IP_deriv}.\\
	(iii) It remains to show the estimate. Let $(\bar{z},\bar{\omega},\bar{q})$ be the unique solution, i.e., $\bar{\omega}$ minimizes $F^\mathrm{I}$. Utilizing Young's inequality, it follows that
	\begin{equation*}
		\begin{aligned}
			2 F^\mathrm{I}(\bar{\omega}) 
			\leq 2 F^\mathrm{I}(0)
            \leq
            (c_f \sqrt{\delta_{\mathrm{A}^\mathrm{I}}}  + 1)
            \mathcal{G} \Vert{V_t}^2
            + \Vert g_2 \Vert_{\mathcal{L}_n^t}^2			
		\end{aligned}
	\end{equation*}
	With \eqref{eq:est_proof3} and \eqref{eq:coerc_I} we obtain existence of a constant $c >0$ independent of $t$, such that 
	\begin{equation*}
		\Vert \bar{w} \Vert_{\mathcal{L}_r^t}^2
		\leq 
		c \Big( 
		\Vert z_0 \Vert^2 + \Vert g_1 \Vert_{\mathcal{L}_n^t}^2 + \Vert g_2 \Vert_{\mathcal{L}_n^t}^2
		+ \Vert q_T \Vert^2 + \Vert g_3 \Vert_{\mathcal{L}_r^t}^2
		\Big).
	\end{equation*} 
	Analogous bounds for $\bar{z}$ and $\bar{q}$ follow using standard arguments.
\end{proof}
%
%%%%%%%%%%%%%%%%%%%%%%%%%%%%%%%%%%%%%%%%%%%%%%%%%%%%%%%%%%%%%%%%%%%%%%%%%%%%%%%
%%%%%%%%%%%%%%%%%%%%%%%%%%%%%%%%%%%%%%%%%%%%%%%%%%%%%%%%%%%%%%%%%%%%%%%%%%%%%%%
\subsection{The general linear-quadratic inf-sup problem}\label{subsec:LinSadProb}
%%%%%%%%%%%%%%%%%%%%%%%%%%%%%%%%%%%%%%%%%%%%%%%%%%%%%%%%%%%%%%%%%%%%%%%%%%%%%%%
%%%%%%%%%%%%%%%%%%%%%%%%%%%%%%%%%%%%%%%%%%%%%%%%%%%%%%%%%%%%%%%%%%%%%%%%%%%%%%%
%
Next, we consider a general linear quadratic inf-sup problem arising from a linearization of \eqref{eq:P_cost}-\eqref{eq:P_constr}. For a fixed $t \in [0,T)$, given trajectories $\bar{y}$, $\bar{p} \in V_t$, and given data $(z_0,h_1,h_2,q_T,h_3,h_4) \in \mathbb{R}^n \times \mathcal{L}_n^t \times \mathcal{L}_n^t \times \mathbb{R}^n \times \mathcal{L}_r^t \times \mathcal{L}_m^t$ it reads
\begin{equation}\label{eq:lin_P}
\begin{aligned}
	&\inf_{v \in \mathcal{L}_m^t} \sup_{\omega \in \mathcal{L}_r^t}
	\int_t^T 
	\tfrac{1}{2} \Vert z \Vert^2 
	+ \tfrac{1}{2} D^2f(\bar{y})[\bar{p},z,z]
	- z \cdot h_2
	+ \tfrac{1}{2} \Vert v \Vert^2
	- v \cdot h_4\\
	&\qquad \qquad \qquad - \tfrac{\beta}{2} \Vert \omega \Vert^2
	+ \beta \omega \cdot h_3
	\, \mathrm{d}s 
	+ \tfrac{1}{2} \Vert z(T) + q_T \Vert^2\\ 
	&\text{subject to}\\
	&\dot{z} = Df(\bar{y}) z + Bv + Fw + h_1,
	\qquad \qquad 
	z(t) = z_0.
\end{aligned}
\end{equation}
Throughout the remainder of this subsection we prove the following proposition.
\begin{proposition}\label{prop:main_linP}
	There exists a constant $\delta_\mathrm{A} >0$ that is independent of $t\in [0,T)$ and $(z_0,h_1,h_2,q_T,h_3,h_4) \in \mathbb{R}^n \times \mathcal{L}_n^t \times \mathcal{L}_n^t \times \mathbb{R}^n \times \mathcal{L}_r^t \times \mathcal{L}_m^t$, such that for all $\bar{y}, \bar{p} \in V_t$ satisfying $\Vert \bar{y} -y_\mathrm{d} \Vert_{V_t}^2 $, $\Vert \bar{p} \Vert_{V_t}^2 < \delta_\mathrm{A}$, it holds that
	\begin{enumerate}
		\item The inf-sup problem \eqref{eq:lin_P} admits exactly one solution.
		\item The triple $(z,v,\omega) \in V_t \times \mathcal{L}_m^t \times \mathcal{L}_r^t$ solves \eqref{eq:lin_P}, if and only if, together with a suitable adjoint $q \in V_t$ it solves
		\begin{equation}\label{eq:LS}
		\begin{aligned}
			\dot{z} &= Df(\bar{y}) z + Bv +F\omega + h_1,
			\qquad \qquad \qquad \quad z(t) = z_0,\\
			\dot{q} &= -Df(\bar{y})^\top q - z - D^2f(\bar{y})[\bar{p},z,\cdot] + h_2,
			\qquad q(T) = z(T) + q_T,\\
			v &= -B^\top q + h_4,\\
			\omega &= \tfrac{1}{\beta} F^\top q + h_3.
		\end{aligned}
		\end{equation}
		\item The unique solution $(z,v,\omega,q)$ of \eqref{eq:LS} satisfies
		\begin{equation*}
		\begin{aligned}
			&\Vert z \Vert_{V_t}
			+ \Vert v \Vert_{\mathcal{L}_m^t}
			+ \Vert \omega \Vert_{\mathcal{L}_r}
			+ \Vert q \Vert_{V_t}\\
			&\qquad \leq
			c_\mathrm{A} \Big(
			\Vert z_0 \Vert 
			+ \Vert h_1 \Vert_{\mathcal{L}_n^t}
			+ \Vert h_2 \Vert_{\mathcal{L}_n^t}
			+ \Vert q_T \Vert 
			+ \Vert h_3 \Vert_{\mathcal{L}_r^t} 
			+ \Vert h_4 \Vert_{\mathcal{L}_m^t}
			\Big),
		\end{aligned}
		\end{equation*}
		where $c_\mathrm{A}$ is a suitable constant independent of $t$ and $(z_0,h_1,h_2,q_T,h_3,h_4)$. 
	\end{enumerate}
\end{proposition}
The proof is conducted as follows. First, utilizing \Cref{prop:main_linIP}, the inner optimization is replaced by its optimality condition. Then, the resulting minimization problem is recast as the minimization of a weakly coercive, strictly convex functional.
\begin{lemma}
	Let $t \in [0,T)$ and assume $\Vert \bar{y} - y_\mathrm{d}\Vert_{V_t}^2$, $\Vert \bar{p} \Vert_{V_t}^2 < \delta_\mathrm{A}^\mathrm{I}$. For any $v \in \mathcal{L}_m^t$, the system 
	\begin{equation}\label{eq:cpl_sys}
	\begin{aligned}
		\dot{z} &= Df(\bar{y}) z + Bv + \tfrac{1}{\beta} FF^\top q,
		\qquad \qquad \quad~~ z(t) = 0,\\
		\dot{q} &= -Df(\bar{y})^\top q - z - 	D^2f(\bar{y})[\bar{p},z,\cdot],
		\qquad ~q(T) = z(T).
	\end{aligned}
	\end{equation}
	admits exactly one solution $(z,q)$. It depends linearly on $v$ and satisfies
	\begin{equation*}
	\begin{aligned}
		\Vert z \Vert_{V_t}
		+ \Vert q \Vert_{V_t}
		\leq
		\Tilde{c}_\mathrm{A} 
		\Vert v \Vert_{\mathcal{L}_n^t},
	\end{aligned}
	\end{equation*}
	where $\Tilde{c}_\mathrm{A}$ is constant independent of $t$. 
\end{lemma}
\begin{proof}
	The unique solvability and the estimate follow directly by an application of \Cref{prop:main_linIP}, where one sets $(z_0,g_1,g_2,q_T,g_3) = (0,Bv,0,0,0)$. Linearity can be proven by basic calculus and we omit the details. 
\end{proof}
This result allows the definition of linear, bounded operators 
\begin{equation*}
	\mathcal{L}^z \colon v \in \mathcal{L}_m^t \mapsto z = \mathcal{L}^z(v),
	\qquad \qquad
	\mathcal{L}^q \colon v \in \mathcal{L}_m^t \mapsto q = \mathcal{L}^q(v),
\end{equation*}
where $(z,q)$ is the unique solution of \eqref{eq:cpl_sys} associated with $v$.
Next, for any fixed $(z_0,h_1,h_2,q_T,h_3)$, we define $z = \mathcal{G}^z$ as the unique solution to
\begin{equation*}
	\dot{z} = Df(\bar{y}) z + \tfrac{1}{\beta} Fh_3 + h_1,
	\qquad z(t) = z_0,
\end{equation*}
and $q = \mathcal{G}^q$ as the unique solution to
\begin{equation*}
	\dot{q} = - Df(\bar{y})^\top q + h_2,
	\qquad q(T) = q_T.
\end{equation*}
Again, using standard arguments, it follows that 
\begin{equation}\label{eq:est_G1_G2}
	\Vert \mathcal{G}^z \Vert_{V_t}^2 
	\leq 
	c_2 \Big( \Vert z_0 \Vert^2 + \Vert h_1 \Vert_{\mathcal{L}_n^t}^2
	+ \Vert h_3 \Vert_{\mathcal{L}_r^t}^2 \Big),
	\qquad
	\Vert \mathcal{G}^q \Vert_{V_t}^2
	\leq 
	c_2 \Big( \Vert q_T \Vert^2 + \Vert h_2 \Vert_{\mathcal{L}_n^t}^2 \Big).
\end{equation}
Now, the inf-sup problem can be recast as the minimization of a functional. 
\begin{lemma}\label{lem:linP_red}
	Let $t \in [0,T)$ and $(z_0,h_1,h_2,q_T,h_3,h_4) \in \mathbb{R}^n \times \mathcal{L}_n^t \times \mathcal{L}_n^t \times \mathbb{R}^n \times \mathcal{L}_r^t \times \mathcal{L}_m^t$ be fixed and assume that $\Vert \bar{y} - y_\mathrm{d}\Vert_{V_t}^2$, $\Vert \bar{p} \Vert_{V_t}^2 < \delta_\mathrm{A}^\mathrm{I}$. Then \eqref{eq:lin_P} is equivalent to 
	\begin{equation*}
		\inf_{v \in \mathcal{L}_m^t} F^{\mathrm{r}}(v),
	\end{equation*}
	where 
	\begin{equation*}
	\begin{aligned}
		F^{\mathrm{r}}(v) 
		&= \int_t^T 
		\tfrac{1}{2} \Vert \mathcal{L}^z(v) + \mathcal{G}^z \Vert^2
		+ \tfrac{1}{2} D^2f(\bar{y})[\bar{p}, \mathcal{L}^z(v) + \mathcal{G}^z, \mathcal{L}^z(v) + \mathcal{G}^z]
		- ( \mathcal{L}^z(v) + \mathcal{G}^z) \cdot h_2\\
		& + \tfrac{1}{2} \Vert v \Vert^2
		- v \cdot h_4
		- \tfrac{\beta}{2} \Vert \tfrac{1}{\beta} F^\top ( \mathcal{L}^q(v) + \mathcal{G}^q) + h_3 \Vert^2
		+ (F^\top(\mathcal{L}^q(v) + \mathcal{G}^q) + \beta h_3 ) \cdot h_3 \, \mathrm{d}s\\
		&\quad+ \tfrac{1}{2} \Vert \mathcal{L}^z(v)(T) + \mathcal{G}^z(T) + q_T \Vert^2.
	\end{aligned}
	\end{equation*}
	Also, there exists $c_\mathrm{A}^\prime$, such that any solution $(\bar{v},\bar{\omega})$ with state $\bar{z}$ and adjoint $\bar{p}$ satisfies
	\begin{equation*}
		\Vert \bar{z} \Vert_{V_t}
		+ \Vert \bar{\omega} \Vert_{\mathcal{L}_r^t}
		+ \Vert \bar{p} \Vert_{V_t}
		\leq
		c_\mathrm{A}^\prime \Vert \bar{v} \Vert_{\mathcal{L}_m^t}
		+ c_\mathrm{A}^\prime \Big(
			\Vert z_0 \Vert 
			+ \Vert q_T \Vert
			+ \Vert h_1 \Vert_{\mathcal{L}_n^t}
			+ \Vert h_2 \Vert_{\mathcal{L}_n^t}
			+ \Vert h_3 \Vert_{\mathcal{L}_r^t}
		\Big).
	\end{equation*}
\end{lemma}
\begin{proof}
	For any fixed $v \in \mathcal{L}_m^t$, the inner optimization of \eqref{eq:lin_P} is equivalent to  
	\begin{equation*}
	\begin{aligned}
		&\inf_{\omega \in \mathcal{L}_r^t}
		\int_t^T 
		-\tfrac{1}{2} \Vert z \Vert^2 
		- \tfrac{1}{2} D^2f(\bar{y})[\bar{p},z,z]
		+ z \cdot h_2
		+ \tfrac{\beta}{2} \Vert \omega \Vert^2
		- \beta \omega \cdot h_3
		\, \mathrm{d}s 
		- \tfrac{1}{2} \Vert z(T) + q_T \Vert^2,\\ 
		%&\text{subject to}\\
		\text{s.t.}~&\dot{z} = Df(\bar{y}) z + Bv + Fw + h_1,
		\qquad \qquad 
		z(t) = z_0.
	\end{aligned}
	\end{equation*}
	This is precisely the minimization problem \eqref{eq:linMinProb}
	with 
	$z_0 = z_0$,
	$g_1 = Fv + h_1$,
	$g_2 = h_2$,
	$q_T = q_T$, and
	$g_3 = h_3$.
	According to \Cref{prop:main_linIP}, it admits exactly one solution, given by the unique solution $(\bar{z},\bar{\omega},\bar{q})$ of the system \eqref{eq:ILS}. Inserting the optimality condition in the state equation, and plugging in the data at hand, it reads
	\begin{equation*}
	\begin{aligned}
		\dot{z} &= Df(\bar{y}) z + Bv + \tfrac{1}{\beta} FF^\top q + \tfrac{1}{\beta}F h_3 + h_1,
		\quad \qquad \quad z(t) = z_0,\\
		\dot{q} &= -Df(\bar{y})^\top q - z - 	D^2f(\bar{y})[\bar{p},z,\cdot] + h_2,
		\qquad \qquad q(T) = z(T) + q_T.
	\end{aligned}
	\end{equation*}
	By construction, for each $v$, the unique solution is given by $(\bar{z},\bar{q}) = (\mathcal{L}^z(v) + \mathcal{G}^z,\mathcal{L}^q(v) + \mathcal{G}^q)$, and the assertion follows. The estimate follows directly from \Cref{prop:main_linIP}.
\end{proof}
We proceed by showing weak coercivity and strict convexity of $F^{\mathrm{r}}$.
\begin{lemma}\label{lem:weakCoer_linP}
	Let \Cref{ass:general} and \Cref{ass:beta} hold. Then there exists $\delta_\mathrm{A} \in (0,\delta_\mathrm{A}^\mathrm{I}]$, independent of $t$ and $(z_0,h_1,h_2,q_T,h_3,h_4)$, such that for all $\bar{y}, \bar{p} \in V_t$ satisfying $\Vert \bar{y} - y_\mathrm{d} \Vert_{V_t}^2 $, $\Vert \bar{p} \Vert_{V_t}^2 < \delta_\mathrm{A}$, the mapping $F^{\mathrm{r}}$ is weakly coercive and strictly convex. 
\end{lemma}
\begin{proof}
	To show weak coercivity, consider that, due to Young's inequality and \eqref{eq:D2f_BD}, for all $v \in \mathcal{L}_m^t$ and $\epsilon > 0$ it holds that
	\begin{equation*}
	\begin{aligned}
		2 F^{\mathrm{r}}(v)
		&\geq 
		\Vert \mathcal{L}^z(v) \Vert_{\mathcal{L}_n^t}^2
		+ \Vert \mathcal{G}^z \Vert_{\mathcal{L}_n^t}^2
		- \Vert \mathcal{L}^z(v) \Vert_{\mathcal{L}_n^t} \Vert \mathcal{G}^z \Vert_{\mathcal{L}_n^t}
		+ D^2f(\bar{y})[\bar{p},\mathcal{L}^z(v),\mathcal{L}^z(v)]\\ 
		&+ D^2f(\bar{y})[\bar{p},\mathcal{G}^z,\mathcal{G}^z]
		+ 2 D^2f(\bar{y})[\bar{p},\mathcal{L}^z(v),\mathcal{G}^z]
		- \Vert \mathcal{L}^z(v) \Vert_{\mathcal{L}_n^t} \Vert h_2 \Vert_{\mathcal{L}_n^t}
		- \Vert \mathcal{G}^z \Vert_{\mathcal{L}_n^t} \Vert h_2 \Vert_{\mathcal{L}_n^t}\\
		&+ \Vert v \Vert_{\mathcal{L}_m^t}^2
		- \Vert v \Vert_{\mathcal{L}_m^t} \Vert h_4 \Vert_{\mathcal{L}_m^t}
		- \tfrac{1}{\beta} \Vert F^\top (\mathcal{L}^q(v) + \mathcal{G}^q) \Vert_{\mathcal{L}_r^t}^2
		- \beta \Vert h_3 \Vert_{\mathcal{L}_r^t}^2\\
		&-2 \beta \langle \tfrac{1}{\beta}F^\top (\mathcal{L}^q(v) + \mathcal{G}^q), h_3 \rangle_{\mathcal{L}_r^t} 
		+ 2 \langle F^\top (\mathcal{L}^q(v) + \mathcal{G}^q), h_3 \rangle_{\mathcal{L}_r^t}
		+ 2 \beta \Vert h_3 \Vert_{\mathcal{L}_r^t}^2\\   
		&+ \Vert \mathcal{L}^z(v)(T) \Vert^2 
		+ \Vert \mathcal{G}^z(T) + q_T \Vert^2\\
		&\geq 
		\Big(  
		1 - \epsilon - c_f \Vert \bar{p} \Vert_{V_t}
		- \epsilon - \epsilon
		\Big) 
		\Vert \mathcal{L}^z(v) \Vert_{\mathcal{L}_n^t}^2
		+\Big(
		1 - \tfrac{1}{\epsilon} - c_f \Vert \bar{p} \Vert_{V_t}
		- c_f^2 \Vert \bar{p} \Vert_{V_t}^2 \tfrac{1}{\epsilon} 
		- 1
		\Big)
		\Vert \mathcal{G}^z \Vert_{\mathcal{L}_n^t}^2\\
		&-\Big( \tfrac{1}{\epsilon} + 1
		\Big)
		\Vert h_2 \Vert_{\mathcal{L}_n^t}^2
		+ \Big(
		1 - \epsilon
		\Big) 
		\Vert v \Vert_{\mathcal{L}_m^t}^2
		- \tfrac{1}{\epsilon} \Vert h_4 \Vert_{\mathcal{L}_m^t}^2
		- \Big(  
		\tfrac{1}{\beta} + \tfrac{\epsilon}{2\beta}
		\Big)
		\Vert F^\top \mathcal{L}^q(v) \Vert_{\mathcal{L}_r^t}^2\\
		&- \Big(  
		\tfrac{1}{\beta} + \tfrac{1}{2\epsilon \beta}
		\Big)
		\Vert F^\top \mathcal{G}^q \Vert_{\mathcal{L}_n^t}^2
		+ \beta \Vert h_3 \Vert_{\mathcal{L}_r^t}^2
		+ \Vert \mathcal{L}^z(v)(T) \Vert^2 
		+ \Vert \mathcal{G}^z(v)(T) + q_T \Vert^2\\
		&\geq 
		\Big( 1 - \epsilon \Big) \Vert v \Vert_{\mathcal{L}_m^t}^2
		+
		\Big(
		1 - 3 \epsilon - c_f \sqrt{\delta_\mathrm{A}}
		\Big)
		\Big(
		\Vert \mathcal{L}^z(v)(T) \Vert^2
		+ \Vert \mathcal{L}^z(v) \Vert_{\mathcal{L}_n^t}^2
		\Big)\\
		&- \Big(
		\tfrac{1}{\beta} + \tfrac{\epsilon}{2\beta}
		\Big) \Vert F \Vert_2^2
		\Vert \mathcal{L}^q(v) \Vert_{\mathcal{L}_n^t}^2
		- \Big(
		c_f \sqrt{\delta_\mathrm{A}} 
		+ \tfrac{1}{\epsilon} c_f^2 \sqrt{\delta_\mathrm{Q}} 
		+ \tfrac{1}{\epsilon}
		\Big)
		\Vert \mathcal{G}^z \Vert_{\mathcal{L}_n^t}^2\\
		&-
		\Big( 1 + \tfrac{1}{\epsilon} \Big) \Vert h_2 \Vert_{\mathcal{L}_n^t}^2
		- \tfrac{1}{\epsilon} \Vert h_4 \Vert_{\mathcal{L}_m^t}^2
		- \Big( \tfrac{1}{\beta} + \tfrac{1}{2 \epsilon \beta} \Big)
		\Vert F \Vert_2^2 \Vert \mathcal{G}^q \Vert_{\mathcal{L}_n^t}^2.
	\end{aligned}
	\end{equation*}
	Analogously to \eqref{eq:est_proof4}, we obtain that 
	\begin{equation*}
		\Vert \mathcal{L}^q(v) \Vert_{\mathcal{L}_n^t}^2
		\leq 
		\Big( 1 + c_f^2 \Vert \bar{p} \Vert_{V_t}^2 \Big)
		T e^{T(2L_f + 2)}
		\Big(  
		\Vert \mathcal{L}^z(v)(T) \Vert^2 
		+ \Vert \mathcal{L}^z \Vert_{\mathcal{L}_n^t}^2 
		\Big).
	\end{equation*}
	Since $\Vert F \Vert_2^2 T e^{T(2L_f + 2)} \leq c_1$, it follows that
	\begin{equation*}
	\begin{aligned}
		2F^{\mathrm{r}}(v)
		&\geq 
		\Big( 1-\epsilon \Big) \Vert v \Vert_{\mathcal{L}_m^r}^2\\
		&+
		\Big(
		(1 - \tfrac{c_1}{\beta}) - 3 \epsilon - c_f \sqrt{\delta_\mathrm{A}} - \tfrac{\epsilon}{2} \tfrac{c_1}{\beta}
		\Big)
		\Big(
		\Vert \mathcal{L}^z(v)(T) \Vert^2
		+ \Vert \mathcal{L}^z(v) \Vert_{\mathcal{L}_n^t}^2
		\Big)\\
		&- \delta_\mathrm{A}^2 \Big(
		\tfrac{1}{\beta} + \tfrac{\epsilon}{2\beta}
		\Big) \Vert F \Vert_2^2
		c_f^2  
		T e^{T(2L_f + 2)}
		\Big(  
		\Vert \mathcal{L}^z(v)(T) \Vert^2 
		+ \Vert \mathcal{L}^z \Vert_{\mathcal{L}_n^t}^2 
		\Big)\\
		&- \Big(
		c_f \sqrt{\delta_\mathrm{A}} 
		+ \tfrac{1}{\epsilon} c_f^2 \sqrt{\delta_\mathrm{Q}} 
		+ \tfrac{1}{\epsilon}
		\Big)
		\Vert \mathcal{G}^z \Vert_{\mathcal{L}_n^t}^2\\
		&-
		\Big( 1 + \tfrac{1}{\epsilon} \Big) \Vert h_2 \Vert_{\mathcal{L}_n^t}^2
		- \tfrac{1}{\epsilon} \Vert h_4 \Vert_{\mathcal{L}_m^t}^2
		- \Big( \tfrac{1}{\beta} + \tfrac{1}{2 \epsilon \beta} \Big)
		\Vert F \Vert_2^2 \Vert \mathcal{G}^q \Vert_{\mathcal{L}_n^t}^2.
	\end{aligned}
	\end{equation*}
	Since we have $ 1 - \tfrac{c_1}{\beta} > 0 $, with a sufficiently small $\epsilon > 0$, a possible decrease of $\delta_\mathrm{A}$, and appropriate constants $c, c^\prime > 0$, we obtain that
	\begin{equation}\label{eq:est_proof5}
	\begin{aligned}
		F^{\mathrm{r}}(v) 
		&\geq 
		c \Vert v \Vert_{\mathcal{L}_m^t}^2 
		+ 
		c \Big( \Vert \mathcal{L}^z(v)(T) \Vert^2
		+ \Vert \mathcal{L}^z(v) \Vert_{\mathcal{L}_n^t}^2
		\Big)\\
		&\quad - c^\prime \Big(
		\Vert z_0 \Vert^2
		+ 
		\Vert q_T \Vert^2 
		+ 
		\Vert h_1 \Vert_{\mathcal{L}_n^t}^2
		+
		\Vert h_2 \Vert_{\mathcal{L}_n^t}^2
		+
		\Vert h_3 \Vert_{\mathcal{L}_r^t}^2
		+
		\Vert h_4 \Vert_{\mathcal{L}_m^t}^2
		\Big)\\
		\geq& \quad
		c \Vert v \Vert_{\mathcal{L}_m^t}^2
		- c^\prime \Big(
		\Vert z_0 \Vert^2
		+ 
		\Vert q_T \Vert^2 
		+ 
		\Vert h_1 \Vert_{\mathcal{L}_n^t}^2
		+
		\Vert h_2 \Vert_{\mathcal{L}_n^t}^2
		+
		\Vert h_3 \Vert_{\mathcal{L}_r^t}^2
		+
		\Vert h_4 \Vert_{\mathcal{L}_m^t}^2
		\Big)
		,
	\end{aligned}
	\end{equation}
	where we used \eqref{eq:est_G1_G2}. Weak coercivity of $F^{\mathrm{r}}$ follows.
	
	To show strict convexity, it suffices to show strict convexity of 
	\begin{equation*}
		v \mapsto
		\Vert v \Vert_{\mathcal{L}_m^t}^2
		+
		\int_t^T D^2f(\bar{y})[\bar{p},\mathcal{L}^z(v),\mathcal{L}^z(v)] \, \mathrm{d}s
		+ \Vert \mathcal{L}^z(v) \Vert_{\mathcal{L}_n^t}^2
		+ \Vert \mathcal{L}^z(v)(T) \Vert^2
		- \tfrac{1}{\beta} \Vert F^\top \mathcal{L}^q(v) \Vert_{\mathcal{L}_r^t}^2.
	\end{equation*}
	The previous estimates of this proof ensure that, in particular, for every $v \in \mathcal{L}_m^t$, it holds that 
	\begin{equation*}
		\int_t^T D^2f(\bar{y})[\bar{p},\mathcal{L}^z(v),\mathcal{L}^z(v)] 
		, \mathrm{d}s
		+ \Vert \mathcal{L}^z(v) \Vert_{\mathcal{L}_n^t}^2 
		+ \Vert \mathcal{L}^z(v)(T) \Vert^2
		- \tfrac{1}{\beta} \Vert F^\top \mathcal{L}^q(v) \Vert_{\mathcal{L}_r^t}^2 \geq 0.
	\end{equation*}
	Then, the proof of strict convexity can be done analogously to the proof of \Cref{lem:IP_coerc_conv}.
\end{proof}
Next, we derive the Fr\'echet derivative of $F^{\mathrm{r}}$.
\begin{lemma}\label{lem:DF_linP}
	Let \Cref{ass:general} and \Cref{ass:beta} hold. Then $F^{\mathrm{r}}$ is continuously differentiable with derivative
	\begin{equation*}
		DF^{\mathrm{r}}(\bar{v}) = B^\top \bar{q} + \bar{v} - h_4,
	\end{equation*}
	where $\bar{q} = \mathcal{L}^q(\bar{v}) + \mathcal{G}^q$.
\end{lemma}
\begin{proof}
	Let $\bar{v},\nu \in \mathcal{L}_m^t$. We denote $\bar{z} = \mathcal{L}^z(\bar{v}) + \mathcal{G}^z$, $\bar{q} = \mathcal{L}^q(\bar{v}) + \mathcal{G}^q$, $\Tilde{z} = \mathcal{L}^z(\nu)$, and $\Tilde{q} = \mathcal{L}^q(\nu)$.
	First we note that, by testing the equation satisfied by $\Tilde{z}$ with $\bar{q}$, and by testing the equation satisfied by $\bar{q}$ with $\Tilde{z}$, we obtain the duality relation 
	\begin{equation*}
		\int_t^T B^\top \bar{q} \cdot \nu \, \mathrm{d}s
		=
		\int_t^T - \tfrac{1}{\beta} FF^\top \Tilde{q} \cdot \bar{q}
		+ \bar{z} \cdot \Tilde{z} 
		+ D^2f(\bar{y})[\bar{p},\bar{z},\Tilde{z}] - \Tilde{z} \cdot h_2 \, \mathrm{d}s
		+ \Tilde{z}(T) \cdot (\bar{z}(T) + q_T).
	\end{equation*}
	Now, the assertion follows by applying the chain rule to $F^\mathrm{r}$ and noting that $D\mathcal{L}^z(\bar{v})\nu = \mathcal{L}^z(\nu)$ and $D\mathcal{L}^q(\bar{v})\nu = \mathcal{L}^q(\nu)$.
\end{proof}
With these results at hand, we can now prove \Cref{prop:main_linP}.
\begin{proof}
	of \Cref{prop:main_linP}.\\
	Analogously to the proof of \Cref{prop:main_linIP}, (i) and (ii) follow with an application of \cite[Sec.~2.9, Prop.~1]{Zei95AMS109}, where \Cref{lem:weakCoer_linP} and \Cref{lem:DF_linP} ensure that the assumptions are satisfied. It remains to show the estimate presented in (iii). To that end, let $(\bar{z},\bar{v},\bar{\omega},\bar{q})$ be the unique solution. It follows that
	\begin{equation*}
	\begin{aligned}
		2 F^{\mathrm{r}}(\bar{v}) 
		\leq 
		2 F^{\mathrm{r}}(0) 
		&\leq
		\Vert \mathcal{G}^z \Vert_{\mathcal{L}_n^t}^2
		+
		D^2f(\bar{y})[\bar{p},\mathcal{G}^z,\mathcal{G}^z]
		-
		2 \langle \mathcal{G}^z, h_2 \rangle_{\mathcal{L}_n^t}\\
		&-
		\beta \Vert \tfrac{1}{\beta} F^\top \mathcal{G}^q +
		h_3 \Vert_{\mathcal{L}_r^t}^2
		+
		2 \langle F^\top \mathcal{G}^q + \beta h_3, h_3 \rangle_{\mathcal{L}_r^t}
		+
		\Vert \mathcal{G}^z(T) + q_T \Vert^2\\
		&\leq
		(2+c_f \delta_\mathrm{A}) \Vert \mathcal{G}^z \Vert_{V_t}^2
		+ 
		\Vert h_2 \Vert_{\mathcal{L}_n^t}^2
		+
		\Vert F \Vert_2^2 \Vert \mathcal{G}^q \Vert_{\mathcal{L}_n^t}^2
		+
		(2\beta + 1) \Vert h_3 \Vert_{\mathcal{L}_r^t}^2
		+ 
		2 \Vert q_T \Vert^2.
	\end{aligned}
	\end{equation*}
	Now, with \eqref{eq:est_G1_G2} and \eqref{eq:est_proof5} there follows existence of a constant $c$ such that 
	\begin{equation*}
		\Vert \bar{v} \Vert_{\mathcal{L}_m^t}^2
		\leq 
		c \Big(  
		\Vert z_0 \Vert^2
		+ 
		\Vert q_T \Vert^2 
		+ 
		\Vert h_1 \Vert_{\mathcal{L}_n^t}^2
		+
		\Vert h_2 \Vert_{\mathcal{L}_n^t}^2
		+
		\Vert h_3 \Vert_{\mathcal{L}_r^t}^2
		+
		\Vert h_4 \Vert_{\mathcal{L}_m^t}^2
		\Big).
	\end{equation*}
	The assertion follows from the estimate given in \Cref{lem:linP_red}.
\end{proof}
\end{document}